\documentclass[a4paper,11pt]{article}
\usepackage{inputenc}
\usepackage{lmodern}
\usepackage{authblk}
\usepackage[table]{xcolor}
\usepackage{color}
\usepackage{amsmath}
\usepackage{amssymb}
\usepackage{amsthm}
\usepackage{needspace}
\usepackage{booktabs}
\usepackage{xcolor,graphicx,float}
\usepackage[bottom]{footmisc}
\usepackage{hyperref}
\usepackage{indentfirst}
\hypersetup{colorlinks=true,
	linkcolor=blue,
	anchorcolor=blue,
	urlcolor=black,
	citecolor=blue}
\usepackage{enumitem}
\setlist[itemize]{itemsep=0pt, topsep=0pt}
\usepackage{tikz}
\usepackage{subcaption}
\usepackage{caption}

\definecolor{yalv}{RGB}{150,194,78}
\definecolor{tonglv}{RGB}{43,174,133}
\usepackage[
a4paper,
textwidth=16cm,
textheight=23cm,
centering
]{geometry}

\newcommand{\E}{\mathbb E}
\newcommand{\prob}{\mathbb P}
\theoremstyle{plain}
\newtheorem{theorem}{\bf Theorem}[section]

\newtheorem{lemma}[theorem]{\bf Lemma}
\newtheorem{proposition}[theorem]{\bf Proposition}
\newtheorem{corollary}[theorem]{\bf Corollary}
\newtheorem{conjecture}{\bf Conjecture}

\theoremstyle{remark}

\newtheorem{problem}{\bf Problem}

\newtheorem{claim}{\bf Claim}

\newtheorem{assumption}{\bf Assumption}

\numberwithin{equation}{section}

\title{\bf Counting nonnegative $k$-sums: The Manickam--Mikl\'os--Singhi conjecture and beyond}
\author[1]{Jie Wen\thanks{E-mail: \text{jwen@mail.bnu.edu.cn}}}
\author[1]{Benjian Lv\thanks{Corresponding author. E-mail: \text{bjlv@bnu.edu.cn}}}
\affil[1]{\small Laboratory of Mathematics and Complex Systems (Ministry of Education), School of Mathematical Sciences, Beijing Normal University, Beijing 100875, China}
\date{}

\begin{document}
	\renewcommand{\baselinestretch}{1.2}
	\maketitle
	\begin{abstract}
		\medskip
	Nearly forty years ago, Manickam, Mikl\'os and Singhi conjectured that for $n\geq4k$ \mbox{every} sequence of $n$ real numbers with nonnegative sum has at least $\binom{n-1}{k-1}$ subsequences of length $k$ whose sum is also nonnegative. The problem originated in the study of association schemes and has connections with fractional matchings in uniform hypergraphs and with tail probabilities for weighted Bernoulli sums. In this paper, we prove the conjecture. Moreover, we go beyond by replacing $4$ with a smaller absolute constant
	for all sufficiently large $k$. In both ranges we characterize all sequences achieving the minimum. Our proofs draw on classical algebraic methods for the Johnson scheme, fourth moment arguments inspired by the work of Kwan and Wigderson, and techniques from Ling's breakthrough on Samuels' conjecture. Our arguments also give two tail bounds for weighted Bernoulli sums, one sharpening a result of Alon, Emek, Feldman and Tennenholtz, and the other making substantial progress towards a conjecture of Milojevi\'c and Sudakov. In addition, our results yield progress on edge thresholds for perfect fractional matchings in uniform hypergraphs, the distributed storage allocation problem, and the Ahlswede--Khachatrian conjecture on cone independence.

		
		
	\end{abstract}
\section{Introduction}
\subsection{Background}
Given a set $\{x_1,\ldots,x_n\}$ of $n$ real numbers with nonnegative sum, how few of its $k$-subsets can have nonnegative sum? For the simple example $x_1=n-1$ and $x_2=\cdots=x_n=-1$, a $k$-subset has nonnegative sum precisely when it contains $x_1$, so there are $\binom{n-1}{k-1}$ such subsets. The following conjecture asserts that this example is extremal whenever $n\geq 4k$.

\begin{conjecture}[Manickam--Mikl\'os--Singhi~\cite{Manickam-Miklos,Manickam-Singhi}]\label{conjMMS}
	For positive integers $n, k$ with $n\geq 4k$, every set of $n$ real numbers with nonnegative sum has at least $\binom{n-1}{k-1}$ $k$-subsets with nonnegative sum.
\end{conjecture}

This problem originated in the study of \emph{distribution invariants} of association schemes, which were introduced by Bier in 1984 and are related to strongly regular graphs~\cite{Bier-1984} and $T$-designs~\cite{Bier-Delsarte}. In 1987, Bier and Manickam \cite{Bier-Manickam} identified the first distribution invariant of the Johnson scheme $J(n,k)$ with the minimum in the question posed above, and proved that this minimum equals $\binom{n-1}{k-1}$ whenever $n$ is sufficiently large depending on $k$ or is divisible by $k$. Conjecture \ref{conjMMS} was formulated in terms of this invariant by Manickam and Singhi~\cite{Manickam-Singhi}, and in its combinatorial form by Manickam and Mikl\'os~\cite{Manickam-Miklos}. In 2012, Alon, Huang and Sudakov~\cite{AHS} connected this counting problem to fractional matchings in uniform hypergraphs. Very recently, Milojevi\'c and Sudakov~\cite{M} uncovered a fruitful connection with tail probabilities for weighted sums of independent Bernoulli random variables. The problem has natural analogues in several classical combinatorial settings,
including finite vector spaces \cite{CSS,Ihringer,Manickam-Singhi},
partial geometries \cite{Ihringer-Meagher}, and hypergraphs~\cite{Dzavoronok,Huang-Sudakov}.

Although Conjecture~\ref{conjMMS} is easy to state, it has remained open for nearly forty years. In this paper, we settle the conjecture. Moreover, we go further and replace $4$ by a smaller absolute constant for all sufficiently large $k$. 

Let $A(n,k)$ denote the minimum number of nonnegative $k$-sums among all real sequences of length $n$ with nonnegative sum, and let $f(k)$ be the least integer such that $A(n,k)=\binom{n-1}{k-1}$ for all $n\geq f(k)$. In this notation, Conjecture~\ref{conjMMS} states that $f(k)\leq 4k$. Let us note that the exact bound $f(k)$ can be smaller than $4k$. It is easy to
see that $f(2)=6$. Manickam showed in the thesis~\cite{Manickam-thesis} that $f(3)=11$, which was independently obtained in \cite{Chowdhury}. In general, an example at $n=3k+1$ gives $f(k)\geq 3k+2$ for every $k\geq 3$~\cite{Bier-Manickam,Manickam-Miklos}, and Hartke and Stolee~\cite{Hartke-Stolee} used linear programming to show that $f(k)=3k+2$ for $4\leq k\leq 7$. The extremal examples they found led them to conjecture that $f(k)/k$ tends to $3.147899\ldots$ as $k\to\infty$.

For general $k$, Bier and Manickam~\cite{Bier-Manickam} obtained an upper bound of order $k^{2k+1}$ on $f(k)$, and Manickam and Mikl\'os~\cite{Manickam-Miklos} reduced it to $O(k^{k+1})$. The next improvement came more than twenty years later, when Tyomkyn~\cite{Tyomkyn} proved that $f(k)\leq \exp(O(k\log\log k))$.

A major advance came in 2012, when Alon, Huang and
Sudakov~\cite{AHS} obtained the first polynomial upper bound
on $f(k)$. By associating the sequence with a uniform hypergraph whose matching number is at most $n/k$, they gave a short and elegant proof of $f(k)\leq2k^3$. Frankl~\cite{Frankl} later gave another short proof for $n\geq1.5k^3$. The quadratic bound in~\cite{AHS} rests on the stronger
fact that the same hypergraph has fractional matching number at most $n/k$. By combining this fact with a tail bound for sums of independent random variables, they proved $f(k)\leq33k^2$. Chowdhury, Sarkis and Shahriari~\cite{CSS} subsequently
improved the bound to $f(k)\leq8k^2$.

In 2015, Pokrovskiy~\cite{Pokrovskiy} obtained the only previously known linear bound $f(k)\leq10^{46}k$. By averaging over vertex labellings, he showed
that $A(n,k)=\binom{n-1}{k-1}$ holds for $(n,k)$ whenever there is a $d$-regular $k$-uniform hypergraph on $n$ vertices in which every
vertex weighting with nonnegative sum gives at least $d$ edges whose sum is nonnegative. Pokrovskiy proved the conjecture for all $n\geq 10^{46}k$ by constructing a carefully designed
regular hypergraph.
\subsection{Our results}

Our first result settles Conjecture \ref{conjMMS} and characterizes all sequences attaining the minimum.

\begin{theorem}\label{thmmain}
	Let $n$ and $k$ be positive integers with $n\geq 4k$, and let
	$x_1\geq\cdots\geq x_n$ be real numbers with nonnegative sum. Then at least $\binom{n-1}{k-1}$ of the $k$-subsets $S\subseteq[n]$ satisfy $\sum_{i\in S}x_i\geq 0$. The lower bound is attained if and only if $x_2+\cdots+x_{k+1}<0$.
\end{theorem}
For all sufficiently large $k$, we go beyond the range
$n\geq4k$.
\begin{theorem}\label{gl:main}
	There exist an absolute constant $\delta>0$ and a positive integer
	$k_0$ such that the following holds for all integers $k\geq k_0$
	and $n\geq(4-\delta)k$. If $x_1\geq\cdots\geq x_n$ are real numbers with nonnegative sum,
	then at least $\binom{n-1}{k-1}$ of the $k$-subsets $S\subseteq[n]$
	satisfy $\sum_{i\in S}x_i\geq 0$. The lower bound is attained if and only if $x_2+\cdots+x_{k+1}<0$.
\end{theorem}

Our proofs combine classical algebraic methods for the Johnson scheme with probabilistic arguments inspired by Kwan and Wigderson's use of fourth moments~\cite{Kwan-Wigderson} and by Ling's recent breakthrough proof of Samuels' conjecture~\cite{Ling2026}. To prove Theorem~\ref{thmmain}, we study uniformly chosen $k$-sums. To handle the smaller values of $n/k$ in Theorem~\ref{gl:main}, we need a finer structural analysis of the sequence. However, in the uniform model, the dependence among the choices of elements makes it difficult to isolate the contribution of a single term. 

To overcome this difficulty, we consider a random sum formed by including each term independently with probability $p=k/n$. We use a standard \emph{coupling} due to H\'ajek~\cite{Hajek} to transfer tail bounds for this sum back to the uniform model. This leads us to study upper tails of weighted sums of independent Bernoulli variables. For positive weights, Milojevi\'c and Sudakov~\cite{M} conjectured the following lower bound on the probability that such a sum is at least its mean.

\begin{conjecture}[Milojevi\'c--Sudakov~\cite{M}]\label{conjMS}
	Let $0\leq p\leq 1/3$, and let $w_1,\ldots,w_n$ be positive
	real numbers with $\sum_{i=1}^n w_i=1$. Let $B_1,\ldots,B_n$ be independent Bernoulli variables with parameter $p$. Then
	\[
	\prob\left(\sum_{i=1}^n w_iB_i\geq p\right)\geq p.
	\]
\end{conjecture}

In that note, Milojevi\'c and Sudakov observed a connection of the Manickam--Mikl\'os--Singhi problem to their conjecture. More precisely, they proved that if a weaker form of Conjecture \ref{conjMMS} holds for $n\geq Ck$ and all sufficiently large $k$, then Conjecture \ref{conjMS} is true for $p<C^{-1}$. They combined this observation with Pokrovskiy's linear
bound~\cite{Pokrovskiy} to establish Conjecture \ref{conjMS} on an
interval of positive length. Applying the same implication to Theorem~\ref{gl:main}, we can extend this interval considerably.
\begin{theorem}
	There is an $\eta>0$ such that Conjecture \ref{conjMS} is true for $0\leq p\leq1/4+\eta$.
\end{theorem}

Milojevi\'c and Sudakov~\cite{M} also pointed out a connection
between their problem and Samuels' conjecture~\cite{Samuels-1966}
on lower tail probabilities for sums of independent
nonnegative random variables with given means. Recently, Ling~\cite{Ling2026}
proved this longstanding conjecture. The observation of Milojevi\'c
and Sudakov inspired us to establish a lower bound on the probability that a weighted Bernoulli sum $X=\sum_{i=1}^{n}x_iB_i$ exceeds a threshold slightly above its mean (Proposition~\ref{gl:pq}). In the proof of Theorem~\ref{gl:main}, we apply this estimate to find many nonnegative $k$-sums using none of the terms in a given negative $k$-sum involving the largest term.

The same estimate also yields the following sharp lower
bound on the probability that $X$ exceeds its mean. This improves the bound $\prob(X\geq\E X)>p(1-p)/10$ obtained by Alon, Emek, Feldman and Tennenholtz~\cite{AEFT2013} for nonnegative weights summing to one. 
 \begin{theorem}\label{thm:bernoulli-positive}
 	Let $n$ be a positive integer and let $0<p<1$.
 	Let $x_1,\ldots,x_n$ be real numbers, not all zero,
 	and let $B_1,\ldots,B_n$ be independent Bernoulli variables
 	with parameter $p$. Put $X=\sum_{i=1}^{n}x_iB_i$. Then
 	\[
 	\prob(X>\E X)\geq p(1-p).
 	\]
 \end{theorem}
The bound in Theorem~\ref{thm:bernoulli-positive} is sharp,
since $X=B_1-B_2$ satisfies
$\prob(X>\E X)=p(1-p)$.
We also obtain a further tail bound for weighted Bernoulli
sums (Theorem~\ref{thm:two-positive-bernoulli}), which may
be of independent interest.

\subsection{Further results and applications}
The nonnegative $k$-sum problem has an interesting connection
with the intersection problem, as also observed in \cite{AHS,Manickam-Singhi}. To be precise, a family of sets is \emph{intersecting} if any two of its members have a nonempty intersection. The seminal Erd\H{o}s--Ko--Rado theorem \cite{EKR} states that  for the natural range $n\geq2k$, every intersecting family in $\binom{[n]}{k}$ has size at most $\binom{n-1}{k-1}$, and this can be attained by the family consisting of all $k$-subsets containing a fixed element, which is usually called a \emph{full star}. For $n>2k$, the classical Hilton--Milner theorem \cite{HM} tells us that if a common element is forbidden, then such a family has size at most $\binom{n-1}{k-1}-\binom{n-k-1}{k-1}+1$ and, in particular, it implies that the  maximum-sized intersecting families in $\binom{[n]}{k}$ are precisely those full stars. For a systematic introduction to the field, we refer the reader to the surveys \cite{Ellis-book,Frankl-Tokushige-2016}. 

For every optimal sequence in the ranges of Theorems~\ref{thmmain} and~\ref{gl:main},
the index sets of its nonnegative $k$-sums also form a full star. This naturally leads to a Hilton--Milner type question: how few nonnegative $k$-sums can a sequence have when a `large' element is forbidden? Here an element is \emph{large} if every $k$-sum involving it is nonnegative. In terms of the family $\mathcal H\subseteq\binom{[n]}k$ corresponding to nonnegative $k$-sums, this says that $\mathcal H$ does not \emph{contain} any full star. Alon, Huang and Sudakov~\cite{AHS} determined this minimum for $n>500k^2$. The following result  provides a linear bound on $n$, with a characterization of all extremal configurations.

\begin{theorem}\label{thm:hm100}
	Let $n$ and $k$ be positive integers with $k\geq4$ and $n\geq100k$. Let  $x_1\geq\cdots\geq x_n$ be real numbers with nonnegative sum. Suppose that every term occurs in some negative $k$-sum. Then at least $\binom{n-1}{k-1}+\binom{n-k-1}{k-1}-1$ of the $k$-sums are nonnegative. Moreover, if equality holds, then the corresponding index sets form the family
	\[
	\left\{F\in\binom{[n]}k:1\in F\;\;\mbox{or}\;\;2\in F\subseteq [2,n-k+1]\right\}\setminus\{\{1\}\cup[n-k+2,n]\}.
	\]
\end{theorem}

The nonnegative $k$-sum problem is also closely related to
perfect fractional matchings in uniform hypergraphs.
We identify a $k$-uniform hypergraph on $n$ vertices with a family
$\mathcal F\subseteq\binom{[n]}k$.
A \emph{fractional matching} in $\mathcal F$ is a function
$w:\mathcal F\to[0,1]$ satisfying
$\sum_{i\in F\in\mathcal F}w(F)\leq1$ for every $i\in[n]$.
Its \emph{size} is $\sum_{F\in\mathcal F}w(F)$, and
$\nu^*(\mathcal F)$ denotes the maximum size of a fractional
matching in $\mathcal F$. A fractional matching is \emph{perfect}
if equality holds at every vertex. Fractional matchings are an important tool in the study of Dirac thresholds for perfect matchings. In particular, Alon, Frankl, Huang, R\"odl, Ruci\'nski and Sudakov~\cite{AFHRRS} showed that the asymptotic thresholds
for perfect matchings are determined by those for perfect fractional matchings. See~\cite{Frankl-Kupavskii-2022,Gan-Han-2025,Han-2016,Kuhn-Osthus-Townsend-2014,Treglown-Zhao-2016} for some further developments and~\cite{Zhao-survey} for a survey.

Ruci\'nski (see~\cite{AHS}) made the insightful observation that
a family $\mathcal F\subseteq\binom{[n]}k$ has no perfect fractional
matching if and only if there is a sequence with nonnegative sum for which all $k$-sums corresponding to members of $\mathcal F$ are negative. Using this correspondence, we deduce the following
result from Theorems~\ref{thmmain} and~\ref{thm:hm100}.
\begin{theorem}\label{thmfractional}
	Let $n>k$, and suppose $\mathcal F\subseteq\binom{[n]}k$ has no perfect fractional
	matching. Then:
	\begin{itemize}
		\item[\textup{(i)}]
		If $n\geq4k$, then $|\mathcal F|\leq\binom{n-1}k$.
		Equality holds if and only if
		$\mathcal F=\binom{[n]\setminus\{i\}}k$ for some $i\in[n]$.
		
		\item[\textup{(ii)}]
		If $n\geq4(n-k)$, then
		$|\mathcal F|\leq\binom{n-1}{k-1}$.
		Equality holds if and only if
		$\mathcal F=\{F\in\binom{[n]}k:i\in F\}$ for some $i\in[n]$.
		
		\item[\textup{(iii)}]
		If $k\geq4$, $n\geq100k$ and $\mathcal F$ has no isolated
		vertices, then
		$|\mathcal F|\leq\binom{n-1}k-\binom{n-k-1}{k-1}+1$.
		Equality holds if and only if there are distinct $i,j\in[n]$ and a $(k-1)$-set
		$C\subseteq[n]\setminus\{i,j\}$ such that
		$\mathcal F=
		\left\{F\in\binom{[n]\setminus\{i\}}k:
		j\notin F\ \text{or}\ F\cap C\ne\varnothing\right\}
		\cup\bigl\{\{i\}\cup C\bigr\}$.	
	\end{itemize}
\end{theorem}

The nonnegative $k$-sum problem also has surprising connections
with a distributed storage problem studied in information
theory~\cite{Leong-Dimakis-Ho-2012,Sardari-et-al-2010}
and the Ahlswede--Khachatrian conjecture on cone
independence~\cite{AK-cone}.

Alon et al.~\cite{AFHRRS} formulated an extremal
problem for a model of distributed storage studied in information
theory. A file of unit size is stored on $n$ nodes. An allocation assigns
$x_i\geq0$ units of coded data to node $i$, with $\sum_i x_i=T$. Under this allocation, a uniformly chosen $k$-set $S$ of nodes
permits recovery precisely when $\sum_{i\in S}x_i\geq1$. Write
\[
\mathcal R_x=\left\{S\in\binom{[n]}k:\sum_{i\in S}x_i\geq1\right\}
\quad\text{and}\quad
F^T(k,n)=\max_{\substack{x_i\geq0\ \text{for all }i\in[n]\\
		\sum_i x_i=T}}|\mathcal R_x|.
\]
Therefore, the maximum recovery probability is
$F^T(k,n)/\binom nk$.

\begin{problem}[\cite{AFHRRS}]
	Given integers $1\leq k\leq n$ and a real number $T>0$, determine
	$F^T(k,n)$ and find an allocation that attains this maximum.
\end{problem}

The uniform allocation $x_i=T/n$ gives
$F^T(k,n)=\binom nk$ whenever $T\geq n/k$.
At the other extreme, if $T<1$, then
$\sum_{i\in S}x_i\leq T<1$ for every allocation and every
$k$-set $S$, so $F^T(k,n)=0$. Therefore, it is natural to consider the range
$1\leq T<n/k$. Alon et al.~\cite{AFHRRS} also observed that
$F^T(k,n)$ is the maximum number of edges in a $k$-uniform
hypergraph on $n$ vertices with fractional matching number at most $T$.
Since $T<n/k$, Theorem~\ref{thmfractional} \textup{(i)--(ii)} gives
upper bounds for $F^T(k,n)$ in the corresponding ranges of $n$ and $k$.
In these ranges, we can determine $F^T(k,n)$ for
$(n-1)/k\leq T<n/k$ when $n>2k$, and for the entire range
$1\leq T<n/k$ when $n<2k$. We also describe the recovery families
of all optimal allocations.

\begin{theorem}\label{cor:applications-storage}
	Let $n>k$ and $1\leq T<n/k$. Then:
	\begin{itemize}
		\item[\textup{(i)}]
		If $n\geq4k$, then $F^T(k,n)\leq\binom{n-1}k$.
		For $T\geq(n-1)/k$, we have $F^T(k,n)=\binom{n-1}k$,
		and every optimal allocation $x$ satisfies
		$\mathcal R_x=\binom{[n]\setminus\{v\}}k$ for some $v\in[n]$.
		For $T<(n-1)/k$, the upper bound is strict.
		\item[\textup{(ii)}]
		If $n\geq4(n-k)$, then $F^T(k,n)=\binom{n-1}{k-1}$,
		and every optimal allocation $x$ satisfies
		$\mathcal R_x=\{S\in\binom{[n]}k:v\in S\}$ for some $v\in[n]$.
	\end{itemize}
\end{theorem}

In 2003, Ahlswede and Khachatrian \cite{AK-cone} introduced the notion
of cone independence. For $n>k\geq2$, let
$c_n(k,n)$ be the maximum size of a family
$\mathcal F\subseteq\binom{[n]}k$ such that the all-ones
vector $\mathbf1$ is not a nonnegative linear combination
of the indicator vectors of its members.
In their terminology, $\mathbf1$ is \emph{cone independent}
of these vectors. For $1\leq j\leq k$, put
$n_j=\lceil nj/k\rceil-1$ and define $
\mathcal H_j=\left\{E\in\binom{[n]}k:|E\cap[n_j]|\geq j\right\}$. 
Note that $\mathcal H_k=\binom{[n-1]}k$ and that
$\mathcal H_1=\{F\in\binom{[n]}k:1\in F\}$ for $n<2k$.
Ahlswede and Khachatrian proposed the following conjecture.
\begin{conjecture}[Ahlswede--Khachatrian~\cite{AK-cone}]
	\label{conjAK}\label{conj:applications-cone}
	Let $2\leq k<n$. Then
	$c_n(k,n)=\max_{1\leq j\leq k}|\mathcal H_j|$.
\end{conjecture}

Interestingly, this problem has an equivalent formulation in terms
of perfect fractional matchings. To see this, note that a representation
$\mathbf 1=\sum_{F\in\mathcal F}w(F)\mathbf 1_F$ with $w(F)\geq0$
is precisely a perfect fractional matching in $\mathcal F$.
Thus $c_n(k,n)$ is the maximum number of edges in a $k$-uniform
hypergraph on $n$ vertices with no perfect fractional matching. We mention that this connection with the nonnegative $k$-sum problem was not noted in \cite{AK-cone}. By Theorem~\ref{thmfractional} \textup{(i)--(ii)}, we verify the conjecture for a wide range of parameters.

\begin{theorem}\label{cor:applications-cone}
	Conjecture~\ref{conj:applications-cone} holds for $n\geq4k$ or $n\geq4(n-k)$.
\end{theorem}

\subsection{Organization}
The rest of the paper is organized as follows. In Section \ref{sec:proofstrategy}, we outline the proofs of Theorems~\ref{thmmain} and~\ref{gl:main}. In Section~\ref{v3:sec-tools}, we first prove two classical partial results for $A(n,k)$, and then develop the algebraic tools and fourth moment
estimates used in our proofs. In Section~\ref{v3:sec-sixk}, we derive key moment estimates for random $k$-sums using local exchange arguments. Then in Section~\ref{sec:mms-proof}, we bring these tools together to prove Theorem~\ref{thmmain}. We next turn to independent sampling in Section~\ref{gl:sec-auxiliary}, where we construct a coupling and establish the exchange inequality for $p$-random sets. In Section~\ref{gl:sec-independent}, we develop the cap-move technique for weighted Bernoulli sums and prove Theorem~\ref{thm:bernoulli-positive}. With these preparations, we prove Theorem~\ref{gl:main} in Section~\ref{gl:sec-completion}. Section~\ref{sec:hm100} is devoted to the Hilton--Milner type bound, Theorem~\ref{thm:hm100}. We present applications in Section~\ref{sec:applications}. The final section contains concluding remarks.

\section{Overview of the proofs}\label{sec:proofstrategy}

In this section, we outline the proofs of Theorems~\ref{thmmain} and~\ref{gl:main}. Before doing so, let us introduce some notation that we shall use throughout the paper. A real sequence
$x_1\geq\cdots\geq x_n$ is \emph{normalized} if $x_1>0$, $\sum_i x_i=0$ and $\sum_i x_i^2=1$. For a random variable $X$, we write $X_+=\max\{X,0\}$ and $X_-=\max\{-X,0\}$ for its positive and negative parts. We use the same notation for real numbers. For a sequence $x_1,\ldots,x_n$ and a
subset $A\subseteq[n]$, we write $x(A)=\sum_{i\in A}x_i$. We call $A$ \emph{positive}, \emph{negative} or \emph{nonnegative} according to the sign of $x(A)$.

It suffices to work with normalized sequences. Indeed, let $x_1,\ldots,x_n$ be reals with nonnegative sum. If all $x_i$ are nonnegative, every $k$-sum is nonnegative, and so the desired conclusion is immediate. Hence, we may assume that $x_1\geq\cdots\geq x_n$ and  $x_1>0$. Put $\bar{x}=\frac1n\sum_i x_i$ and $y_i=x_i-\bar{x}$ for each $i$. It is clear that $\sum_{i\in A}y_i\geq0$ implies $\sum_{i\in A}x_i\geq0$. So we may assume $\sum_i x_i=0$. Finally, we rescale the sequence by a positive constant so that
$\sum_i x_i^2=1$, without changing the sign of any $k$-sum.

\subsection{The negative link, disjoint pairs, and the algebraic method}

Given a sequence $x_1,\ldots,x_n$ with nonnegative sum and largest term $x_1$, Alon, Huang and Sudakov~\cite{AHS} considered a $(k-1)$-uniform hypergraph whose edges correspond to sums that remain negative after adding $x_1$. This hypergraph, which we call the \emph{negative link}
of the sequence, also plays a central role in our proofs. Formally, we define
\begin{equation}\label{equdeffamilyab}
	\mathcal A=
	\left\{A\in\binom{[n]\setminus\{1\}}{k-1}:x_1+x(A)<0\right\}
	\quad\text{and}\quad
	\mathcal B=
	\left\{B\in\binom{[n]\setminus\{1\}}{k}:x(B)\geq0\right\}.
\end{equation}
Since exactly $|\mathcal A|$ of the $k$-sets containing $1$ correspond to negative $k$-sums, the total number of nonnegative $k$-sums is $\binom{n-1}{k-1}-|\mathcal A|+|\mathcal B|$. If $\mathcal A=\varnothing$, the desired lower bound follows, with equality precisely when $\mathcal B=\varnothing$. Our goal is to show that $|\mathcal B|>|\mathcal A|$ whenever
$\mathcal A\ne\varnothing$. To this end, we count disjoint pairs
$(A,B)$ with $A\in\mathcal A$ and $B\in\mathcal B$.

Alon, Huang and Sudakov~\cite{AHS} suggested that algebraic
methods or structural analysis of extremal configurations
might be helpful to obtain a linear bound. Our proofs illustrate how the two can be combined.
We use the standard linear algebra method in extremal set theory
involving inclusion and disjointness matrices of the Johnson
scheme. A classical application of the method is Wilson's
ingenious proof of the exact bound in the
Erd\H{o}s--Ko--Rado theorem~\cite{Wilson-1984}.
In our setting, $\mathcal A$ and $\mathcal B$ are
\emph{cross-Sperner}, meaning no member of $\mathcal A$ is
contained in a member of $\mathcal B$, because replacing $x_1$
in a negative $k$-sum by any term outside it preserves negativity.
This allows us to add a suitably chosen multiple of the inclusion
matrix to the disjointness matrix and obtain a spectral upper
bound on the number of disjoint pairs
(see Proposition~\ref{lemmakey}).

For a lower bound on the number of disjoint pairs, fix an
$A\in\mathcal A$. The members of $\mathcal B$ disjoint from $A$
are precisely the nonnegative $k$-sets in the complement of
$A\cup\{1\}$. Since the terms in this complement have positive
sum, it suffices to establish a lower bound for $A(n-k,k)$. For Theorem~\ref{thmmain}, we use Proposition~\ref{sol:far}; for Theorem~\ref{gl:main}, we combine the Bernoulli tail bound
in Proposition~\ref{gl:pq} with the coupling lemma (Lemma~\ref{lem:sampling-transfer}).
In both proofs, under the assumption $|\mathcal B|\leq|\mathcal A|$,
we compare the two bounds on disjoint pairs to obtain a lower bound
on the density of the negative link
(Lemma~\ref{lem:negative-link-density}).


\subsection{The fourth moment and local exchanges}\label{subsec:exchange-overview}
We owe the idea of using fourth moments here to the work of
Kwan and Wigderson~\cite{Kwan-Wigderson}, who emphasized that
if a nonconstant random variable has mean zero and its fourth
moment is comparable to the square of its second moment,
then a substantial proportion of its probability mass must
lie on each side of zero.

To see how this idea applies to the current problem, let us
consider a normalized sequence $x_1,\ldots,x_n$.
Let $K$ be a uniformly chosen $k$-set of $[n]$ and write
$W=x(K)$. Then $\prob(W\geq0)$ is the proportion of
nonnegative $k$-subsets, and our goal is to show that it is
at least $\binom{n-1}{k-1}/\binom nk=k/n$.
Write $\kappa=\E W^4/(\E W^2)^2$.
By keeping track of the fraction
$z=\E W_+^2/\E W^2$ of the second moment contributed by
positive $k$-sums, we obtain $\prob(W>0)\kappa\geq z^{-1}-3+3z$ (see Lemma~\ref{lem:general-moments}~\textup{(ii)}). This inequality is particularly useful here because the
second and fourth moments of $W$ admit simple explicit
formulas in terms of the sequence. These formulas allow us
to bound $\kappa$ using information about the sizes of
the individual terms.

However, the main obstacle in applying this inequality is to control $z$. A small proportion of nonnegative $k$-sets
may still account for a large proportion of the second moment.
For example, the optimal sequence
$(n-1,-1,\ldots,-1)/\sqrt{n(n-1)}$ has
$\prob(W\geq0)=k/n$ but $z=1-k/n$.
Here $\sum_{i=2}^n x_i^2=1/n$, so almost all of the sum
of squares comes from $x_1$.
The nonnegative sets are precisely those containing $1$,
but the moment inequality above does not use this relation
between the sizes of the terms and the signs of the $k$-sums. We therefore seek moment estimates that reflect how the signs
of the $k$-sums depend on the individual terms.

The key idea is that a $k$-set with a large positive sum
remains positive under exchanges that change its sum only
slightly. By averaging over single-element exchanges, we turn
this observation into bounds on the moment contributions of
the nonnegative sets in terms of their number and the extreme
terms of the sequence. As an example, we sum the
change in a suitable quadratic function over all single-element exchanges from
positive $k$-sets. Contributions from exchanges between two positive
$k$-sets cancel, leaving only exchanges that take a positive
$k$-set to a nonpositive one. This gives the following special case of our
\emph{exchange inequality}
(Lemma~\ref{lemmaexchangeprob}):
\[
\E W_+^2
\leq \prob(W>0)\,\E W^2+\Gamma\cdot\E W_+,
\]
where the coefficient $\Gamma$ can be chosen in terms of
$n$, $k$, $x_1$ and $x_n$.
Thus local exchanges link the proportion of positive $k$-sums
to their contribution to the first moment of $W$ and to
the ratio $z$.

A more delicate use of local exchanges gives moment estimates after deleting the largest term. 
To estimate the number of nonnegative $k$-sets in $[2,n]$,
we study the moments of a uniformly random $k$-sum
$Y$ of $x_2,\ldots,x_n$.
We compare the lower bounds on the moments of $Y_+$
coming from the negative link with the upper bounds in
terms of $|\mathcal B|$ given by the exchange inequalities.
These estimates are developed in Section~\ref{v4:deleting}.

\subsection{Outline of the proof of Theorem \ref{thmmain}}\label{subsec:thm11-outline}
We now outline the proof of Theorem~\ref{thmmain}. The reductions in Section~\ref{sol:section} allow us to assume $4k<n<5k$, and to work with a normalized sequence $x_1,\ldots,x_n$. Put $p=k/n$ and $q=1-p$. Recall that $\mathcal A$ consists of the $(k-1)$-subsets $A\subseteq[2,n]$ with $x_1+\sum_{i\in A}x_i<0$,
and $\mathcal B$ consists of the $k$-subsets $B\subseteq[2,n]$ with $\sum_{i\in B}x_i\geq0$.
The number of nonnegative $k$-sums is $\binom{n-1}{k-1}-|\mathcal A|+|\mathcal B|$.
It therefore suffices to prove that $|\mathcal B|>|\mathcal A|$ whenever $\mathcal A\ne\varnothing$.
We assume for a contradiction that $\mathcal A\ne\varnothing$ but $|\mathcal B|\leq|\mathcal A|$, and divide the proof into two cases.

Suppose first that $x_1\leq6/25$ or $qx_1\leq-px_n$.
Let $W$ be a uniformly random $k$-sum of $x_1,\ldots,x_n$,
put $\kappa=\E W^4/(\E W^2)^2$, and write
$z=\E W_+^2/\E W^2$ for the fraction of the second moment
contributed by the positive $k$-sums.
Our assumption gives $\prob(W\geq0)\leq p$, so the moment
inequality in Lemma~\ref{lem:general-moments}\,\textup{(ii)}
yields $z^{-1}-3+3z\leq p\kappa$.
We use the consequence of the exchange inequality in
Corollary~\ref{v4:zero-exchange} to bound $z$ from above,
and the fourth moment formula in Lemma~\ref{lemmafourth}\,\textup{(ii)}
to bound $\kappa$.
When both $qx_1$ and $-px_n$ are small, these bounds
contradict the moment inequality.
Otherwise, the smallest term has large absolute value,
giving a lower bound on $\sum_i x_i^4$ and hence a sharper
upper bound on $\kappa$.
To estimate $z$ in this case, we use the second moment argument
in Lemma~\ref{sol:minimum} to bound $x_n^2$ from above
and then apply the exchange inequality.
Together, these bounds again contradict the moment inequality.

Now suppose that $x_1>6/25$ and $qx_1>-px_n$.
For each $A\in\mathcal A$, we apply Proposition~\ref{sol:far}
to the $n-k$ terms outside $A\cup\{1\}$, whose sum is positive. After summing over $A\in\mathcal A$, we compare the resulting
lower bound on disjoint pairs with the spectral upper bound
in Proposition~\ref{lemmakey} to obtain
$|\mathcal A|>\frac{13}{30}\binom{n-1}{k-1}$. 
Let $Y$ be a uniformly random $k$-sum of $x_2,\ldots,x_n$.
We use this bound on $|\mathcal A|$ in
Lemma~\ref{sol:depth-deletion} to bound $\E Y_+$ from below,
while the exchange argument in Lemma~\ref{sol:deleted}
bounds $\E Y_+$ from above in terms of $|\mathcal B|$.
When $x_1$ is relatively large, these two bounds contradict
$|\mathcal B|\leq|\mathcal A|$.
For the remaining values of $x_1$, we use further local
exchanges to incorporate the second moment of $Y$ into
this comparison, as in Lemma~\ref{sol:mixed-deletion}.
The resulting lower bound on $|\mathcal B|$ exceeds
$|\mathcal A|$, completing the proof.

\subsection{Independent sampling and the cap-move technique}\label{subsec:thm12}

As discussed in the introduction, the smaller values of $n/k$
in Theorem~\ref{gl:main} require substantially finer information about the terms of the sequence. Independent sampling allows us to condition on whether selected
terms are included without changing the distribution of the
remaining sum. For a normalized sequence $x_1,\ldots,x_n$, let $B\subseteq[n]$
be a $p$-random set, formed by including each index independently
with probability $p=k/n$.
To transfer estimates back to the uniform model, we couple $B$
with a uniformly chosen $k$-set $K$ of $[n]$
(Lemma~\ref{lem:sampling-transfer}).
This yields the following key criterion for the desired
bound on nonnegative $k$-sums in terms of a tail probability for $x(B)$, which we prove in Section \ref{seccouplinglemma}.

\begin{lemma}\label{corocouplinggoal}
	Let $n$ and $k$ be positive integers with $k\leq n$, and let
	$x_1,\ldots,x_n$ be a normalized sequence.
	Put $p=k/n$ and let $B$ be a $p$-random subset of $[n]$.
	If there exists $\varepsilon>0$ such that
	\[
	\prob\bigl(x(B)>\varepsilon\bigr)
	\geq p+\frac1{\varepsilon^2\sqrt n},
	\]
	then more than $\binom{n-1}{k-1}$ of the $k$-subsets
	of $[n]$ are positive.
\end{lemma}

For the criterion to apply, $x(B)$ must in particular be
positive with probability greater than $p$.
Let $B_i$ be the indicator of $i\in B$, put $q=1-p$, and write
\[
W=x(B)=\sum_{i=1}^n x_i(B_i-p).
\]

To estimate its upper tail, we adapt Han's \emph{cap-move}
formulation~\cite{Han2026} of the coordinate-deletion argument in
Ling's proof of Samuels' conjecture~\cite{Ling2026}.
More precisely, consider the sum $S=\sum_{i=1}^N X_i$ of independent
nonnegative random variables with finite support.
Given $\lambda>\E S$, one can bound $\prob(S<\lambda)$ from below
by a sequence of cap-move operations. For simplicity, assume that each
$X_i$ is a positive multiple of a Bernoulli variable. In this case,
the moves amount to deleting the summands in a suitable order.
Write $S_0=S$, and let $S_j$ be the sum remaining after $j$ deletions.
We choose the order so that $\E[S_j\mid S_j<\lambda]$ does not
increase with $j$. This allows us to use the initial gap
$\lambda-\E[S\mid S<\lambda]$ to bound each ratio
$\prob(S_{j-1}<\lambda)/\prob(S_j<\lambda)$ from below.
Since $S_N=0$, the product of these ratios is precisely
$\prob(S<\lambda)$. Crucially, for weighted Bernoulli variables, we show that
the required order exists for every positive $\lambda$, including
thresholds below the mean. The argument yields 
Lemma~\ref{gl:deletion}.

To apply this lemma to $W$, we write $W=\E S-S$, where $S$ is a sum
of independent nonnegative two-point random variables satisfying
$\max_i\E X_i=\Gamma_p:=\max\{qx_1,p(-x_n)\}$.
Here $\Gamma_p$ is the largest possible positive contribution of
a single summand of $W$.
For $t\geq0$ with $\prob(W>t)>0$, we take
$\lambda=\E S-t>0$. Then $\{S<\lambda\}=\{W>t\}$, and the gap becomes $r=\E[W-t\mid W>t]$. Therefore,  
Lemma~\ref{gl:deletion} gives the bound on
$\prob(W>t)$ in terms of $\Gamma_p$ and $r$ stated in
Lemma~\ref{v3:deletion-cap}\,\textup{(i)}.
Taking $\lambda=\E S+t$ and using $\E W=0$ also gives the bound
on $\prob(W>-t)$ in part~\textup{(ii)}.

Combining part~\textup{(i)} with moment estimates gives
$\prob(W>\varepsilon)>pq-O(\varepsilon)$ for small positive
$\varepsilon$, with an absolute error constant for
$1/5\leq p\leq4/5$ (Proposition~\ref{gl:pq}).
We use this estimate to count nonnegative $k$-sets in the complement
of a negative $k$-set containing $1$. This also yields the sharp bound
$\prob(W>0)\geq pq$ in Theorem~\ref{thm:bernoulli-positive}.

\subsection{Outline of the proof of Theorem \ref{gl:main}}\label{subsec:thm12-outline}

We now outline the proof of Theorem~\ref{gl:main}.
The reductions in Section~\ref{np:sec-structure} allow us to work with
a normalized sequence and assume $(4-\delta)k\leq n\leq5k$,
where $\delta>0$ is sufficiently small and $k$ is sufficiently large.
Put $\eta=(4-\delta)^{-1}-1/4$, so $1/5\leq p\leq1/4+\eta$.
If every $k$-set containing $1$ is nonnegative, the lower bound and
its equality case follow directly.
We therefore assume that the negative link $\mathcal A$ is nonempty
and, for a contradiction, that at most $\binom{n-1}{k-1}$ of the
$k$-sets are nonnegative.
With $\varepsilon=n^{-1/6}$, Lemma~\ref{corocouplinggoal} gives
$\prob(W>\varepsilon)<p+\varepsilon$. Under this assumption, Lemma~\ref{np:cap-consequences} gives $qx_1\geq p(-x_n)$, $-x_n\leq\frac{q}{1-2p}x_1+O(\varepsilon)$ and $x_1\geq\frac13-O(\eta+\varepsilon)$. In particular, $x_1$ is bounded away from zero, and $qx_1$
is the largest possible positive contribution of a single
summand to $W$. We distinguish two cases according to whether $x_2\leq x_1/2$
or $x_2>x_1/2$.

Suppose first that $x_2\leq x_1/2$. We set aside the largest term $x_1$ and consider the remaining sum $W_2=\sum_{i=2}^n x_i(B_i-p)$. Here the events $L=\{W_2+qx_1\leq\varepsilon\}$ and $H=\{W_2-px_1>\varepsilon\}$ play the roles of $\mathcal A$ and $\mathcal B$, respectively. We have $\prob(W>\varepsilon)=p-p\prob(L)+q\prob(H)$, so our
assumption gives $q\prob(H)<p\prob(L)+\varepsilon$.
Our aim is to use Lemma~\ref{v3:deletion-cap}\,\textup{(i)} to show
that $\prob(H)$ exceeds $1/4$ by a fixed positive amount.
Since $H\subseteq\{W>\varepsilon\}$, such a bound contradicts
$\prob(W>\varepsilon)<p+\varepsilon\leq1/4+\eta+\varepsilon$.

To apply Lemma~\ref{v3:deletion-cap}\,\textup{(i)}, we estimate the
conditional mean $r:=\E[W_2-px_1-\varepsilon\mid H]$.
We show that $r\geq qx_1\left(\frac1p-\frac1{\prob(L)}\right)-O(\varepsilon)$. Crucially, improving the lower bound on $\prob(L)$ strengthens the estimate for $r$ and hence the bound on $\prob(H)$. To obtain a first lower bound on $\prob(L)$, we return to the
negative link $\mathcal A$ in Claim~\ref{gl:spectral}.
For each $A\in\mathcal A$, the terms outside $A\cup\{1\}$ have
positive sum. Proposition~\ref{gl:pq} and the coupling lemma
(Lemma~\ref{lem:sampling-transfer}) therefore give a lower bound
on the number of nonnegative $k$-sets among these terms.
Combining the resulting count of disjoint pairs with a spectral
estimate, and then applying the coupling lemma, we obtain
$\prob(L)\geq1/3-O(\eta+\varepsilon)$.

The lower bound on $\prob(L)$ gives $r\geq qx_1-O(\eta+\varepsilon)$,
and the first application of Lemma~\ref{v3:deletion-cap}\,\textup{(i)}
yields $\prob(H)\geq1/6-O(\eta+\varepsilon)$.
Although the lower bound on $\prob(H)$ is not yet sufficient for
a contradiction, the relation $q\prob(H)<p\prob(L)+\varepsilon$
now gives $\prob(L)\geq1/2-O(\eta+\varepsilon)$.
The improved estimate on $\prob(L)$ raises the bound on $r$ to
$2qx_1-O(\eta+\varepsilon)$.
We can therefore apply Lemma~\ref{v3:deletion-cap}\,\textup{(i)}
a second time to obtain $\prob(H)\geq135/512-O(\eta+\varepsilon)$.
Since $135/512>1/4$, we obtain the required contradiction for
sufficiently small $\eta$ and sufficiently large $k$.

Now suppose that $x_2>x_1/2$.
We set aside both large positive terms and consider
$W_3=\sum_{i=3}^n x_i(B_i-p)$.
In this case, we prove the stronger bound
$\prob(W>\eta p)>(1+\eta)p$
(Theorem~\ref{thm:two-positive-bernoulli}). For the rest of this case, put $\varepsilon=\eta p$ and suppose that the stronger bound does not hold. Our aim is to show that $W_3$ must concentrate near $\pm x_1/2$. More precisely, we show that $\E[(W_3^2-x_1^2/4)^2]$ tends to zero with $\eta$. This will contradict the lower bound obtained from the fourth moment formula in Lemma \ref{lemmamomentW}.

We express the assumed tail bound in terms of $W_3$ by averaging
over the four choices of $B_1$ and $B_2$.
For a fixed value $W_3=w$, put
$F(w)=\prob\bigl(w+x_1B_1+x_2B_2>p(x_1+x_2)+\varepsilon\bigr)-p$,
so that $\prob(W>\varepsilon)-p=\E F(W_3)\leq\varepsilon$.
To make use of this bound, we compare $F(w)$ with the line
$\ell(w)=2pqw/x_1$ (see Figure~\ref{fig:two-weights}).
Consider the intervals $I=(-q(x_1+x_2)+\varepsilon,\,-qx_1+px_2+\varepsilon]$ and $J=(px_1-qx_2+\varepsilon,\,p(x_1+x_2)+\varepsilon]$, and define the events $T=\{W_3\notin I\cup J\}$ and
$T^c=\{W_3\in I\cup J\}$.
The intervals $I$ and $J$ are precisely those on which the choice
of $B_2$ affects whether $W>\varepsilon$, with $B_1=1$ and
$B_1=0$, respectively.
We estimate $\E[(W_3^2-x_1^2/4)^2]$ by considering the
contributions from $T$ and $T^c$ separately.

Using the exchange inequality in Lemma~\ref{gl:threshold}
together with the comparison between $F$ and $\ell$, we show
that $\prob(T)=O(\eta)$.
Since $W_3$ has a uniformly bounded eighth moment,
Cauchy--Schwarz bounds the contribution from $T$ by
$O(\sqrt{\eta})$. On $T^c$, the quantity $(W_3^2-x_1^2/4)^2$ is bounded by a
constant multiple of $|F(W_3)-\ell(W_3)|$. Using the estimates for $F-\ell$ and the assumed bound on
$\E F(W_3)$, we obtain an $O(\eta)$ contribution from $T^c$. By adding the two contributions, we have $\E[(W_3^2-x_1^2/4)^2]=O(\sqrt{\eta})$. However, the fourth moment formula in
Lemma~\ref{lemmamomentW}\,\textup{(i)}, together with the lower bound
on $x_1$, gives a fixed positive lower bound for the same
expectation. This is a contradiction for sufficiently small $\eta$.

\section{Preliminaries}\label{v3:sec-tools}
\subsection{Two partial results for $A(n,k)$}
We begin with two useful partial results for $A(n,k)$. The first, due to Bier and Manickam~\cite{Bier-Manickam},
states that $A(n,k)=\binom{n-1}{k-1}$ whenever $k$ divides $n$.
The second, due to Manickam and Mikl\'os~\cite{Manickam-Miklos},
states that $A(n,k)=\binom{n-1}{k-1}$ implies
$A(n+k,k)=\binom{n+k-1}{k-1}$.
We give proofs of both results and characterize equality
using the classical Erd\H{o}s--Ko--Rado theorem.

\begin{theorem}[\cite{EKR,HM}]\label{ekr}
	If $n\geq2k$ and $\mathcal F\subseteq\binom{[n]}k$ is intersecting, then
	\[
	|\mathcal F|
	\leq\binom{n-1}{k-1}.
	\]
	Moreover, for $n>2k$, equality holds if and only if $\mathcal F=
	\left\{F\in\binom{[n]}k:i\in F\right\}$ for some $i\in[n]$.
\end{theorem}
\begin{lemma}\label{sol:divisible}
	Let $k\mid n$. Then $A(n,k)=\binom{n-1}{k-1}$. Moreover, if $n>2k$, then every sequence attaining this minimum has a unique largest
	term, and the nonnegative $k$-sums are precisely those involving the largest term.
\end{lemma}
\begin{proof}
	Let $x_1\geq x_2\geq\cdots\geq x_{n}$	with $\sum_ix_i\geq0$. Put $n=rk$, and let $\mathcal{H}$ be the $r$-uniform hypergraph with vertex
	set $\binom{[n]}k$ whose edges are the partitions of $[n]$ into blocks of size $k$. Clearly, $\mathcal{H}$ is regular. Write $d$ for its degree.
	By double counting, we have
	\[
	d\binom nk=\sum_{A\in V(\mathcal{H})}d_\mathcal{H}(A)=r|E(\mathcal{H})|.
	\]
	Write $\mathcal{F}=\{F\in\binom{[n]}k:x(F)\geq0\}$ for the family of nonnegative $k$-sets.
	Since $\sum_i x_i\geq0$, every edge of $\mathcal{H}$ contains at least one
	member of $\mathcal{F}$. Hence
	\[
	d|\mathcal{F}|=\sum_{F\in \mathcal{F}}d_\mathcal{H}(F)
	=\sum_{e\in E(\mathcal{H})}|e\cap\mathcal{F}|\geq|E(\mathcal{H})|,
	\]
	and therefore
	\[
	|\mathcal{F}|\geq\frac{|E(\mathcal{H})|}{d}
	=\frac1r\binom nk=\binom{n-1}{k-1}.
	\]
	
	Suppose now that $n>2k$ and equality holds. Then every edge of
	$\mathcal{H}$ contains exactly one member of $\mathcal{F}$. Since any two disjoint
	$k$-sets can be extended to a partition of $[n]$ into $k$-sets,
	$\mathcal{F}$ is intersecting. By the equality case of Theorem \ref{ekr}, $\mathcal{F}$ consists of all
	$k$-sets containing some $c\in[n]$. To identify $c$, fix $j\ne c$ and choose a $(k-1)$-set
	$T\subseteq[n]\setminus\{c,j\}$. Since $T\cup\{c\}$ belongs to
	the family and $T\cup\{j\}$ does not, 
	\[
	x(T)+x_c\geq 0>x(T)+x_j.
	\]
	Thus $x_c>x_j$ for every $j\ne c$. Hence
	$c=1$ and $x_1>x_2$, and thus the nonnegative $k$-sets are exactly
	those containing $1$.
\end{proof}
\begin{lemma}\label{v3:propagation}
	Let $n>k$ with 
	$A(n,k)=\binom{n-1}{k-1}$. Then $A(n+k,k)=\binom{n+k-1}{k-1}$. Moreover, every sequence attaining this minimum has a unique largest
	term, and the nonnegative $k$-sums are precisely those involving the largest term. 
\end{lemma}
\begin{proof}
	Let $x_1\geq x_2\geq\cdots\geq x_{n+k}$	with $\sum_ix_i\geq0$. We need to prove that the number $M$ of nonnegative $k$-subsets (note that they are subsets of $[n+k]$) is at least $\binom{n+k-1}{k-1}$. For each negative $k$-set, its complement is positive and has size $n$. So by our assumption that  $A(n,k)=\binom{n-1}{k-1}$, the remaining terms contain at least $\binom{n-1}{k-1}$ nonnegative
	$k$-sums. On the other hand, a nonnegative $k$-set is certainly disjoint from at
	most $\binom nk$ negative $k$-sets. Therefore,
	\[
	\left(\binom{n+k}k-M\right)\binom{n-1}{k-1}
	\leq M\binom nk.
	\]
	It follows that $M\geq\frac{k}{n+k}\binom{n+k}k=\binom{n+k-1}{k-1}$.
	
	Now suppose equality holds. Then every nonnegative $k$-set is
	disjoint from exactly $\binom{n}{k}$ negative $k$-sets, namely, every $k$-set that is  disjoint from a nonnegative $k$-set must be negative. So the
	nonnegative $k$-sets form an intersecting family in $\binom{[n+k]}{k}$ with size  $\binom{(n+k)-1}{k-1}$. Then by Theorem \ref{ekr} and the same argument as in the proof of Lemma \ref{sol:divisible}, its members are precisely the $k$-sets containing $1$.
\end{proof}
\subsection{Disjoint pairs and the negative link}
\label{v3:sec-negative-link}

We first recall some standard notation for the Johnson scheme.
For nonnegative integers $a,b$ and $n$ with $a,b\leq n$, the
\emph{inclusion matrix} $W_{ab}$ and the \emph{disjointness matrix}
$\overline W_{ab}$ are zero-one matrices with rows indexed by
$\binom{[n]}a$ and columns indexed by $\binom{[n]}b$.
The $(A,B)$-entry of $W_{ab}$ is $1$ if and only if $A\subseteq B$,
and that of $\overline W_{ab}$ is $1$ if and only if
$A\cap B=\varnothing$. Algebraic methods based on these matrices are fundamental tools in extremal set theory, and we refer the reader to the papers~\cite{Huang-Zhao-2017,Lovasz-1979,Wilson-1984} and the monograph~\cite{Godsil-Meagher-book}.
\begin{lemma}\label{lemmaidentitymtx}
Let $a,b,c$ and $n$ be integers with $0\leq a\leq b\leq c\leq n$. The following hold.
\begin{itemize}
\item[\rm(i)]$W_{ab}W_{bc}=\binom{c-a}{b-a}W_{ac}$.
\item[\rm(ii)]$W_{ab}\overline W_{bc}
=\binom{n-a-c}{b-a}\overline W_{ac}.$
\item[\rm(iii)]$\overline W_{ab}^{\mathsf T}
=\sum_{i=0}^a(-1)^i W_{ib}^{\mathsf T}W_{ia}.$
\end{itemize}
\end{lemma}
\begin{proof}
For (i) and (ii), fix an $a$-set $A$ and a $c$-set $C$.
The $(A,C)$-entry of $W_{ab}W_{bc}$ counts the $b$-sets $B$
with $A\subseteq B\subseteq C$. If $A\subseteq C$, there are
$\binom{c-a}{b-a}$ such sets, since the remaining $b-a$ elements
of $B$ can be chosen from $C\setminus A$. Otherwise there are
none. This proves (i). For (ii), the $(A,C)$-entry of $W_{ab}\overline W_{bc}$ counts
the $b$-sets that contain $A$ and are disjoint from $C$. There
are none if $A\cap C\ne\varnothing$. If $A$ and $C$ are disjoint,
we choose the remaining $b-a$ elements outside $A\cup C$, giving
$\binom{n-a-c}{b-a}$ choices, as required.

For (iii), fix a $b$-set $B$ and an $a$-set $A$, and let
$r=|A\cap B|$. In the product $W_{ib}^{\mathsf T}W_{ia}$, an
$i$-set contributes $1$ to the $(B,A)$-entry precisely when it is
contained in both $B$ and $A$. Thus this entry counts the
$i$-subsets of $A\cap B$. There are $\binom{r}{i}$ such subsets
for $i\leq r$ and none for $i>r$, so the $(B,A)$-entry of the
right-hand side of (iii) is $
\sum_{i=0}^{r}(-1)^i\binom{r}{i}$. If $r=0$, the sum consists of the single term $1$. If $r>0$, it
equals $(1-1)^r=0$ by the binomial theorem. Hence this entry is $1$
if $A$ and $B$ are disjoint and $0$ otherwise, as required.
\end{proof}

For $0\leq j\leq r\leq n/2$, let
$U_j^{(r)}=\operatorname{row}(W_{jr})$, identifying each row
with its transpose. Set $U_{-1}^{(r)}=\{0\}$ and define
\[
V_j^{(r)}=U_j^{(r)}\cap\bigl(U_{j-1}^{(r)}\bigr)^\perp,\;j=0,1,\ldots,r.
\]
By Lemma \ref{lemmaidentitymtx} (i), $U_{j-1}^{(r)}\subseteq U_j^{(r)}$ for $j\leq r$, and then we have the orthogonal decomposition
\[
\mathbb R^{\binom nr}
=V_0^{(r)}\oplus V_1^{(r)}\oplus\cdots\oplus V_r^{(r)}.
\]
In particular, $V_0^{(r)}$ is spanned by $\mathbf 1_r$.

For families $\mathcal{A}$ and $\mathcal{B}$, write 
\begin{equation}\label{equdefD}
D(\mathcal A,\mathcal B)
=\bigl|\{(A,B)\in\mathcal A\times\mathcal B:
A\cap B=\varnothing\}\bigr|
\end{equation}
for the number of ordered disjoint pairs, and write
\begin{equation}\label{equdefI}
I(\mathcal A,\mathcal B)
=\bigl|\{(A,B)\in\mathcal A\times\mathcal B:
A\subseteq B\}\bigr|
\end{equation}
for the number of ordered containment pairs. Recall that the families in \eqref{equdeffamilyab} are
cross-Sperner, so $I(\mathcal A,\mathcal B)=0$.
We shall give a spectral upper bound on 
$D(\mathcal A,\mathcal B)+\lambda I(\mathcal A,\mathcal B)$, and then 
choose a suitable $\lambda$ to obtain a stronger bound on $D(\mathcal A,\mathcal B)$.

\begin{proposition}\label{lemmakey}
	Let $m,a,b$ be integers with $b\geq a\geq2$ and $m\geq a+b$. Let $\mathcal A\subseteq\binom{[m]}a$ and $\mathcal B\subseteq\binom{[m]}b$, and write 
	$\rho_a=|\mathcal A|/\binom ma$ and $\rho_b=|\mathcal B|/\binom mb$. With $\ell(\lambda):=\binom{m-a}{b}+\lambda\binom{m-a}{b-a}$,
	\begin{align}\label{eq:first-space-count}
		\left|D(\mathcal A,\mathcal B)+\lambda I(\mathcal A,\mathcal B)
		-\ell(\lambda)|\mathcal A|\rho_b\right|^2\nonumber&\leq\max\{\eta_1,\eta_2\}
		|\mathcal A||\mathcal B|(1-\rho_a)(1-\rho_b)\;\;\mbox{for}\;\lambda\geq0.
	\end{align}
	Here $\lambda_j=\binom{m-b-j}{a-j}\binom{m-a-j}{b-j}$, $\mu_j=\binom{b-j}{a-j}\binom{m-a-j}{b-a}$ and  $\eta_j=\bigl((-1)^j\sqrt{\lambda_j}+\lambda\sqrt{\mu_j}\bigr)^2$ for $j=1,2$.
\end{proposition}

\begin{proof}
	Let $\chi_{\mathcal A}$ and $\chi_{\mathcal B}$ be the indicator vectors of $\mathcal A$ and $\mathcal B$, respectively. Then
	\begin{equation*}
		D(\mathcal A,\mathcal B)=\chi_{\mathcal A}^{\mathsf T}\overline W_{ab}\chi_{\mathcal B}\;\;\;\;\mbox{and}\;\;\;\;I(\mathcal A,\mathcal B)=\chi_{\mathcal A}^{\mathsf T}W_{ab}\chi_{\mathcal B}.
	\end{equation*}	
	So we retain both counts by introducing the matrix $K:=\overline W_{ab}+\lambda W_{ab}$, which yields
	\[
	D(\mathcal A,\mathcal B)+\lambda I(\mathcal A,\mathcal B)
	=\chi_{\mathcal A}^{\mathsf T}K\chi_{\mathcal B}.
	\]
	
	Write $\chi_{\mathcal A}=\alpha_0+\alpha_1+\cdots+\alpha_a$, where
	$\alpha_j\in V_j^{(a)}$. The entries of $\chi_{\mathcal A}$ have average $\rho_a$, and thus its component in $V_0^{(a)}=\langle\mathbf1_a\rangle$
	is $\alpha_0=\rho_a\mathbf1_a$.
	Put $f=\alpha_1+\cdots+\alpha_a$. Similarly, we have the decomposition  $\chi_{\mathcal B}=\rho_b\mathbf 1_b+g$, where
	$g\perp\mathbf 1_b$. By a direct computation,
	\begin{align}
		\|f\|^2&=\|\chi_\mathcal{A}-\rho_a\mathbf 1_a\|^2=\|\rho_a\mathbf 1_a\|^2+\|\chi_\mathcal{A}\|^2-2\langle\chi_\mathcal{A},\rho_a\mathbf 1_a\rangle\nonumber\\
		&=\rho_a^2\binom{m}{a}+|\mathcal{A}|-2\rho_a|\mathcal{A}|=|\mathcal{A}|(1-\rho_a).\label{equnormf}
	\end{align}	
	Similarly, $\|g\|^2=|\mathcal{B}|(1-\rho_b)$.
	
	Observe that each row of $K$ has sum $\ell(\lambda)=\binom{m-a}b+\lambda\binom{m-a}{b-a}$,
	and its column sums also coincide. Also, $f$ and $g$ are orthogonal
	to the respective all-one vectors. It follows that
	\begin{align*}
		D(\mathcal A,\mathcal B)+\lambda I(\mathcal A,\mathcal B)
		&=(\rho_a\mathbf 1_a+f)^{\mathsf T}K(\rho_b\mathbf 1_b+g)=\ell(\lambda)|\mathcal A|\rho_b+f^{\mathsf T}Kg.
	\end{align*}
	By Cauchy--Schwarz, 
	\begin{equation*}
		|f^{\mathsf T}Kg|^2\leq\|K^{\mathsf T}f\|^2\cdot\|g\|^2.
	\end{equation*}
	We combine this with $\|f\|^2=|\mathcal A|(1-\rho_a)$
	and $\|g\|^2=|\mathcal B|(1-\rho_b)$ to reduce the proof to
	\begin{equation}\label{equgoal}
		\|K^{\mathsf T}f\|^2\leq\max\{\eta_1,\eta_2\}\|f\|^2.
	\end{equation}
	
	Let us proceed by considering the matrix 
	\begin{equation}\label{eq:KK'decomp}
		KK^{\mathsf T}=\overline W_{ab}\overline W_{ab}^{\mathsf T}+\lambda^2W_{ab}W_{ab}^{\mathsf T}+\lambda(\overline W_{ab}W_{ab}^{\mathsf T}+W_{ab}\overline W_{ab}^{\mathsf T}).
	\end{equation}
	For simplicity, write $M=\overline W_{ab}\overline W_{ab}^{\mathsf T}$ and $Q=W_{ab}W_{ab}^{\mathsf T}$. By Lemma \ref{lemmaidentitymtx} (ii), we get
	\[
	MW_{ja}^{\mathsf T}
	=\binom{m-b-j}{a-j}
	\overline W_{ab}\overline W_{jb}^{\mathsf T}\;\;\;\;\mbox{for}\;j=0,1,\ldots,a.
	\]
	The $(A,J)$-entry of
	$\overline W_{ab}\overline W_{jb}^{\mathsf T}$ counts the
	$b$-sets disjoint from $A\cup J$, and so it equals
	$\binom{m-a-j+|A\cap J|}b$. By expanding this by Vandermonde's identity and using the definition of the $W_{hj}$'s, we obtain
	\[
	MW_{ja}^{\mathsf T}
	=\binom{m-b-j}{a-j}
	\sum_{h=0}^j\binom{m-a-j}{b-h}
	W_{ha}^{\mathsf T}W_{hj}.
	\]
	Hence $M$ preserves each $U_j^{(a)}$ and
	$(M-\lambda_j I)U_j^{(a)}\subseteq U_{j-1}^{(a)}$, where
	\begin{equation}\label{eq:wilson-disjoint-spectrum}
		\lambda_j=\binom{m-b-j}{a-j}\binom{m-a-j}{b-j}.
	\end{equation}
	For fixed $z\in V_j^{(a)}$, the vector $Mz-\lambda_jz$ lies in $U_{j-1}^{(a)}$. On the other hand, it also belongs to $(U_{j-1}^{(a)})^\perp$ as $M$ is symmetric and preserves $U_{j-1}^{(a)}$. Thus $Mz-\lambda_jz=0$, and so $\lambda_j$ is the eigenvalue of $M$ on $V_j^{(a)}$. Next, let us consider $Q=W_{ab}W_{ab}^{\mathsf T}$. By Lemma \ref{lemmaidentitymtx} (i), we have 
	$$QW_{ja}^{\mathsf T}=\binom{b-j}{a-j}W_{ab}W_{jb}^{\mathsf T}\;\;\;\;\mbox{for}\;j=0,1,\ldots,a.$$
	Here the $(A,J)$-entry of $W_{ab}W_{jb}^{\mathsf T}$ counts
	$b$-sets containing $A\cup J$, which equals $\binom{m-a-j+|A\cap J|}{m-b}$. By the same argument, we derive that
	\[
	QW_{ja}^{\mathsf T}
	=\binom{b-j}{a-j}
	\sum_{h=0}^j\binom{m-a-j}{m-b-h}
	W_{ha}^{\mathsf T}W_{hj},
	\]
	and $V_j^{(a)}$ is an eigenspace of $Q$ corresponding to
	\begin{equation}\label{eq:wilson-inclusion-spectrum}
		\mu_j=\binom{b-j}{a-j}\binom{m-a-j}{b-a}.
	\end{equation}
	
	Next, the same argument applies to $\overline W_{ab}W_{ab}^{\mathsf T}$. Note that its $(A,A')$ entry counts $b$-sets $B$ with $A'\subseteq B$ and $A\cap B=\emptyset$. It is zero unless
	$A\cap A'=\varnothing$. Otherwise, the remaining $b-a$ points
	are chosen outside $A\cup A'$. It follows that
	\[
	\overline W_{ab}W_{ab}^{\mathsf T}
	=\binom{m-2a}{b-a}\overline W_{aa}.
	\]
	By Lemma \ref{lemmaidentitymtx} (ii) and (iii), we get
	\[
	\overline W_{aa}W_{ja}^{\mathsf T}
	=\binom{m-a-j}{a-j}\sum_{h=0}^j(-1)^h W_{ha}^{\mathsf T}W_{hj}\;\;\;\;\mbox{for}\;j=0,1,\ldots,a.
	\]
	Note that $W_{jj}=I$. The same argument shows that $\overline W_{aa}$ has eigenvalue $(-1)^j\binom{m-a-j}{a-j}$ on $V_j^{(a)}$. So $\overline W_{ab}W_{ab}^{\mathsf T}$ has eigenvalue $(-1)^j\binom{m-2a}{b-a}\binom{m-a-j}{a-j}$ on $V_j^{(a)}$. We observe that $\lambda_j\mu_j$ equals
	\begin{align*}
	\binom{m-a-j}{b-a}\binom{m-b-j}{a-j}\binom{m-a-j}{b-j}\binom{b-j}{a-j}=\left(\binom{m-2a}{b-a}\binom{m-a-j}{a-j}\right)^2.
	\end{align*}
	Therefore, the eigenvalue is $(-1)^j\sqrt{\lambda_j\mu_j}$. 
	We now substitute the eigenvalues of $M$, $Q$ and
	$\overline W_{ab}W_{ab}^{\mathsf T}$ into~\eqref{eq:KK'decomp}. Hence, the eigenvalue of $KK^{\mathsf T}$ on $V_j^{(a)}$ is
	\begin{equation*}
		\eta_j=\bigl((-1)^j\sqrt{\lambda_j}+\lambda\sqrt{\mu_j}\bigr)^2.
	\end{equation*}
	For $1\leq j<a$, the formulas
	\eqref{eq:wilson-disjoint-spectrum} and
	\eqref{eq:wilson-inclusion-spectrum} give
	\[
	\frac{\lambda_{j+1}}{\lambda_j}
	=\frac{(a-j)(b-j)}{(m-b-j)(m-a-j)}
	\leq1\;\;\;\;\mbox{and}\;\;\;\;\frac{\mu_{j+1}}{\mu_j}
	=\frac{(a-j)(m-b-j)}{(b-j)(m-a-j)}
	\leq1.
	\]
	Here both upper bounds follow from $m\geq a+b$ and $b\geq a$. Hence, for $2\leq j\leq a$,
	\[
	\sqrt{\eta_j}
	=\left|(-1)^j\sqrt{\lambda_j}+\lambda\sqrt{\mu_j}\right|
	\leq\sqrt{\lambda_j}+\lambda\sqrt{\mu_j}
	\leq\sqrt{\lambda_2}+\lambda\sqrt{\mu_2}
	=\sqrt{\eta_2}.
	\]
	It follows that
	\[
	\|K^{\mathsf T}f\|^2
	=\sum_{i=1}^a\eta_i\|\alpha_i\|^2
	\leq\max\{\eta_1,\eta_2\}\sum_{i=1}^a\|\alpha_i\|^2
	=\max\{\eta_1,\eta_2\}\|f\|^2,
	\]
	which proves \eqref{equgoal}.
\end{proof}
The following lemma allows us to show that if a normalized sequence
has few nonnegative $k$-sums, then a positive proportion of the $k$-sets containing $1$ are
negative. This estimate plays a key role in
the proofs of Theorems~\ref{thmmain} and~\ref{gl:main}.
\begin{lemma}\label{lem:negative-link-density}
	Let $k\geq3$ and $n\geq3k$, and let
	$x_1,\ldots,x_n$ be normalized. Let $\mathcal A$ be its negative link, and write $\rho_a=|\mathcal{A}|/\binom{n-1}{k-1}$ and $v=k/(n-k)$.
	Suppose that $\mathcal A\ne\varnothing$ and that at most
	$\binom{n-1}{k-1}$ of the $k$-subsets have nonnegative sum.
	If there exists $L>0$ such that, for every $A\in\mathcal A$,
	the set $[n]\setminus(A\cup\{1\})$ contains more than
	$L\binom{n-k}{k}$ nonnegative $k$-subsets, then
	\[
	\frac{L}{v}
	<
	\left(1+\frac{v(1-v)}2\right)\rho_a
	+\frac{(1+v)\sqrt v}{2}
	\sqrt{(1-\rho_a)(1-v\rho_a)}.
	\]
\end{lemma}
\begin{proof}
	Recall the definition of $\mathcal B$ from \eqref{equdeffamilyab}. Write $\rho_b=|\mathcal B|/\binom{n-1}{k}$. Note that the number of nonnegative $k$-subsets is
	$\binom{n-1}{k-1}-|\mathcal A|+|\mathcal B|$.
	Hence $|\mathcal B|\leq|\mathcal A|$, and so
	$\rho_b\leq v\rho_a$. Recall from \eqref{equdefD} that $D(\mathcal{A},\mathcal{B})$ denotes the number of disjoint pairs. Our hypothesis gives
	$D(\mathcal A,\mathcal B)>L|\mathcal A|\binom{n-k}{k}$.
	
	Put $h=(1-v)/2$ and $\lambda=hv\binom{n-k}{k}/(n-k)$ for short.
	We apply Proposition~\ref{lemmakey} with $m=n-1$, $a=k-1$,
	$b=k$, and this value of $\lambda$.
	If $A\in\mathcal A$ and $i\in[n]\setminus(A\cup\{1\})$, then
	$x(A\cup\{i\})\leq x(A)+x_1<0$.
	Thus $I(\mathcal A,\mathcal B)=0$. Write $N=n-k$ for short. Let us estimate the eigenvalues  $\lambda_j=\binom{N-1-j}{k-1-j}\binom{N-j}{k-j}$,
	$\mu_j=(k-j)(N-j)$ and
	$\eta_j=((-1)^j\sqrt{\lambda_j}+\lambda\sqrt{\mu_j})^2$
	for $j=1,2$. For the second eigenvalue, 
	\[
	\frac{\lambda_2}{v\binom Nk^{\!2}}
	=\frac{(k-1)(k-2)}{(N-1)(N-2)}
	\frac{k(k-1)}{N(N-1)}
	\leq v^4
	\;\;\;\;\mbox{and}\;\;\;\;
	\frac{\lambda^2\mu_2}{v\binom Nk^{\!2}}
	=\frac{h^2v(k-2)(N-2)}{N^2}
	\leq h^2v^2.
	\]
	Thus $\eta_2/(v\binom Nk^2)\leq v^2(v+h)^2
	=v^2(1+v)^2/4$.
	For the first one, 
	\[
	\frac{\eta_1}{v\binom Nk^{\!2}}
	=v^2\frac{1-1/k}{1-v/k}
	\left(1-h+\frac{hv}{k}\right)^2
	\leq\frac{v^2(1+v)^2}{4}.
	\]
	To verify the inequality, we substitute $h=(1-v)/2$ and multiply both sides of the inequality by $4(k-v)/(v^2(1-v))$. Then the resulting difference is
	\[
	\begin{aligned}
		&\frac{(k-v)(1+v)^2}{1-v}-\frac{k-1}{1-v}\left(1+v+\frac{v(1-v)}{k}\right)^2=1-v^2+
		\frac{v(v^2+v+2)}{k}+\frac{v^2(1-v)}{k^2}>0.
	\end{aligned}
	\]
	It follows that
		\begin{align}
			\frac{D(\mathcal A,\mathcal B)}
			{\binom{n-1}{k-1}\binom{n-k}{k}}
			&\leq(1+hv)\rho_a\rho_b+
			\left(
			\frac{\max\{\eta_1,\eta_2\}}{v\binom{n-k}{k}^{\!2}}
			\rho_a(1-\rho_a)\rho_b(1-\rho_b)
			\right)^{1/2}\nonumber\\
			&\leq(1+hv)\rho_a\rho_b+
			\frac{v(1+v)}2
			\sqrt{\rho_b(1-\rho_b)\rho_a(1-\rho_a)}.\label{eq:negative-link-disjoint-upper}
		\end{align}
	For the first inequality, we take square roots in the inequality
	of Proposition~\ref{lemmakey} and divide by
	$\binom{n-1}{k-1}\binom Nk$, using
	$\binom{n-1}{k-1}/\binom{n-1}k=v$. Now the right-hand side is nondecreasing in $\rho_b$ on
	$0\leq\rho_b\leq v\rho_a\leq1/2$. On the other hand, we have seen that $D(\mathcal A,\mathcal B)>L|\mathcal A|\binom{n-k}{k}$, so the left-hand side is larger than $L\rho_a$. We replace $\rho_b$ by $v\rho_a$ in
	\eqref{eq:negative-link-disjoint-upper} and compare with the lower bound. Then the desired inequality follows by dividing by $v\rho_a$.
\end{proof}

\subsection{Moment estimates}

For a sequence with nonnegative sum whose least term is small, the remaining terms
have a large positive sum, so we naturally expect them to
contain many nonnegative $k$-sums. We illustrate this with a routine
second moment argument.

\begin{lemma}\label{sol:minimum}
	Let $n\geq5$ and $2\leq k\leq n-2$, and let
	$x_1\geq\cdots\geq x_n$ be a normalized sequence.
	Put $p=k/n$, $q=1-p$ and $v=p/q$. If there exists $g\leq1/v$ such that at most $gp\binom{n}{k}$ of the $k$-subsets of $[n]$
	are nonnegative, then
	\begin{equation}\label{sol:eq-minimum}
		x_n^2\leq
		\frac{g(n-1)(n-k-1)}{gn(n-k-1)+(1-gv)(n-k)(n-2)}
		<\frac{g}{1+g-gv}.
	\end{equation}
	In particular, $x_n^2<3/5$ if $g=1$ and $p\leq1/4$.
\end{lemma}
\begin{proof}
	Suppose there are $c\binom{n}{k}$ nonnegative $k$-subsets. Then $c\leq gp$. Choose $G$ uniformly from $\binom{[n-1]}k$ and put $X=x(G)$. For each $i\in[n-1]$, let $I_i$ be the indicator of $i\in G$,
	so that $X=\sum_{i<n}x_iI_i$. Since $G$ is a uniform $k$-subset
	of $[n-1]$, we have
	\[
	\E I_i=\frac{\binom{n-2}{k-1}}{\binom{n-1}{k}}
	=\frac{k}{n-1}
	\qquad\text{and}\qquad
	\E[I_iI_j]=\frac{\binom{n-3}{k-2}}{\binom{n-1}{k}}
	=\frac{k(k-1)}{(n-1)(n-2)}
	\quad\text{for }i\ne j.
	\]
	By linearity,
	\[
	\E X=\sum_{i<n}x_i\E I_i
	=\frac{k}{n-1}\sum_{i<n}x_i
	=-\frac{kx_n}{n-1}.
	\]
	To compute $\E X^2$,  observe that
	$\sum_{i<n}x_i^2=1-x_n^2$ and
	$2\sum_{i<j<n}x_ix_j=(\sum_{i<n}x_i)^2-\sum_{i<n}x_i^2
	=2x_n^2-1$. Expanding $X^2$ and using $I_i^2=I_i$, we obtain
	\begin{align*}
		\E X^2
		&=\sum_{i<n}x_i^2\E I_i
		+\sum_{1\leq i\neq j<n}x_ix_j\E[I_iI_j]\\
		&=\frac{k}{n-1}(1-x_n^2)
		+\frac{k(k-1)}{(n-1)(n-2)}(2x_n^2-1)\\
		&=\frac{k}{(n-1)(n-2)}
		\bigl(n-k-1-(n-2k)x_n^2\bigr).
	\end{align*}
	
	A proportion $q$ of all $k$-sets do not contain $n$, implying $c\geq q\prob(X\geq0)$. Then $\prob(X\geq0)\leq c/q\leq gv$. By applying
	Cauchy--Schwarz to $X$ and $\mathbf{1}_{\{X\geq0\}}$, we obtain
	\[
	(\E X)^2
	\leq \bigl(\E[X\mathbf{1}_{\{X\geq0\}}]\bigr)^2
	\leq \prob(X\geq0)\E X^2
	\leq gv\,\E X^2.
	\]
	Then by the formulas for $\E X$ and $\E X^2$, we conclude that
	\[
	(n-k)(n-2)x_n^2
	\leq g(n-1)\bigl(n-k-1-(n-2k)x_n^2\bigr).
	\]
	Rearranging gives the first inequality in \eqref{sol:eq-minimum}. The second one is trivial as $(n-k)(n-2)>(n-1)(n-k-1)$.
\end{proof}

We next record two moment inequalities for a general random
variable with mean zero. 
\begin{lemma}\label{lem:general-moments}
	Let $W$ be a random variable with
	$\E W=0$, $\E W^2>0$ and $\E W^4<\infty$.
	Write $z=\E W_+^2/\E W^2$ and
	$\kappa=\E W^4/(\E W^2)^2$.
	Then $0<z<1$ and the following hold.
	\begin{itemize}
		\item[\rm(i)] $
		\E W_+\geq0.5\sqrt{\E W^2/\kappa}.$
		\item[\rm(ii)] $
		\prob(W>0)\kappa\geq z^{-1}-3+3z.$
	\end{itemize}
\end{lemma}

\begin{proof}
	We adapt the proof of~\cite[Lemma 2.2]{HLNZ}.
	Since $\E W=0$ and $\E W^2>0$, both
	$\prob(W>0)$ and $\prob(W<0)$ are positive. Also, $W=W_+-W_-$ and $\E W=0$ yield $\E W_+=\E W_->0$.
	Moreover, both $\E W_+^2$ and $\E W_-^2$ are positive,
	and $W_+^2+W_-^2=W^2$.
	It follows that $0<z<1$ and
	$\E W_-^2=(1-z)\E W^2$.
	By H\"older's inequality with parameters $3/2$ and $3$, we have
	\begin{equation*}
	(\E W_+^2)^3
	=\bigl(\E[W_+^{2/3}W_+^{4/3}]\bigr)^3
	\leq(\E W_+)^2\E W_+^4.
	\end{equation*}
	Similarly,
	$(\E W_-^2)^3\leq(\E W_-)^2\E W_-^4$.
	Since $\E W_+=\E W_-$ and $W_+^4+W_-^4=W^4$,
	we add these inequalities to get
	\begin{equation}\label{equHolder}
	(\E W^2)^3\bigl(z^3+(1-z)^3\bigr)
	=(\E W_+^2)^3+(\E W_-^2)^3
	\leq(\E W_+)^2\E W^4.
	\end{equation}
	From $z^3+(1-z)^3=3(z-1/2)^2+1/4\geq1/4$, we obtain $(\E W_+)^2
	\geq0.25(\E W^2)^3/\E W^4=0.25\E W^2/\kappa$, which proves (i). For (ii), Cauchy--Schwarz gives $
		(\E W_+)^2
		=\bigl(\E[W_+\mathbf1_{\{W>0\}}]\bigr)^2
		\leq\prob(W>0)\E W_+^2$. Combining this with \eqref{equHolder} yields
	\begin{align*}
		\prob(W>0)&\geq\frac{(\E W_+)^2}{\E W_+^2}=\frac{(\E W_+)^2}{z\E W^2}
		\geq\frac{z^3+(1-z)^3}{z}
		\cdot\frac{(\E W^2)^2}{\E W^4}=\left(\frac1z-3+3z\right)\frac1\kappa,
	\end{align*}
	as required.
\end{proof}
The following lemma collects some moment formulas used repeatedly.
\begin{lemma}\label{lemmafourth}
	Let $m\geq4$ and $1\leq\ell<m$.
	Let $y_1,\ldots,y_m$ be a normalized sequence. Choose $A$ uniformly from $\binom{[m]}\ell$, and put
	$W=\sum_{i\in A}y_i$. Then the following hold.
	\begin{itemize}
		\item[\rm(i)]$\E W=0$, $\E W^2=\frac{\ell(m-\ell)}{m(m-1)}$ and $\E W^3=\frac{m-2\ell}{m-2}\tau\E W^2$, where $\tau=\sum_iy_i^3$.
		\item[\rm(ii)] Put $p=\ell/m$, $q=1-p$ and $\beta=\sum_i y_i^4$.
		Then
		\[
		\frac{\E W^4}{(\E W^2)^2}=K_0-\frac{(m-1)(6mpq-m-1)}{pq(m-2)(m-3)}
		\left(\beta-\frac1m\right)\;\;\;\;\mbox{for}\;K_0=\frac{(m-1)(3mpq-2)}{mpq(m-3)}.
		\]
	\end{itemize}	
\end{lemma}
\begin{proof}
	In what follows, all sums are over ordered tuples of distinct indices. For $1\leq j\leq4$, let
	$p_j=\binom{m-j}{\ell-j}/\binom m\ell$ be the probability
	that a fixed $j$-subset is contained in $A$. For $i\in[m]$, let $I_i$ be the indicator of $i\in A$. Then $W=\sum_i y_iI_i$.
	
	By linearity, $\E W=p_1\sum_i y_i=0$. Since $\sum_i y_i=0$, we have
	$\sum_{i,j}y_i y_j=-1$. Hence
	\[
	\E W^2=\sum_iy_i^2\E I_i+\sum_{i,j}y_iy_j\E[I_iI_j]=p_1\sum_i y_i^2+p_2\sum_{i,j}y_i y_j
	=p_1-p_2
	=\frac{\ell(m-\ell)}{m(m-1)}.
	\]
	For $\E W^3$, we use $\sum_{i,j}y_i^2y_j=\left(\sum_iy_i^2\right)\left(\sum_iy_i\right)-\sum_iy_i^3=-\sum_iy_i^3$. Also, by expanding $(\sum_iy_i)^3=0$, we get  $\sum_{i,j,h}y_iy_jy_h=-\sum_iy_i^3-3\sum_{i,j}y_i^2 y_j=2\sum_iy_i^3=2\tau$.
	So 
	\begin{align*}
		\E W^3&=\sum_iy_i^3\E I_i+3\sum_{i,j}y_i^2y_j\E[I_i^2I_j]+\sum_{i,j,h}y_iy_jy_h\E[I_iI_jI_h]\\
		&=(p_1-3p_2+2p_3)\tau=\frac{m-2\ell}{m-2}\tau\E W^2,
	\end{align*}
	where we used $p_2-p_3=\frac{\ell-1}{m-2}(p_1-p_2)$ and $\E W^2=p_1-p_2$.
	
	For $\E W^4$, we first expand the power:
	\begin{align*}
		\E W^4
		&=p_1\sum_i y_i^4
		+4p_2\sum_{i,j}y_i^3y_j
		+3p_2\sum_{i,j}y_i^2y_j^2+
		6p_3\sum_{i,j,h}
		y_i^2y_jy_h
		+p_4\sum_{i,j,h,r}
		y_i y_j y_h y_r.
	\end{align*}
	Using $\sum_i y_i=0$ and $\sum_i y_i^2=1$, we obtain
	\begin{align*}
		\sum_{i\ne j}y_i^3y_j=\sum_i y_i^3\left(\sum_{j\ne i}y_j\right)=-\beta,\;\;\sum_{i\ne j}y_i^2y_j^2=\left(\sum_i y_i^2\right)^2-\sum_i y_i^4
		=1-\beta,\;\mbox{and}
	\end{align*}
	\begin{equation*}
		\sum_{i,j,h}y_i^2y_jy_h=\sum_i y_i^2\left(
		\left(\sum_{j\ne i}y_j\right)^2-\sum_{j\ne i}y_j^2
		\right)=\sum_i y_i^2(2y_i^2-1)=2\beta-1.
	\end{equation*}
	For the last sum, expanding $(\sum_i y_i)^4=0$ in the same way gives
	$$
	0=\beta-4\beta+3(1-\beta)+6(2\beta-1)
	+\sum_{i,j,h,r}
	y_i y_j y_h y_r.$$
	Thus the last sum equals $3-6\beta$. By combining all these four identities, we get
	\begin{align*}
		\E W^4
		&=(p_1-7p_2+12p_3-6p_4)\beta
		+3(p_2-2p_3+p_4)\\
		&=(p_1-p_2)\beta
		+3(p_2-2p_3+p_4)(1-2\beta).
	\end{align*}
	Note that $\E W^2=p_1-p_2=mpq/(m-1)$ and 
	\[
	\frac{p_2-2p_3+p_4}{p_1-p_2}
	=\frac{(\ell-1)(m-\ell-1)}{(m-2)(m-3)}
	=\frac{m^2pq-m+1}{(m-2)(m-3)}.
	\]
	Hence, we divide by $(\E W^2)^2$ and write
	$1-2\beta=(m-2)/m-2(\beta-1/m)$ to obtain
	\begin{align*}
		\frac{\E W^4}{(\E W^2)^2}
		&=\frac{m-1}{mpq}
		\left(
		\frac{3mpq-2}{m-3}
		+\left(1-\frac{6(m^2pq-m+1)}{(m-2)(m-3)}\right)
		\left(\beta-\frac1m\right)
		\right)\\
		&=K_0-\frac{(m-1)(6mpq-m-1)}{pq(m-2)(m-3)}
		\left(\beta-\frac1m\right).
	\end{align*}
	This proves \textup{(ii)}.
\end{proof}

\section{Moment estimates via single exchanges}\label{v3:sec-sixk}
In this section, we use local exchange arguments to derive
moment estimates for random $k$-sums.  Let $i,j\in[n]$ and $P\subseteq[n]$ with $i\in P$ and $j\notin P$. For simplicity, we often write 
$$P-i+j:=(P\setminus\{i\})\cup\{j\}.$$
\subsection{The exchange inequality}
\label{subsec:ordered}
Given an integer $n\geq2$ and real $p\in[0,1]$, define
\begin{equation}\label{equdefGamma}
	\Gamma(u)=\frac{n}{n-1}\left(u+\frac{p(1-p)}{nu}\right),\;u>0.
\end{equation}
\begin{lemma}[Exchange inequality for uniform $k$-sets]\label{lemmaexchangeprob}
	Let $n\geq4$ and $1\leq k< n$, and let $x_1,\ldots,x_n$ be normalized. Choose $A$ uniformly from $\binom{[n]}k$ and put $W=x(A)$. Put $p=k/n$. Fix $u\geq\max\{(1-p)x_1,p(-x_n)\}$ and
	write $\Gamma=\Gamma(u)$ as in~\eqref{equdefGamma}. Then for every $t\in\mathbb R$,
	\begin{equation*}
			\E(W-t)_+^2\leq\left(\E W^2+t\Gamma+\frac{t^2}{n-1}\right)\prob(W>t)+\left(\Gamma-\frac{n-2}{n-1}t\right)\E(W-t)_+.
	\end{equation*}
\end{lemma}
\begin{proof}
	By Lemma~\ref{lemmafourth}\,\textup{(i)}, we have
	$\E W^2=k(n-k)/(n(n-1))=:\sigma^2$. Consider 
	$$\mathcal P=\left\{P\in\binom{[n]}k:x(P)>t\right\}.$$
	We will prove the inequality
	\begin{equation}\label{equlemmatruncatedgoal}
		\sum_{P\in\mathcal{P}}(x(P)^2-\sigma^2)
		\leq\left(\Gamma+\frac{nt}{n-1}\right)
		\sum_{P\in\mathcal P}x(P).
	\end{equation}
	Indeed, since $A$ is chosen uniformly from $\binom{[n]}k$, we have
	$\prob(W>t)=\binom nk^{-1}|\mathcal P|$,
	$\E(W-t)_+=\binom nk^{-1}\sum_{P\in\mathcal P}(x(P)-t)$ and
	$\E(W-t)_+^2=\binom nk^{-1}\sum_{P\in\mathcal P}(x(P)-t)^2$.
	If \eqref{equlemmatruncatedgoal} is established, then by dividing
	the inequality by $\binom nk$ and expanding $x(P)=(x(P)-t)+t$,
	we derive that
	\begin{align*}
		\E(W-t)_+^2&+2t\E(W-t)_++(t^2-\sigma^2)\prob(W>t)\leq\left(\Gamma+\frac{nt}{n-1}\right)
		\bigl(\E(W-t)_++t\prob(W>t)\bigr).
	\end{align*}
	Rearranging proves the desired inequality.
	
	Let us prove \eqref{equlemmatruncatedgoal}. To this end, we will prove
	\begin{equation}\label{eq:drift}
		2(n-1)(x(P)^2-\sigma^2)=\sum_{\substack{i\in P,\;j\notin P}}
		\bigl(h(P)-h(P-i+j)\bigr)\;\;\;\;\mbox{for all}\;P\in\binom{[n]}{k},
	\end{equation}
	where for every $P\in\binom{[n]}k$ 
	\[
	h(P):=x(P)^2+(1-2p)\sum_{i\in P}x_i^2.
	\]
Fix $P\in\binom{[n]}k$. Then by $\sum_i x_i=0$ and $\sum_i x_i^2=1$, it is routine to verify the following identities.
	\begin{align*}
		\sum_{\substack{i\in P,\;j\notin P}}(x_i-x_j)&=(n-k)x(P)-kx([n]\setminus P)
		=nx(P).\\
		\sum_{\substack{i\in P,\;j\notin P}}(x_i-x_j)^2&=(n-k)\sum_{i\in P}x_i^2-2x(P)x([n]\setminus P)+k\sum_{j\notin P}x_j^2\\
		&=(n-2k)\sum_{i\in P}x_i^2+2x(P)^2+k.\\
		\sum_{\substack{i\in P,\;j\notin P}}(x_i^2-x_j^2)&=(n-k)\sum_{i\in P}x_i^2-k\sum_{j\notin P}x_j^2
		=n\sum_{i\in P}x_i^2-k.
	\end{align*}
	For a single pair $(i,j)$ with $i\in P$ and $j\notin P$, it holds that 
	\begin{align}
		h(P)-h(P-i+j)&=x(P)^2-(x(P)-(x_i-x_j))^2+(1-2p)(x_i^2-x_j^2)\nonumber\\
		&=2x(P)(x_i-x_j)-(x_i-x_j)^2+(1-2p)(x_i^2-x_j^2).\label{equlemmatruncateddiff}
	\end{align}
	Therefore, with $(i,j)$ ranging over all these pairs,
	\begin{align*}
		\sum_{i,j}
		\bigl(h(P)-h(P-i+j)\bigr)&=2x(P)\sum_{i,j}(x_i-x_j)
		-\sum_{i,j}(x_i-x_j)^2
		+(1-2p)\sum_{i,j}(x_i^2-x_j^2)\\
		&=2(n-1)x(P)^2-(n-2k)\sum_{i\in P}x_i^2-k+(1-2p)\left(n\sum_{i\in P}x_i^2-k\right)\\
		&=2(n-1)x(P)^2-2k(1-p)=2(n-1)\bigl(x(P)^2-\sigma^2\bigr),
	\end{align*}
	where the last two equalities use
	$n(1-2p)=n-2k$ and $(n-1)\sigma^2=k(1-p)$.
	This proves~\eqref{eq:drift}.
	
	By \eqref{eq:drift}, the desired inequality \eqref{equlemmatruncatedgoal}
	is equivalent to
	\begin{equation}\label{equlemmatruncatedgoal'}
		\sum_{P\in\mathcal P}\sum_{\substack{i\in P,\;j\notin P}}\bigl(h(P)-h(P-i+j)\bigr)
		\leq2\bigl((n-1)\Gamma+nt\bigr)\sum_{P\in\mathcal P}x(P).
	\end{equation}
	For $P\in\mathcal P$, $i\in P$ and $j\notin P$, if $P-i+j\in\mathcal P$, then the contributions of the
	triples $(i,j,P)$ and $(j,i,P-i+j)$ cancel.
	Thus only terms with $P-i+j\notin\mathcal P$ remain.
	For these terms, we have $x(P)>t\geq x(P-i+j)$, implying 
	$x_i>x_j$ and hence $i<j$. Therefore, we define 
	$$\mathcal{P}_{ij}=\{P\in\mathcal{P}:i\in P,\;j\notin P,\; P-i+j\notin\mathcal{P}\},\;1\leq i<j\leq n.$$
	For every $P\in\mathcal P_{ij}$, we have
	$x(P)\leq t+x_i-x_j$. With this, the left-hand side of
	\eqref{equlemmatruncatedgoal'} equals
	\begin{align*}
		\sum_{i<j}\sum_{P\in\mathcal{P}_{ij}}\bigl(h(P)-h(P-i+j)\bigr)&=\sum_{i<j}\sum_{P\in\mathcal{P}_{ij}}(2x(P)(x_i-x_j)-(x_i-x_j)^2+(1-2p)(x_i^2-x_j^2))\\
		&\leq\sum_{i<j}\sum_{P\in\mathcal{P}_{ij}}((x_i-x_j)^2+(1-2p)(x_i^2-x_j^2)+2t(x_i-x_j))\\
		&=2\sum_{i<j}(x_i-x_j)\bigl((1-p)x_i-px_j+t\bigr)|\mathcal{P}_{ij}|.
	\end{align*}
	
	For $i\in[n]$, write $d_i=|\{P\in\mathcal P:i\in P\}|$. Since $x_i\geq x_j$, replacing $j$ by $i$ maps every member of $\mathcal P$ containing $j$ but not $i$ to a member of $\mathcal P$ containing $i$ but not $j$. The sets not paired in this way are precisely those in $\mathcal P_{ij}$. Therefore
	\begin{align*}
		d_i-d_j&=\sum_{P\in\mathcal{P}}\mathbf{1}_{\{i\in P\}}-\sum_{P\in\mathcal{P}}\mathbf{1}_{\{j\in P\}}=|\mathcal{P}_{ij}|\;\;\mbox{for}\;\;1\leq i<j\leq n.
	\end{align*}
	In particular, this yields $d_1\geq\cdots\geq d_n$.
	Since $\sum_i x_i=0$, we also have
	\[
	\sum_{i<j}(x_i-x_j)(d_i-d_j)
	=n\sum_{i=1}^n x_id_i
	-\left(\sum_{i=1}^n x_i\right)
	\left(\sum_{i=1}^n d_i\right)
	=n\sum_{i=1}^n x_id_i.
	\]
We apply Lemma~\ref{lem:ordered} to the nonincreasing sequence
$d_1,\ldots,d_n$ for the terms independent of $t$,
and use the last identity for the terms involving $t$:
	\begin{align*}
		\sum_{i<j}\sum_{P\in\mathcal{P}_{ij}}\bigl(h(P)-h(P-i+j)\bigr)&\leq2\sum_{i<j}(x_i-x_j)\bigl((1-p)x_i-px_j+t\bigr)(d_i-d_j)\\
		&=2\sum_{i<j}(x_i-x_j)\bigl((1-p)x_i-px_j\bigr)(d_i-d_j)+2nt\sum_{i=1}^n x_id_i\\
		&\leq2\bigl((n-1)\Gamma+nt\bigr)\sum_{i=1}^n x_id_i=2\bigl((n-1)\Gamma+nt\bigr)\sum_{P\in\mathcal P}x(P).
	\end{align*}
	This proves \eqref{equlemmatruncatedgoal'} and hence completes the proof.
\end{proof}
Now we prove the auxiliary inequality used above. 
\begin{lemma}\label{lem:ordered}
	Let $x_1,\ldots,x_n$ be normalized, and let $p\in[0,1]$. Fix $u\geq\max\{(1-p)x_1,p(-x_n)\}$ and write $\Gamma=\Gamma(u)$. Then for every nonincreasing real sequence $b_1,\ldots,b_n$, it holds that
	\begin{equation}\label{eq:ordered}
		\sum_{i<j}(x_i-x_j)\bigl((1-p)x_i-px_j\bigr)(b_i-b_j)
		\leq(n-1)\Gamma\sum_{i=1}^n x_ib_i.
	\end{equation}
\end{lemma}

\begin{proof}
	Write $q=1-p$ for short. We first prove~\eqref{eq:ordered} when
	$b_1=\cdots=b_\ell=1$ and $b_{\ell+1}=\cdots=b_n=0$ for some $1\leq\ell<n$. The general case will follow by multiplying
	these inequalities by $b_\ell-b_{\ell+1}$ and summing over $\ell$. Put $S_\ell=\sum_{i=1}^{\ell}x_i$. For the chosen sequence $b_1,\ldots,b_n$, the required inequality is
	\begin{equation}\label{eq:cut}
		\sum_{i\leq\ell<j}(x_i-x_j)\bigl(qx_i-px_j\bigr)
		\leq(n-1)\Gamma S_\ell.
	\end{equation}
	Since $\sum_i x_i=0$,
	\[
	\sum_{i\leq\ell<j}(x_i-x_j)
	=(n-\ell)S_\ell-\ell(-S_\ell)=nS_\ell.
	\]
	In particular, this implies $S_\ell\geq0$. From $\sum_ix_i^2=1$, we also have
	\begin{align*}
		\sum_{i\leq\ell<j}x_ix_j(x_i-x_j)
		&=\left(\sum_{i\leq\ell}x_i^2\right)
		\left(\sum_{j>\ell}x_j\right)
		-\left(\sum_{i\leq\ell}x_i\right)
		\left(\sum_{j>\ell}x_j^2\right)=-S_\ell\sum_{i=1}^n x_i^2=-S_\ell.
	\end{align*}
	
	For $i\leq\ell<j$, our choice of $u$ gives
	\[
	u-\frac{pq}{u}x_ix_j-(qx_i-px_j)
	=\frac{(u-qx_i)(u+px_j)}{u}\geq0.
	\]
	We multiply this bound by $x_i-x_j$ and sum over
	$i\leq\ell<j$, using the two identities above:
	\[
	\begin{aligned}
		\sum_{i\leq\ell<j}(x_i-x_j)(qx_i-px_j)
		&\leq u\sum_{i\leq\ell<j}(x_i-x_j)
		-\frac{pq}{u}\sum_{i\leq\ell<j}x_ix_j(x_i-x_j)\\
		&=\left(nu+\frac{pq}{u}\right)S_\ell
		=(n-1)\Gamma S_\ell.
	\end{aligned}
	\]
	This proves~\eqref{eq:cut}.
	
	Now let $b_1,\ldots,b_n$ be any nonincreasing real sequence. By applying \eqref{eq:cut} to $1\leq\ell< n$,
	\begin{align*}
		\sum_{i<j}(x_i-x_j)\bigl(qx_i-px_j\bigr)(b_i-b_j)&=\sum_{i<j}(x_i-x_j)\bigl(qx_i-px_j\bigr)
		\sum_{i\leq\ell<j}(b_\ell-b_{\ell+1})\\
		&=\sum_{1\leq\ell<n}(b_\ell-b_{\ell+1})\sum_{i\leq\ell<j}(x_i-x_j)\bigl(qx_i-px_j\bigr)\\
		&\leq(n-1)\Gamma\sum_{1\leq\ell<n}(b_\ell-b_{\ell+1})S_\ell.
	\end{align*}
	Finally, the summation on the right-hand side equals
	\begin{align*}
		\sum_{i=1}^{n-1} x_i\sum_{\ell=i}^{n-1}(b_\ell-b_{\ell+1})=\sum_{i=1}^{n-1}x_i(b_i-b_n)
		=\sum_{i=1}^n x_ib_i.
	\end{align*}
	This finishes the proof.
\end{proof}

\begin{assumption}\label{ass:uniform-sum}
	Let $n\geq5$ and $2\leq k\leq n-2$, and let $x_1,\ldots,x_n$
	be normalized. Choose $A$ uniformly from $\binom{[n]}k$ and put
	$W=x(A)$. Write $p=k/n$, $q=1-p$, and $v=p/q=k/(n-k)$.
	Let $c=\prob(W\geq0)$ be the proportion of $k$-sets with
	nonnegative sum, and write $z=\E W_+^2/\E W^2$ for the fraction of the second moment contributed by the positive $k$-sums. \vspace{1em}
\end{assumption}

Let us mention a natural interpretation of the threshold $\max\{(1-p)x_1,p(-x_n)\}$ in the exchange inequality. With the notation of the above assumption, we can rewrite $W$ as 
$$W=\sum_{i=1}^{n}x_i(\mathbf{1}_{\{i\in A\}}-p).$$  
The $i$th summand equals $qx_i$ if $i\in A$ and $-px_i$ otherwise, so $\max\{qx_1,p(-x_n)\}$ measures how much a single element can affect $W$. 

We will use the following simple consequence of the exchange inequality to bound $z$.
\begin{corollary}\label{v4:zero-exchange}
	With the notation of Assumption~\ref{ass:uniform-sum}, for every
	$b\geq\max\{x_1^2/v,vx_n^2\}$ we have
	\[
	z\leq c+(nb+1)\sqrt{\frac{cz}{n(n-1)b}}.
	\]
\end{corollary}

\begin{proof}
	Note that our hypothesis on $b$ gives $u:=\sqrt{pqb}\geq\max\{qx_1,-px_n\}$. By Lemma~\ref{lemmaexchangeprob} with $t=0$ and Cauchy--Schwarz,
	\[
	\E W_+^2
	\leq \prob(W>0)\E W^2+\Gamma(u)\E W_+
	\leq c\,\E W^2+\Gamma(u)\sqrt{c\,\E W_+^2}.
	\]
	Dividing by $\E W^2$ and using Lemma~\ref{lemmafourth}\,\textup{(i)} and \eqref{equdefGamma}, we obtain
	\[
	z-c\leq\frac{\Gamma(u)}{\sqrt{\E W^2}}\sqrt{cz}
	=\frac{nu+pq/u}{\sqrt{n(n-1)pq}}\sqrt{cz}
	=(nb+1)\sqrt{\frac{cz}{n(n-1)b}},
	\]
	as required.
\end{proof}
\subsection{Exchange after deleting the largest term}\label{v4:deleting}
Given a sequence $x_1\geq\cdots\geq x_n$, to estimate
the number of nonnegative $k$-sets in $[2,n]$, we study
the moments of a uniformly random $k$-sum of $x_2,\ldots,x_n$.
By considering exchanges involving $1$ and applying the
exchange inequality to this subsequence, we relate these
moments to the number of negative $k$-sets containing $1$. We work under the following assumption.
\begin{assumption}\label{ass:deleted-sum}
	Let $n>2k\geq4$, and let $x_1,\ldots,x_n$
	be normalized. Choose $G$ uniformly from
	$\binom{[2,n]}{k}$ and put $Y=x(G)$.
	Let $\mathcal A$ and $\mathcal B$ be as in \eqref{equdeffamilyab},
	and write $\rho_a=|\mathcal A|/\binom{n-1}{k-1}$ and
	$\rho_b=|\mathcal B|/\binom{n-1}{k}=\prob(Y\geq0)$.
	Write $p=k/n$, $q=1-p$, $p'=k/(n-1)$, $C=k/(k-1)$ and
	$D=(1-1/k)(1-1/(n-k))$.
\end{assumption}
\begin{lemma}\label{lemmafactsY}
	With the notation of Assumption~\ref{ass:deleted-sum}, the following hold. 
	\begin{itemize}
	\item[\rm(i)]$\E Y=-p'x_1$ and $\operatorname{Var}(Y)=p'(1-p')(n-1-nx_1^2)/(n-2)$.
	\item[\rm(ii)] Put $s=\sqrt{1-nx_1^2/(n-1)}$. Then the sequence $y_i=(x_i+x_1/(n-1))/s,\;i=2,\ldots,n$ is normalized whenever $s>0$.
	\end{itemize}
\end{lemma}
\begin{proof}
	Each $i\in[2,n]$ belongs to $G$ with probability $p'$, so
	$\E Y=p'\sum_{i=2}^n x_i=-p'x_1$. Hence
	$Y-\E Y=\sum_{i\in G}(x_i+x_1/(n-1))$.
	The terms $x_i+x_1/(n-1)$ have sum zero, and
	\[
	\sum_{i=2}^n\left(x_i+\frac{x_1}{n-1}\right)^2
	=\sum_{i=2}^n x_i^2-\frac{x_1^2}{n-1}
	=1-\frac{nx_1^2}{n-1}=s^2.
	\]
	Thus, if $s>0$, dividing the centered terms by $s$ gives the
	normalized sequence in \textup{(ii)}. For the variance, note that $\operatorname{Var}(Y)=0$ when $s=0$, and so the formula for $\operatorname{Var}(Y)$ holds. Suppose $s>0$. Applying
	Lemma~\ref{lemmafourth}\,\textup{(i)} to the sequence $y_2,\ldots,y_n$, we obtain
	\[
	\operatorname{Var}(Y)
	=s^2\frac{k(n-1-k)}{(n-1)(n-2)}
	=p'(1-p')\frac{n-1-nx_1^2}{n-2},
	\]
finishing the proof.
\end{proof}

The following lemma gives a lower bound on $\E Y_+$ in terms of
$\rho_a$, connecting the families $\mathcal A$ and $\mathcal B$
once again. To see why the positive part is related to negative
sets, note that $x(A+j)=x(A+1)-(x_1-x_j)<0$ whenever $A\in\mathcal A$ and
$j\in[2,n]\setminus A$. For the family $\mathcal{A}$ we define its \emph{upper shadow}  $\partial^+\mathcal A:=\{H:|H|=k,\;A\subseteq H
\text{ for some }A\in\mathcal A\}$. With this, we have
\begin{equation}\label{equshadow}
	\partial^+\mathcal A\subseteq\mathcal G.
\end{equation}
\begin{lemma}\label{sol:depth-deletion}
	With the notation of Assumption~\ref{ass:deleted-sum}, we have
	\begin{equation*}
		\E Y_+\geq(\rho_a-p')x_1+D\E(-Y-Cx_1)_+ .
	\end{equation*}
\end{lemma}
\begin{proof}
	We adapt the notation above, and denote by $\mathcal G=\binom{[2,n]}{k}\setminus\mathcal B$ the family of negative $k$-subsets of $[2,n]$. Then 
	\begin{align*}
		k\binom{n-1}{k}\E Y_-
		&=k\sum_{G\in\mathcal G}(-x(G))
		\geq k\sum_{G\in\partial^+\mathcal A}(-x(G))\\
		&\geq\sum_{G\in\partial^+\mathcal A}
		\sum_{A\in\mathcal{A},\;A\subseteq G}(-x(G))=\sum_{A\in\mathcal A}
		\sum_{j\in[2,n]\setminus A}(-x(A+j))\\
		&=(n-k)x_1|\mathcal A|+(n-k-1)\sum_{A\in\mathcal A}(-x(A+1)).
	\end{align*}
The first inequality follows from \eqref{equshadow}, and in the last step we used $\sum_ix_i=0$. By $k\binom{n-1}{k}=(n-k)\binom{n-1}{k-1}$, we get 
	\begin{equation}\label{equlink-depth1}
	\E Y_-\geq \rho_a x_1+
	\frac{n-k-1}{k\binom{n-1}{k}}
	\sum_{A\in\mathcal A}(-x(A+1)).
	\end{equation}
	
	To estimate the sum above, we use again \eqref{equshadow}. For $G\in\mathcal G$ and $i\in G$, we have $G-i\in\mathcal A$ precisely when $-x(G-i+1)>0$. Counting in two ways, we obtain
	\begin{align*}
		(n-k)\sum_{A\in\mathcal A}(-x(A+1))
		&=\sum_{A\in\mathcal A}
		\sum_{A\subseteq G\in\mathcal G}(-x(A+1))=\sum_{G\in\mathcal G}
		\sum_{i\in G}(-x(G-i+1))_+\\
		&\geq\sum_{G\in\mathcal G}
		\bigl(-(k-1)x(G)-kx_1\bigr)_+=(k-1)\binom{n-1}{k}\E(-Y-Cx_1)_+.
	\end{align*}
	Combining this with \eqref{equlink-depth1} and Lemma \ref{lemmafactsY} (i), 
	we conclude that
	\[
	\E Y_+=\E Y_-+\E Y
	\geq(\rho_a-p')x_1+D\E(-Y-Cx_1)_+,
	\]
	as required.
\end{proof}

Next, we deduce a lower bound on $|\mathcal B|$ from $\E Y_+$.
The key is to apply the exchange inequality to the remaining sequence
$x_2,\ldots,x_n$ after normalization.

\begin{lemma}\label{sol:deleted}
	With the notation of Assumption~\ref{ass:deleted-sum}, suppose that $qx_1\geq-px_n$. If 
	\begin{equation}\label{sol:deleted-test}
		\left(1-\frac2n\right)r^2
		\geq\left((1-2p)x_1+\frac{p}{nx_1}\right)r+pq
	\end{equation}
	for some $r>0$, then $\E Y_+\leq r\rho_b$ and $\E Y_+^2\leq r^2\rho_b$.
\end{lemma}

\begin{proof}
	If $\prob(Y>0)=0$, both bounds are immediate. So we suppose $\prob(Y>0)>0$. By Lemma \ref{lemmafactsY} (ii), the sequence $y_i=(x_i+x_1/(n-1))/s,\;i=2,\ldots,n$ is normalized, where $s=\sqrt{1-nx_1^2/(n-1)}$. Note that $s>0$ from $\prob(Y>0)>0$. We are going to apply Lemma~\ref{lemmaexchangeprob} to $y_2,\ldots,y_n$ with $u=(1-p')nx_1/((n-1)s)$ and $t=-\E Y/s=p'x_1/s$. Let us verify   $u\geq\max\{(1-p')y_2,-p'y_n\}$. Since
	$x_2\leq x_1$, it is clear that $u\geq (1-p')y_2$. For the second term, our assumption $qx_1\geq-px_n$ gives $
	u-(-p'y_n)=\frac{n}{(n-1)s}(qx_1+px_n)\geq0$.
	
	For $G$ chosen uniformly from $\binom{[2,n]}k$, we have 
	$$
	\sum_{i\in G}y_i=p'x_1/s+x(G)/s=(Y-\E Y)/s.$$
	Hence $\E\left[(\sum_{i\in G}y_i)^2\right]=\operatorname{Var}(Y)/s^2$, and $\sum_{i\in G}y_i>t$ if and only if $Y>0$. Here $\Gamma(u)=((n-1)u+p'(1-p')/u)/(n-2)$ is given by
	\eqref{equdefGamma} with $n-1$ and $p'$ in place of $n$ and $p$.
	By Lemma~\ref{lemmaexchangeprob}, we obtain
	\begin{equation}\label{equdeleted1}
	\frac{\E Y_+^2}{s^2}
	\leq
	\left(\frac{\operatorname{Var}(Y)}{s^2}
	+t\Gamma(u)+\frac{t^2}{n-2}\right)\prob(Y>0)
	+\left(\Gamma(u)-\frac{n-3}{n-2}t\right)\frac{\E Y_+}{s}.
	\end{equation}
	
	Let us simplify \eqref{equdeleted1}. Our choices of $u$ and $t$ give 
	\[
	(n-1)u+t=(n-k)x_1/s\;\;\;\;\mbox{and}\;\;\;\;p'(1-p')/u+t
	=(ps^2+p'x_1^2)/(sx_1)=p/(sx_1).
	\]
	By Lemma \ref{lemmafactsY} (i),
	$\operatorname{Var}(Y)/s^2=(n-1)p'(1-p')/(n-2)$. So the
	coefficient of $\prob(Y>0)$ equals
	\[
	\frac{\operatorname{Var}(Y)}{s^2}+t\Gamma(u)+\frac{t^2}{n-2}
	=\frac{\bigl((n-1)u+t\bigr)\bigl(p'(1-p')/u+t\bigr)}{n-2}
	=\frac{npq}{(n-2)s^2}.
	\]
	Using the same two identities and $(n-1)t=kx_1/s$, we obtain
	\[
	\Gamma(u)-\frac{n-3}{n-2}t
	=\frac{(n-k)x_1/s+p/(sx_1)-(n-1)t}{n-2}
	=\frac{(n-2k)x_1+p/x_1}{(n-2)s}.
	\]
	These together with \eqref{equdeleted1} yield
	\[
	\E Y_+^2\leq
	\frac{npq}{n-2}\prob(Y>0)
	+\frac{(n-2k)x_1+p/x_1}{n-2}\E Y_+.
	\]
	
	We now bound the average sum of sets from $\mathcal{B}$.
	Dividing by $\prob(Y>0)$ and applying Cauchy--Schwarz, we obtain
\begin{equation}\label{equdeleted2}
	\bigl(\E[Y\mid Y>0]\bigr)^2
	\leq \E[Y^2\mid Y>0]
	\leq \frac{npq+\bigl((n-2k)x_1+p/x_1\bigr)\E[Y\mid Y>0]}{n-2}.
\end{equation}
	Thus $\E[Y\mid Y>0]$ satisfies the reverse inequality in
	\eqref{sol:deleted-test}. Since the corresponding quadratic has
	positive leading coefficient and negative constant term, it has
	exactly one positive zero. Hence $\E[Y\mid Y>0]\leq r$, and $\E Y_+=\prob(Y>0)\E[Y\mid Y>0]\leq r\rho_b$. For the bound on $\E Y_+^2$, we substitute
	$\E[Y\mid Y>0]\leq r$ into \eqref{equdeleted2}:
	\[
	\E[Y^2\mid Y>0]
	\leq \frac{npq+\bigl((n-2k)x_1+p/x_1\bigr)r}{n-2}
	\leq r^2,
	\]
	where the last inequality is \eqref{sol:deleted-test}. Multiplying
	by $\prob(Y>0)\leq\rho_b$ gives $\E Y_+^2\leq r^2\rho_b$.
\end{proof}
By choosing $r$ suitably and combining
Lemmas~\ref{sol:depth-deletion} and~\ref{sol:deleted}, we obtain
$\rho_b\geq(\rho_a-p')x_1/r$.
This bound will suffice for large $x_1$ in our proof of
the conjecture. For relatively smaller $x_1$, we need to make
further use of the variable $(-Y-Cx_1)_+$.
\begin{lemma}\label{sol:mixed-deletion}
	With the notation of Assumption~\ref{ass:deleted-sum}, suppose that $qx_1\geq-px_n$.
	If $r>0$ satisfies \eqref{sol:deleted-test} and $\theta\geq0$
	satisfies $\theta(1+Cx_1)\leq D$, then
	\begin{equation*}
		\rho_b\geq
		\frac{(\rho_a-p')x_1+\theta\,\E[Y(Y+Cx_1)]}
		{r\bigl(1+\theta(r+Cx_1)\bigr)}.
	\end{equation*}
\end{lemma}
\begin{proof}
	By Lemma \ref{lemmafactsY} (i), $\E Y=-p'x_1$, and hence
	\begin{equation}\label{sol:mixed-moment-value}
		\E[Y(Y+Cx_1)]
		=\operatorname{Var}(Y)+\E Y\,(\E Y+Cx_1)
		=\operatorname{Var}(Y)-p'(C-p')x_1^2.
	\end{equation}
Write $L=(-Y-Cx_1)_+$. Observe that $Y(Y+Cx_1)\leq0$ on $\{-Cx_1\leq Y\leq0\}$, and $Y(Y+Cx_1)=L(L+Cx_1)$ on $\{Y<-Cx_1\}$. It follows that
	\begin{align}
		\E[Y(Y+Cx_1)]\leq&\E[Y(Y+Cx_1)\mathbf{1}_{\{Y>0\}}]+\E[Y(Y+Cx_1)\mathbf{1}_{\{Y<-Cx_1\}}] \notag\\
		=&\E Y_+^2+Cx_1\E Y_++\E[L^2+Cx_1L].
		\label{sol:mixed-split}
	\end{align}
	
	Note that Lemma~\ref{sol:depth-deletion} bounds $\E L$ in terms of $\E Y_+$.
	To use it in \eqref{sol:mixed-split}, we show that $\E L^2\leq\E L$. Given  $F\in\binom{[2,n]}{k}$, we have
	\begin{align*}
	\sum_{i\in F,\;j\in[2,n]\setminus F}(x_j-x_i)&=k\sum_{j\in[2,n]\setminus F}x_j
	-(n-1-k)\sum_{i\in F}x_i\\
	&=k(-x_1-x(F))-(n-1-k)x(F)=(n-1)(-x(F)-p'x_1).
	\end{align*}
	Conditioned on $G=F$, we have $Y=x(F)$ and $L=(-x(F)-Cx_1)_+$.
	Multiplying the identity displayed above by $L^2$ and averaging over $F$,
	we obtain
	\begin{equation}\label{equsol:mixed-deletion1}
	(n-1)\E\bigl[L^2(L+(C-p')x_1)\bigr]
	=\E\sum_{i\in G,\;j\in[2,n]\setminus G}(x_j-x_i)L^2,
	\end{equation}
	since $-Y-p'x_1=L+(C-p')x_1$ whenever $L>0$. We now pair each exchange $(F,i,j)$ with $(F-i+j,j,i)$. For each such triple, put $F'=F-i+j$. Their contribution is
	$$(x_j-x_i)((-x(F)-Cx_1)_+^2-(-x(F-i+j)-Cx_1)_+^2).$$
	Summing this expression over all triples counts each pair twice.
	Thus
	\begin{align*}
		\sum_{F,i,j}(x_j-x_i)(-x(F)-Cx_1)_+^2
		&=\frac12\sum_{F,i,j}(x_j-x_i)
		\bigl((-x(F)-Cx_1)_+^2-(-x(F')-Cx_1)_+^2\bigr)\\
		&\leq\frac12\sum_{F,i,j}(x_j-x_i)^2
		\bigl((-x(F)-Cx_1)_++(-x(F')-Cx_1)_+\bigr)\\
		&=\sum_F(-x(F)-Cx_1)_+
		\sum_{i\in F,\;j\in[2,n]\setminus F}(x_j-x_i)^2.
	\end{align*}
	For the inequality, we used
	\[
	\bigl|(-x(F)-Cx_1)_+-(-x(F')-Cx_1)_+\bigr|
	\leq |x(F')-x(F)|=|x_j-x_i|.
	\]
	Also, for every $F\in\binom{[2,n]}k$, we have
	\[
	\sum_{i\in F,\;j\in[2,n]\setminus F}(x_j-x_i)^2
	\leq\sum_{2\leq i<j\leq n}(x_j-x_i)^2
	=(n-1)\sum_{i=2}^n x_i^2
	-\left(\sum_{i=2}^n x_i\right)^2
	\leq n-1.
	\]
	These together with \eqref{equsol:mixed-deletion1} yield
	\begin{align*}
	\E L^3&\leq\E\bigl[L^2(L+(C-p')x_1)\bigr]\leq\frac{1}{n-1}\E\!\left[L\sum_{i,j}(x_j-x_i)^2\right]\leq\E L.
	\end{align*}
	Hence $\E L^2\leq(\E L^3+\E L)/2\leq\E L$,
	as desired.
	
	Finally, return to \eqref{sol:mixed-split}. The inequality $\E L^2\leq\E L$ just proved and Lemma \ref{sol:depth-deletion} yield
	\[
	\theta\E[L^2+Cx_1L]\leq\theta(1+Cx_1)\E L\leq D\E L
	\leq \E Y_+-(\rho_a-p')x_1.
	\]
	Multiplying \eqref{sol:mixed-split} by $\theta$, substituting this
	bound, and using Lemma \ref{sol:deleted}, we conclude that
	\begin{align*}
		\theta\E[Y(Y+Cx_1)]&\leq\theta\E Y_+^2+(\theta Cx_1+1)\E Y_+-(\rho_a-p')x_1\\
		&\leq(1+\theta Cx_1)r\rho_b+\theta r^2\rho_b-(\rho_a-p')x_1\\
		&=\rho_b r\bigl(1+\theta(r+Cx_1)\bigr)-(\rho_a-p')x_1.
	\end{align*}
This yields the required bound for $\rho_b$.
\end{proof}

\section{Counting nonnegative $k$-sums}\label{sec:mms-proof}
In this section, we give a proof of Conjecture \ref{conjMMS}. Let us note that the same approach gives Theorem~\ref{thmmain} for $n\geq4k$ and $k\leq7$ as well, though this requires additional calculations. Since the exact bound on $n$ for which $A(n,k)=\binom{n-1}{k-1}$ and the equality cases have been determined for $k\leq7$ \cite{Chowdhury,Hartke-Stolee,Manickam-thesis}, we decide to present the proof for $k\geq8$.
\subsection{Proof of Theorem~\ref{thmmain}}
\label{sol:section}

As mentioned above, we suppose $k\geq8$. By Lemmas~\ref{sol:divisible}
and~\ref{v3:propagation}, it suffices to prove the theorem for
$4k<n<5k$. 

Let us show that it suffices to prove the lower bound
and characterize equality for normalized sequences. Let $x_1,\ldots,x_n$ be a sequence of real numbers with
$\sum_i x_i\geq0$. Without loss of generality, assume that
$x_1\geq\cdots\geq x_n$.
If all the terms are equal, then the sum of any $k$ of them is
nonnegative, and we are done. Hence we assume that $x_1>x_n$.
Put $\bar{x}=\frac1n\sum_{i=1}^n x_i$, and set
\[
y_i=\frac{x_i-\bar{x}}
{\sqrt{\sum_{j=1}^n(x_j-\bar{x})^2}}\;\;\;\;\mbox{for}\;1\leq i\leq n.
\]
Then the sequence $y_1,\ldots,y_n$ is normalized. Suppose first that the lower bound holds for normalized sequences.
Since $\bar{x}\geq0$, every $k$-subset $A$
of $[n]$ with $\sum_{i\in A}y_i\geq0$ also satisfies
$\sum_{i\in A}x_i\geq0$. Hence the lower bound also holds for
$x_1,\ldots,x_n$. Next, suppose in addition that whenever a normalized sequence attains the lower
bound, its nonnegative $k$-subsets are exactly those containing $1$.
If $x_1,\ldots,x_n$ attains the lower bound, then $y_1,\ldots,y_n$
has at least $\binom{n-1}{k-1}$ nonnegative $k$-subsets, all of
which are nonnegative for $x_1,\ldots,x_n$. Thus $y_1,\ldots,y_n$
also attains the lower bound, and the two sequences have the same
nonnegative $k$-subsets. These are therefore exactly those containing
$1$, so $x_2+\cdots+x_{k+1}<0$.
Conversely, if $x_2+\cdots+x_{k+1}<0$, then every $k$-subset
avoiding $1$ is negative, so the lower bound gives equality. 

In what follows, we work with a normalized sequence $x_1,\ldots,x_n$. As in \eqref{equdeffamilyab}, we put 
\begin{equation*}
	\mathcal A=\left\{A\in\binom{[2,n]}{k-1}:x_1+x(A)<0\right\}
	\quad\text{and}\quad
	\mathcal B=\left\{B\in\binom{[2,n]}{k}:x(B)\geq0\right\}.
\end{equation*}
With this, the number of nonnegative $k$-subsets is 
$$
\binom{n-1}{k-1}-|\mathcal A|+|\mathcal B|.$$
If $\mathcal A=\varnothing$, then this number is at least
$\binom{n-1}{k-1}$, with equality if and only if
$\mathcal B=\varnothing$, or equivalently, $x_2+\cdots+x_{k+1}<0$. Therefore, we may assume that $\mathcal A\ne\varnothing$, and it remains
to show that $|\mathcal B|>|\mathcal A|$. For simplicity, we write $\rho_a=|\mathcal A|/\binom{n-1}{k-1}$ and
$\rho_b=|\mathcal B|/\binom{n-1}{k}$, and put $p=k/n$, $q=1-p$ and $v=k/(n-k)=p/q$. So $|\mathcal B|>|\mathcal A|$ precisely if $\rho_b>v\rho_a$.

 A key to our proof is the number $D(\mathcal{A},\mathcal{B})$ of the disjoint pairs $(A,B)$ with  $A\in\mathcal{A}$ and $B\in\mathcal{B}$. For an upper bound on $D(\mathcal{A},\mathcal{B})$, we shall use the spectral bound given in Proposition \ref{lemmakey}. To obtain a lower bound on the same quantity, fix $A\in\mathcal A$ and observe
 that the choices for $B$ are precisely the nonnegative $k$-subsets
 of $[2,n]\setminus A$. Since $x_1+x(A)<0$, the $n-k$ terms indexed
 by this set have positive sum, and we shall use the following result.
\begin{proposition}\label{sol:far}
	Let $k\geq8$ and $3k+1\leq n\leq4k$. If $x_1,\ldots,x_n$ have
	positive sum, then more than $\frac34\binom{n-1}{k-1}$ of their
	$k$-sums are positive.
\end{proposition}
We prove the proposition in the next subsection. In what follows, we assume for a contradiction that $|\mathcal B|\leq|\mathcal A|$, or equivalently $\rho_b\leq v\rho_a$, and divide the proof into two cases.\vspace{1em}

\noindent{\bf Case 1.}\;$x_1\leq6/25$ or $qx_1\leq-px_n$.

Choose $T$ uniformly from $\binom{[n]}k$ and put $W=x(T)$.
Write $c=\prob(W\geq0)$, $z=\E W_+^2/\E W^2$ and
$\kappa=\E W^4/(\E W^2)^2$.
Since $|\mathcal B|\leq|\mathcal A|$, at most $\binom{n-1}{k-1}$ of the $k$-sets have
nonnegative sum, so $c\leq\binom{n-1}{k-1}/\binom{n}{k}=p$. Then from Lemma~\ref{lem:general-moments}\,\textup{(ii)}, we get 
\begin{equation}\label{equsol:case-full0}
	1/z-3+3z\leq c\kappa\leq p\kappa.
\end{equation}

We shall use the exchange inequality to bound $z$ from above
and compare this with \eqref{equsol:case-full0}. For each $i$, Cauchy--Schwarz gives
$x_i^2=(\sum_{j\ne i}x_j)^2\leq(n-1)(1-x_i^2)$, namely $x_i^2\leq1-1/n$. Then by  $\sum_ix_i^2=1$,
$$\sum_ix_i^4\geq\frac{1}{n}\cdot\left(\sum_ix_i^2\right)^2=\frac{1}{n}\;\;\;\;\mbox{and}\;\;\;\;\sum_ix_i^4\leq\left(\max_i x_i^2\right)\sum_i x_i^2
\leq\frac{n-1}{n}.$$
It follows from Lemma~\ref{lemmafourth}\,\textup{(ii)} that
\begin{align*}
	p\kappa
	&=\frac{(n-1)(3npq-2)}{nq(n-3)}
	-\frac{(n-1)(6npq-n-1)}{q(n-2)(n-3)}
	\left(\sum_{i=1}^n x_i^4-\frac1n\right)\\
	&\leq\max\left\{
	\frac{(n-1)(3npq-2)}{nq(n-3)},
	\frac{n-1}{n-3}\left(\frac{n-1}{nq}-3p\right)
	\right\}\leq\max\left\{3p-\frac1n,\frac23\right\}.
\end{align*}
For the last inequality, the first term is at most $3p-1/n$ since it equals $(3p-1/n)-(1-3p)(n-2np+1)/(nq(n-3))$ and $p\leq1/3$, and the second is less than $2/3$ because $p=k/n>1/5$ and $n\geq4k+1\geq33$.

Suppose first that $-px_n\leq6q/25$. In this case our hypothesis also gives $x_1\leq6/25$. By applying Corollary~\ref{v4:zero-exchange} with $b=36q/(625p)$, we obtain
\[
z\leq p+
\left(\frac{6nq}{25}+\frac{25p}{6}\right)
\sqrt{\frac{z}{n(n-1)q}}.
\]
With this, Lemma~\ref{v52:outer-small-check}\,\textup{(i)} leads to $1/z-3+3z>\max\{3p-1/n,2/3\}\geq p\kappa$, contradicting   \eqref{equsol:case-full0}.

Next, suppose that $-px_n>6q/25$. We observe that $qx_1\leq-px_n$. Indeed, if $x_1>6/25$ then this holds directly from our assumption. If $x_1\leq6/25$, then also  $qx_1\leq6q/25<-px_n$. Using Lemma~\ref{sol:minimum} with $g=1$, we get $x_n^2<3/5$. It follows that
\[
\frac{qx_1^2}{p}\leq\frac{px_n^2}{q}
<\frac{3p}{5q}\leq\frac{q(n-1)^2}{15pn^2}.
\]
Thus Corollary~\ref{v4:zero-exchange} applies with
$b=q(n-1)^2/(15pn^2)$ and gives
\begin{equation}\label{equsol:case-full1}
	z\leq p+
	\left(\frac{q(n-1)}{\sqrt{15}}
	+\frac{np\sqrt{15}}{n-1}\right)
	\sqrt{\frac{z}{n(n-1)q}}.
\end{equation}
We now use the lower bound on $-x_n$ to sharpen the estimate for
$p\kappa$. Since $q\geq3p$, we have $-x_n>18/25$.
We also have $p>2/9$, since $p\leq2/9$ would give
$-px_n/q<(2/7)\sqrt{3/5}<6/25$, which is impossible. Hence $q<7/9$, and consequently
\[
\frac{n(n-1)(\sum_i x_i^4-1/n)}{q(n-2)(n-3)}
\geq\frac{x_n^4-1/n}{q}
>\frac97\left(\left(\frac{18}{25}\right)^4-\frac1{33}\right)
>\frac27.
\]
Using Lemma~\ref{lemmafourth}\,\textup{(ii)} again, we obtain
\[
p\kappa
\leq3p-\frac1n-
\left(6pq-1-\frac1n\right)
\frac{n(n-1)(\sum_i x_i^4-1/n)}{q(n-2)(n-3)}
<3p-\frac1n-\frac27\left(6pq-1-\frac1n\right).
\]
This together with \eqref{equsol:case-full1} and  Lemma~\ref{v52:outer-small-check}\,\textup{(ii)} yields	$1/z-3+3z>p\kappa$, again a contradiction.\vspace{1em}

\noindent{\bf Case 2.}\;$x_1>6/25$ and $qx_1>-px_n$.

We first show that 
\begin{equation}\label{sol:link-density}
	\rho_a>13/30.
\end{equation}
Fix $A\in\mathcal A$. The $n-k$ terms outside $A\cup\{1\}$
have sum $-x_1-x(A)>0$, so Proposition~\ref{sol:far}
gives more than $\frac34\binom{n-k-1}{k-1}
=\frac{3v}{4}\binom{n-k}k$ positive $k$-sets among these terms. Note that each of them belongs to $\mathcal B$ and is disjoint from $A$. 
Applying Lemma~\ref{lem:negative-link-density} with $L=3v/4$, we obtain
\begin{align*}
	\frac34
	&<\left(1+\frac{v(1-v)}2\right)\rho_a
	+\frac{(1+v)\sqrt v}{2}\sqrt{(1-\rho_a)(1-v\rho_a)}\\
	&\leq\frac{10\rho_a}{9}
	+\frac{2}{3\sqrt3}\sqrt{(1-\rho_a)(1-\rho_a/3)}\leq\frac{7}{18}+\frac{5\rho_a}{6}.
\end{align*}
For the second inequality, we used $v\leq1/3$ and the fact that
both $v(1-v)$ and $v(1-v\rho_a)$ increase with $v$ on $[0,1/3]$.
The last inequality follows by applying AM--GM to
$\frac29(1-\rho_a)$ and $\frac16(1-\rho_a/3)$. Thus $\rho_a>13/30$.

Choose $G$ uniformly from $\binom{[2,n]}k$
and put $Y=x(G)$ and $p'=k/(n-1)$. We now compare the lower bounds on the moments of $Y_+$
coming from the negative link with the upper bounds
in terms of $\rho_b$ given by the exchange inequalities.

Suppose first $x_1\geq9/20$. Take $r=19qx_1/(45p)$.
	By Lemma~\ref{v52:outer-large-check}, this choice satisfies the
	hypothesis on $r$ in Lemma~\ref{sol:deleted}.  
	We compare the bounds on $\E Y_+$ from
	Lemmas~\ref{sol:depth-deletion} and~\ref{sol:deleted},
	using $\rho_b\leq v\rho_a$:
	\[
	(\rho_a-p')x_1\leq\E Y_+\leq r\rho_b
	\leq\frac{19}{45}x_1\rho_a.
	\]
	Rearranging this inequality and using $p'\leq1/4$ gives
	$\rho_a\leq45p'/26\leq45/104<13/30$, which contradicts \eqref{sol:link-density}.
	
	It remains to consider $6/25<x_1<9/20$. Put $C=k/(k-1)$ and $D=(1-1/k)(1-1/(n-k))$. We shall apply Lemma~\ref{sol:mixed-deletion} to the sums of
	$x_2,\ldots,x_n$. Take $r=(7+5x_1)/16+7/(25k)$ and $\theta=1/3$. The condition $qx_1>-px_n$ is part of our hypothesis, and
	Lemma~\ref{v56:outer-middle-check}\,\textup{(i)} verifies the condition on $r$. 
	Also, since \(Cx_1\leq(8/7)\cdot(9/20)=18/35\), we have \(\theta(1+Cx_1)\leq(1+18/35)/3<D\). So Lemma~\ref{sol:mixed-deletion} yields
	\begin{equation}\label{equproofthmmain1}
	\rho_b r\left(1+\frac{r+Cx_1}{3}\right)
	\geq(\rho_a-p')x_1+\frac13\E[Y(Y+Cx_1)].
	\end{equation}
	
	Put $h(x)=1/16-x/4
	-\left(1/8+2/(21k)\right)x^2$, which is negative for
	$x\geq6/25$. From Lemma~\ref{lemmafactsY}\,\textup{(i)} and $2x_1^2<1$, we have
	$\E Y=-p'x_1$ and
	$\operatorname{Var}(Y)\geq p'(1-p')(1-x_1^2)$. Using
	\eqref{sol:mixed-moment-value}, $C\leq1+8/(7k)$ and $p'\leq1/4$, we obtain
	\begin{align*}
		-p'x_1+\frac13\E\bigl(Y(Y+Cx_1)\bigr)
		&\geq p'\left(\frac{1-p'}3(1-2x_1^2)
		-\frac{C-1}{3}x_1^2-x_1\right)\geq 4p'h(x_1)\geq h(x_1).
	\end{align*}
	The last inequality uses
	$4p'\leq1$ and the fact that $h(x)<0$ for $x\geq6/25$. Therefore, by \eqref{equproofthmmain1}, \eqref{sol:link-density} and Lemma~\ref{v56:outer-middle-check}\,\textup{(ii)}, we conclude that
	\begin{align*}
		\rho_b r\left(1+\frac{r+Cx_1}{3}\right)&\geq\rho_a x_1+h(x_1)>\rho_a\left(x_1+\frac{30}{13}h(x_1)\right)\\
		&>\frac{\rho_a}{3+1/k}
		r\left(1+\frac{r+Cx_1}{3}\right)\geq\frac pq\rho_a r\left(1+\frac{r+Cx_1}{3}\right).
	\end{align*}
	In the last setp, we used $n\geq4k+1$ to get \(1/(3+1/k)\geq k/(n-k)=p/q\). It follows that $\rho_b>p\rho_a/q$,
	contrary to our assumption. \qed

\subsection{Many positive sets in the complement}\label{v4:complements}

In this subsection, we prove Proposition \ref{sol:far}. 
We first establish two auxiliary lemmas.

The third moment plays a key role in the following lemma. Let us explain why it is useful here. Consider a normalized sequence $x_1,\ldots,x_n$
and put $Z=W/\sqrt{\E W^2}$, where $W$ is a uniformly
random $k$-sum.
In the range considered here, $\kappa=\E Z^4$ is close to the
upper bound given by Lemma~\ref{lemmafourth}\,\textup{(ii)}
when $\sum_i x_i^4$ is close to its minimum $1/n$. For such a sequence, the terms have nearly equal absolute values, with the positive and negative terms roughly balanced. We would therefore expect about half of the $k$-sets to be
nonnegative, yet these are precisely the sequences for which
the fourth moment bound is weakest. The key observation is that now $\sum_i x_i^3$ is small, and hence so is $\E Z^3$ by
Lemma~\ref{lemmafourth}\,\textup{(i)}. Thus the positive and negative parts of $Z$ have nearly equal third moments. We combine this with the fourth moment estimate
to derive~\eqref{sol:unified-moment}, from which we deduce
both parts of the following lemma.

\begin{lemma}\label{sol:complement-moment}
	With the notation of Assumption~\ref{ass:uniform-sum}, suppose that
	$k\geq8$. Then the following hold.
	\begin{itemize}
		\item[\rm(i)] If $3k+1\leq n\leq4k$ and $c\leq3p/4$, then $z>(40+9p)/100$.
		\item[\rm(ii)] If $2k\leq n\leq3k$ and $c\leq5p/11$, then $z>15/32$.
	\end{itemize}
\end{lemma}
\begin{proof}
	We may suppose $2k\leq n\leq 4k$ and $c\leq1/4$. Then $1/4\leq p\leq1/2$. Put $Z=W/\sqrt{\E W^2}$. Then $\E Z=0$, $\E Z_+^2=z$ and
	$\E Z_-^2=1-z$. Since $Z$ has mean zero and variance one, both
	signs occur, so $0<z<1$. We will prove
	\begin{equation}\label{sol:unified-moment}
		\frac{(1-z)^2}{z}
		\leq3c\left(\frac z{1-z}+\frac{(1-2p)^2}{2pq}\right).
	\end{equation}
	We can deduce \textup{(i)} and \textup{(ii)} from this inequality.
	Indeed, for \textup{(i)}, put $t=(40+9p)/100$. By
	Lemma~\ref{v52:light-comparison}\,\textup{(i)} and the assumption
	$c\leq3p/4$, we have
	\[
	\frac{(1-t)^2}{t}
	>\frac{9p}{4}\left(\frac{t}{1-t}+\frac{(1-2p)^2}{2pq}\right)
	\geq3c\left(\frac{t}{1-t}+\frac{(1-2p)^2}{2pq}\right).
	\]
	The left side of \eqref{sol:unified-moment} decreases with $z$ and
	the right side increases. Comparing at $z=t$ gives $z>t$. For \textup{(ii)}, put $t=15/32$. Since $1/3\leq p\leq1/2$,
	we have
	$\frac{pt}{1-t}+\frac{(1-2p)^2}{2q}
	=\frac{15}{34}-\frac{(1-2p)(19p-2)}{34q}
	\leq\frac{15}{34}$.
	Using $c\leq5p/11$, we obtain
	$$\frac{(1-t)^2}{t}>\frac{15}{11}\cdot\frac{15}{34}\geq\frac{15}{11}\left(\frac{pt}{1-t}+\frac{(1-2p)^2}{2q}\right)\geq3c\left(\frac{t}{1-t}+\frac{(1-2p)^2}{2pq}\right).$$
	So $z>t$ as well.
	
	It remains to prove \eqref{sol:unified-moment}. Write $\beta=\sum_i x_i^4$ and $\tau=\sum_i x_i^3$. By
	Lemma~\ref{lemmafourth}\,\textup{(ii)}, $
	\E Z^4=K_0-\alpha\left(\beta-1/n\right)$, 
	where
	\[
	K_0=\frac{(n-1)(3npq-2)}{npq(n-3)}
	\qquad\text{and}\qquad
	\alpha=\frac{(n-1)(6npq-n-1)}{pq(n-2)(n-3)}.
	\]
	We have $K_0\leq3$ since $3npq\leq3n/4\leq n-1$. Also,
	$pq\geq3/16$ and $n\geq2k\geq16$, so
	$6npq-n-1>0$ and hence $\alpha>0$.
	Since $\sum_i x_i=0$ and $\sum_i x_i^2=1$, Cauchy--Schwarz gives
	\[
	\tau^2
	=\left(\sum_i x_i\left(x_i^2-\frac1n\right)\right)^2
	\leq\sum_i\left(x_i^2-\frac1n\right)^2
	=\beta-\frac1n.
	\]
	Thus $\E Z^4+\alpha\tau^2\leq K_0$. By
	Lemma~\ref{lem:general-moments}\,\textup{(ii)},
	\[
	z^{-1}-3+3z\leq\prob(W>0)\E Z^4\leq c\,\E Z^4\leq3c\leq1.
	\]
	It follows that $(1-z)(1-3z)\leq0$, and hence $z\geq1/3$.
	
	We proceed by comparing the third moments on
	the positive and negative $k$-sets. Since $\E Z_-=\E Z_+$ and the
	positive $k$-sets have density $\prob(W>0)\leq c$, Cauchy--Schwarz gives
	\begin{equation}\label{eq:complement-split-fourth'}
	(1-z)^2=(\E Z_-^2)^2
	\leq \E Z_-\,\E Z_-^3
	=\E Z_+\,\E Z_-^3
	\leq \sqrt{\prob(W>0)z}\,\E Z_-^3
	\leq \sqrt{cz}\,\E Z_-^3.
	\end{equation}
	For an upper bound on $\E Z_-^3$, we use both parts of the fourth
	moment. Applying Cauchy--Schwarz separately on the negative and
	positive $k$-sets, we obtain
	\begin{align}
		\frac{(\E Z_-^3)^2}{1-z}+\frac{(\E Z_+^3)^2}{z}+\alpha\tau^2
		&=\frac{(\E Z_-^3)^2}{\E Z_-^2}
		+\frac{(\E Z_+^3)^2}{\E Z_+^2}+\alpha\tau^2\nonumber\\
		&\leq \E Z_-^4+\E Z_+^4+\alpha\tau^2
		=\E Z^4+\alpha\tau^2\leq K_0.\label{eq:complement-split-fourth}
	\end{align}
	By Lemma~\ref{lemmafourth}\,\textup{(i)}, $\E Z_+^3-\E Z_-^3=\E Z^3=\gamma\tau$ for $\gamma=(n-2k)/((n-2)\sqrt{\E W^2})$. To eliminate $\E Z_+^3$ from \eqref{eq:complement-split-fourth},
	we apply Cauchy--Schwarz to the last identity:
	\[
	(\E Z_-^3)^2=(\E Z_+^3-\gamma\tau)^2
	\leq\left(z+\frac{\gamma^2}{\alpha}\right)
	\left(\frac{(\E Z_+^3)^2}{z}+\alpha\tau^2\right).
	\]
	Dividing by $z+\gamma^2/\alpha$ and using
	\eqref{eq:complement-split-fourth}, we obtain
	\begin{align*}
		(\E Z_-^3)^2
		\left(\frac1{1-z}+\frac1{z+\gamma^2/\alpha}\right)
		&\leq \frac{(\E Z_-^3)^2}{1-z}
		+\frac{(\E Z_+^3)^2}{z}+\alpha\tau^2\leq K_0.
	\end{align*}
	Combining this with the lower bound on $\E Z_-^3$ given in \eqref{eq:complement-split-fourth'}, we obtain
	\begin{equation}\label{eq:complement-split-fourth''}
	\frac{(1-z)^2}{cz}
	\leq\frac{(\E Z_-^3)^2}{(1-z)^2}
	\leq K_0\frac{\alpha z+\gamma^2}{(1-z)(\alpha+\gamma^2)}
	=K_0\left(\frac z{1-z}+\frac{\gamma^2}{\alpha+\gamma^2}\right).
	\end{equation}
	
	Using $\E W^2=npq/(n-1)$ and the formulas for $\alpha$ and $K_0$,
	we find
	\[
	\gamma^2=\frac{n(n-1)}{(n-2)^2}\frac{(1-2p)^2}{pq}\;\;\;\;\mbox{and}\;\;\;\;\alpha+\gamma^2=\frac{n(n-1)}{(n-2)^2}(K_0-1).
	\]
	Thus $(K_0-1)\gamma^2/(\alpha+\gamma^2)=(1-2p)^2/(pq)$.
	Since $K_0\leq3$ and $z/(1-z)\geq1/2$, we obtain
	\begin{align*}
		&3\left(\frac z{1-z}+\frac{(1-2p)^2}{2pq}\right)
		-K_0\left(\frac z{1-z}+\frac{\gamma^2}{\alpha+\gamma^2}\right)=(3-K_0)\left(\frac z{1-z}
		-\frac{\gamma^2}{2(\alpha+\gamma^2)}\right)\geq0.
	\end{align*}
	Then \eqref{sol:unified-moment} follows from \eqref{eq:complement-split-fourth''}, completing the proof.
\end{proof}

To count disjoint pairs in the proof of Proposition~\ref{sol:far},
we shall apply a second complement estimate after removing a negative
$k$-set. For the resulting sequence of length between $2k$
and $3k$, the following bound suffices.

\begin{lemma}\label{sol:deep}
	Let $k\geq8$ and $2k\leq n\leq3k$. If
	$x_1,\ldots,x_n$ have positive sum, then at least
	$\frac5{11}\binom{n-1}{k-1}$ of their $k$-sums are positive.
\end{lemma}
\begin{proof}
	Suppose without loss of generality that $x_1\geq\cdots\geq x_n$. We may assume that $n\geq2k+1$, since the case of $k\mid n$ is trivial. Also, the case that $x_1=x_n$ is immediate, so we suppose $x_1>x_n$. Now consider the normalized sequence $x_i':=(x_i-\bar{x})/s$ ($i=1,2,\ldots,n$), where $\bar{x}=\sum_ix_i/n$ and $s=(\sum_i(x_i-\bar{x})^2)^{1/2}$. Since $\bar{x}>0$, every $T\in\binom{[n]}k$ with
	$\sum_{i\in T}x_i'\geq0$ satisfies $
	\sum_{i\in T}x_i
	=k\bar{x}+s\sum_{i\in T}x_i'
	\geq k\bar{x}>0$. Hence it suffices to prove at least $\frac5{11}\binom{n-1}{k-1}$ of the $k$-sums of the $x_1',\ldots,x_n'$ are nonnegative. To ease the notation, let us identify $x_i'$ with $x_i$. We use Assumption~\ref{ass:uniform-sum}
	for the sequence and show that $c>5p/11$. Put $t=15/32$. If $z\leq t$, then
	Lemma~\ref{sol:complement-moment}\,\textup{(ii)} gives $c>5p/11$. So it suffices to assume $z>t$. 
	
	Assume to the contrary that $c\leq5p/11$. By applying Lemma~\ref{sol:minimum} to the
	$k$-sums of $x_1,\ldots,x_n$ with $g=5/11$, we obtain 
	$$x_n^2<5q/(16q-5p).$$
	 To bound $x_1$, we use the identity $\sum_{i\in T}x_i=\sum_{i\notin T}(-x_i)$ for every $T\in\binom{[n]}k$. Thus a proportion $c$ of the $(n-k)$-sums of $-x_1,\ldots,-x_n$
	are nonnegative. We order these terms as $-x_n\geq\cdots\geq-x_1$
	and apply Lemma~\ref{sol:minimum} to the $(n-k)$-sums of this normalized sequence. Note that the sampling proportion here is $(n-k)/n=q$, so we take
	$g=5p/(11q)$, for which $c\leq gq=5p/11<p$. The least term is
	$-x_1$, and the lemma gives 
	$$x_1^2<5p/(6-p).$$
	
We apply Corollary~\ref{v4:zero-exchange} to the $k$-sums of
$x_1,\ldots,x_n$ with $b=6(n-1)/(25np)$. To do so, we must verify $b\geq\max\left\{p x_n^2/q,q x_1^2/p\right\}$. Since $p\leq q$, the two bounds above give
\[
\max\left\{p x_n^2/q,q x_1^2/p\right\}<\frac{5q}{6-p}\leq\frac{6(n-1)}{25np}=b.
\]
For the last inequality, $pq/(6-p)$ increases with $p$ on $[0,1/2]$,
and at $p=(n-1)/(2n)$ the required bound reduces to $7n\geq113$, which follows trivially from $n\geq2k+1\geq17$. By the corollary and the bound $c\leq5p/11$,
\[
z\leq c+(nb+1)\sqrt{\frac{cz}{n(n-1)b}}
\leq \frac{5p}{11}
+\sqrt{\frac{6z}{55}}\left(1+\frac{25p}{6(n-1)}\right).
\]
Multiplying by $t/z$ and using $z>t$ and $p\leq(n-1)/(2n)$, we obtain
\begin{align*}
	t
	&<\frac{5p}{11}+\sqrt{\frac{6t}{55}}
	\left(1+\frac{25p}{6(n-1)}\right)\leq\frac{5(n-1)}{22n}+\frac{12n+25}{16n\sqrt{11}}
	<\frac{15}{32}=t,
\end{align*}
where the last inequality holds for $n\geq17$. This contradiction proves that $c>5p/11$.
\end{proof}

\medskip
\noindent{\bf Proof of Proposition~\ref{sol:far}.}\;
As in the beginning of the proof of Lemma \ref{sol:deep}, we may suppose that $x_1,\ldots,x_n$ is normalized. Let $p=k/n, q=1-p$, and let $c$ be the proportion of nonnegative $k$-subsets of $[n]$. We need to prove $c>3p/4$. Let $F$ be a uniform $k$-set of $[n]$, and write $W=x(F)$. Of course $c=\prob(W\geq0)$.

\medskip
\noindent{\bf Case 1.}\;$x_1\leq1/3$ or $qx_1\leq-px_n$.

 Write $z=\E W_+^2/\E W^2$ for the fraction of the second moment contributed by the positive $k$-sums. Assume to the contrary that $c\leq3p/4$. Put $t=(40+9p)/100$. By
Lemma~\ref{sol:complement-moment}\,\textup{(i)}, we have $z>t$. We apply Lemma~\ref{sol:minimum} with
$g=3/4$ to obtain
\[
\frac{p x_n^2}{q}
\leq\frac{3p(1-1/n)}
{q\bigl(3+(4q-3p)(1-2/n)/(q-1/n)\bigr)}
\leq\frac3{11}-\frac{15}{22n},
\]
where the second inequality follows from the first bound in
Lemma~\ref{v52:light-comparison}\,\textup{(ii)}.

Now take $b=\max\{q/(9p),3/11-15/(22n)\}$, so that $p x_n^2/q\leq b$. We observe that $q x_1^2/p\leq b$. Indeed, if $x_1\leq1/3$ then $q x_1^2/p\leq q/(9p)\leq b$; if $x_1>1/3$ then $qx_1\leq-px_n$, and hence
$q x_1^2/p\leq p x_n^2/q\leq b$. Applying Corollary~\ref{v4:zero-exchange} with the parameter $b$ defined above and dividing by $z$, we obtain
\[
1\leq\frac cz+\frac{nb+1}{\sqrt{n(n-1)b}}\sqrt{\frac cz}
<\frac{3p}{4t}+\frac{t-3p/4}{t}=1.
\]
For the strict inequality, we used $c\leq3p/4$, $z>t$ and the second
estimate in Lemma~\ref{v52:light-comparison}\,\textup{(ii)}. This contradiction proves that $c>3p/4$.

\medskip
\noindent{\bf Case 2.}\;$x_1>1/3$ and $qx_1>-px_n$.

In this case, choose $G$ uniformly from
$\binom{[2,n]}{k}$ and put $Y=x(G)$.
Let $\mathcal A$ and $\mathcal B$ be as in \eqref{equdeffamilyab},
and write $\rho_a=|\mathcal A|/\binom{n-1}{k-1}$ and
$\rho_b=|\mathcal B|/\binom{n-1}{k}=\prob(Y\geq0)$.
Write $p'=k/(n-1)$, $C=k/(k-1)$ and
$D=(1-1/k)(1-1/(n-k))$. By a direct computation,
\begin{equation}\label{equcrhoarhob}
	c=\prob(W\geq0)=p(1-\rho_a)+q\rho_b.
\end{equation}

Recall from \eqref{equdefD} that $D(\mathcal A,\mathcal B)$ denotes the number of disjoint pairs $(A,B)$ with $A\in\mathcal{A}$ and $B\in\mathcal{B}$. Fix $A\in\mathcal A$. The $n-k$ terms outside $A\cup\{1\}$
have sum $-x(A\cup\{1\})>0$, and then Lemma~\ref{sol:deep} gives at least
$\tfrac5{11}\binom{(n-k)-1}{k-1}$ positive $k$-sets among
these terms, since
$2k+1\leq n-k\leq3k$. Each of them belongs to $\mathcal B$ and is disjoint from $A$. On the other hand, each member of $\mathcal{B}$ is disjoint from at most $\binom{(n-1)-k}{k-1}$ sets in $\mathcal{A}$. Counting the pairs in two ways, we get
\[
\frac5{11}|\mathcal A|\binom{n-k-1}{k-1}
\leq D(\mathcal A,\mathcal B)
\leq |\mathcal B|\binom{n-k-1}{k-1}.
\]
It follows that $|\mathcal B|\geq5|\mathcal A|/11$, so
$q\rho_b\geq5p\rho_a/11$. By \eqref{equcrhoarhob}, we have $c\geq p(1-6\rho_a/11)$. Thus $c>3p/4$ if $\rho_a<11/24$.

It remains to consider
$\rho_a\geq11/24$. We are going to apply Lemma~\ref{sol:mixed-deletion} to the $k$-sums of
$x_2,\ldots,x_n$. Let us verify its hypotheses. First, $qx_1>-px_n$
by the assumption of this case. Take $r=(4+3x_1+2/k)/9$ and
$\theta=1/(3+9x_1)$. Since $1/3<x_1\leq1$,
Lemma~\ref{v56:complement-comparison}
shows that $r$ satisfies \eqref{sol:deleted-test}. Also,
$C\leq8/7$ and $n-k\geq k\geq8$, so $\theta(1+Cx_1)\leq1/3<(7/8)^2\leq D$. Applying Lemma~\ref{sol:mixed-deletion}, we obtain
\begin{align*}
	\rho_b
	&\geq
	\frac{(\rho_a-p')x_1+\theta\E[Y(Y+Cx_1)]}
	{r\bigl(1+\theta(r+Cx_1)\bigr)}>
	\frac{(\rho_a-11/24)x_1}{r\bigl(1+\theta(r+Cx_1)\bigr)}
	+\frac{5p}{24q}\\
	&\geq\frac{p}{q}\left(\rho_a-\frac{11}{24}\right)+\frac{5p}{24q}
	=\frac{p}{q}\left(\rho_a-\frac14\right),
\end{align*}
where the last two inequalities are verified in Lemma~\ref{v56:complement-comparison}. So we arrive again at $c>3p/4$ from \eqref{equcrhoarhob}. This finishes the proof. \qed

\subsection{Numerical inequalities}\label{v52:inequalities}

We record some technical inequalities used in this section.

\begin{lemma}\label{v52:outer-small-check}
	Let $n\geq33$, $1/5\leq p\leq(n-1)/(4n)$ and $q=1-p$.
	Suppose that $t>0$, $0<z<1$ and $
	z\leq p+(nqt+p/t)\sqrt{z/(n(n-1)q)}$. 
	\begin{itemize}
		\item[\rm(i)] If $t=6/25$, then $1/z-3+3z>\max\{3p-1/n,\,2/3\}$.
		\item[\rm(ii)] If $t=(n-1)/(n\sqrt{15})$, then
		$1/z-3+3z>3p-1/n-(2/7)(6pq-1-1/n)$.
	\end{itemize}
\end{lemma}
\begin{proof}
	We use the bound $1/z-3+3z\geq2-13z/4$.
	For $w\geq5/13$, the hypothesis gives $z<w$ provided that
	\[
	\frac{(w-p)^2}{w}>
	\frac{(nqt+p/t)^2}{n(n-1)q},
	\]
	since $(z-p)^2/z$ increases for $z>p$.
	For fixed $n$, $t$ and $w$, the difference between the two sides
	has derivative at most
	$-2(1-p/w)+nt^2/(n-1)<0$ with respect to $p$;
	here $t^2\leq1/15$ in both cases.
	Thus it suffices to check this inequality at $p=(n-1)/(4n)$.
	
	For \textup{(i)}, take $w=(5n+7)/(13n)$.
	At $p=(n-1)/(4n)$, we have
	\[
	\frac{(nqt+p/t)^2}{n(n-1)q}
	\leq\frac7{160}+\frac3{5n}
	<\frac{(w-p)^2}{w},
	\]
	where the last inequality reduces to $(n-22)(35n-367)>0$.
	Thus $z<w$, and $1/z-3+3z>2-13w/4
	=3/4-7/(4n)\geq\max\{3p-1/n,2/3\}$. This proves \textup{(i)}.
	
	For \textup{(ii)}, take $w=(11n+12)/(28n)$.
	At $p=(n-1)/(4n)$, we similarly obtain
	\[
	\frac{(nqt+p/t)^2}{n(n-1)q}
	\leq\frac1{20}+\frac{51}{100n}
	<\frac{(w-p)^2}{w},
	\]
	where the last inequality reduces to
	$5(n-22)(3n-44)+3(n-33)>0$. Hence $z<w$ and $1/z-3+3z>2-13w/4$.
	The required lower bound increases with $p$. At
	$p=(n-1)/(4n)$, it is smaller than $2-13w/4$ by
	$(n^2-16n-12)/(112n^2)>0$, proving \textup{(ii)}.
\end{proof}

\begin{lemma}\label{v52:outer-large-check}
	Let $n\geq33$, $1/5\leq p\leq(n-1)/(4n)$, $q=1-p$ and $x\geq9/20$.
	For $r=19qx/(45p)$ we have $
	(1-2/n)r^2>\left((1-2p)x+p/(nx)\right)r+pq$. 
\end{lemma}
\begin{proof}
	The desired inequality is equivalent to
	\[
	\frac{19q}{45}\left(1-\frac2n\right)
	>p(1-2p)+\frac{p^2}{x^2}\left(\frac1n+\frac{45p}{19}\right).
	\]
	The left side decreases with $p$, while the right side increases
	with $p$ and decreases with $x$. Thus we may take
	$p=(n-1)/(4n)$ and $x=9/20$. The difference between the two sides is $(549-17740/n-1051/n^2-7750/n^3)/61560>0$, since the numerator increases with $n$ and is positive at $n=33$.
\end{proof}

\begin{lemma}\label{v56:outer-middle-check}
	Let $1/5\leq p\leq1/4$, $6/25\leq x\leq9/20$ and $0\leq s\leq1/8$,
	and put $r=(7+5x)/16+7s/25$. Then the following hold.
	\begin{itemize}
		\item[\rm(i)] We have $
		(1-2ps)r^2>\left((1-2p)x+sp^2/x\right)r+p(1-p).$
		\item[\rm(ii)] If $0\leq C\leq1+8s/7$, then
		\[
		r\left(1+\frac{r+Cx}{3}\right)
		<(3+s)\left(x+\frac{30}{13}\left(\frac1{16}-\frac x4
		-\left(\frac18+\frac{2s}{21}\right)x^2\right)\right).
		\]
	\end{itemize}
\end{lemma}
\begin{proof}
	For \textup{(i)}, let $f(p,x,s)$ be the left side minus the right side.
	Its coefficient of $x^2$ is
	$(5/16)((1-2ps)5/16-(1-2p))<0$, and its only other nonlinear
	term in $x$ is $-sp^2(7/16+7s/25)/x$. Thus $f$ is concave in $x$.
	It is also concave in $s$, since $4pr>7/25$ and
	\[
	\frac{\partial^2 f}{\partial s^2}
	=\frac{14}{25}\left((1-2ps)\frac7{25}-4pr-\frac{p^2}{x}\right)<0.
	\]
	It therefore suffices to take $x\in\{6/25,9/20\}$ and $s\in\{0,1/8\}$. For fixed $x$ and $s$, we have $
	\frac{\partial f}{\partial p}
	=2\left(1-sr/x\right)(xr+p)-1$. 
	When $s=1/8$, the bounds $x<r<5/8$ and $x<1/2$ give
	$1-sr/x<7/8$ and $xr+p<9/16$, so this derivative is negative.
	It is also negative when $(x,s)=(6/25,0)$, since $xr+p<1/2$.
	At these three choices, $f(p,x,s)\geq f(1/4,x,s)>0$.
	For the remaining choice, $
	f(p,9/20,0)
	=\left(p-\frac14\right)^2+\frac{13p}{640}
	+\frac{237}{20480}>0$. 
	This proves \textup{(i)}. 
	
	For \textup{(ii)}, the left side increases with $C$, so take
	$C=1+8s/7$. Its derivative in $s$ exceeds
	$(7/25)(1+2r/3)>28/75$, since $r>1/2$.
	The bracket on the right decreases with $s$, so the derivative
	of the right side is at most $(15+44x-30x^2)/104<3/10$, 
	where the last inequality follows by completing the square.
	Thus the right side minus the left side decreases with $s$,
	and it suffices to take $s=1/8$. The difference is then a concave
	quadratic in $x$, positive at both $x=6/25$ and $x=9/20$.
\end{proof}
\begin{lemma}\label{v52:light-comparison}
	Let $n\geq25$, $1/4\leq p\leq(n-1)/(3n)$ and $q=1-p$.
	Put $t=(40+9p)/100$ and $b=\max\{q/(9p),3/11-15/(22n)\}$.
	\begin{itemize}
		\item[\rm(i)] We have
		$(1-t)^2/t>(9p/4)(t/(1-t)+(1-2p)^2/(2pq))$.
		\item[\rm(ii)] We have
		\begin{align*}
			\frac{3p(1-1/n)}
			{q\bigl(3+(4q-3p)(1-2/n)/(q-1/n)\bigr)}
			&\leq\frac3{11}-\frac{15}{22n}\;\;\;\;\mbox{and}\;\;\;\;\frac{(nb+1)^2}{n(n-1)b}<\frac{(t-3p/4)^2}{(3p/4)t}.
		\end{align*}
	\end{itemize}
\end{lemma}
\begin{proof}
	For \textup{(i)}, the left side has second derivative
	$16200/(40+9p)^3<1$ with respect to $p$, while the right
	side has second derivative
	$9000/(20-3p)^3+9/(4q^3)>9/4$.
	Thus their difference is concave in $p$.
	It is positive at $p=1/4$ and $p=1/3$, proving \textup{(i)}.
	
	For the first bound in \textup{(ii)}, the left side increases
	with $p$, since $p/q$ increases and $(4q-3p)/(q-1/n)$ decreases.
	Taking $p=(n-1)/(3n)$ and clearing denominators reduces the bound to
	$n^2(8n-171)+201n+70\geq0$, which holds for $n\geq25$.
	
	The second bound in \textup{(ii)} is equivalent to
	\[
	\frac{(1-1/n)(40-66p)^2}{75(40+9p)\,pb}
	>\left(1+\frac1{nb}\right)^2.
	\]
	It suffices to verify this for both terms in the maximum defining $b$.
	For $b=3/11-15/(22n)$, the left side decreases with $p$ and the
	right side is constant. For $b=q/(9p)$, the left side also decreases,
	since $40-66p$ and $(40-66p)/q=66-26/q$ are positive and decreasing,
	while the right side increases.
	
	We may therefore take $p=(n-1)/(3n)$. At this endpoint,
	$q/(9p)\leq3/11-15/(22n)$, and both values exceed $1/n$.
	Multiplying the inequality by $b$ gives
	$4(9+11/n)^2/[25(43-3/n)]>b+2/n+1/(n^2b)$.
	The right side increases with $b$ for $b>1/n$, so it suffices
	to take $b=3/11-15/(22n)$. Then $nb>6$, and hence the right
	side is less than $b+13/(6n)$. Finally, subtracting $b+13/(6n)$
	from the left side gives
	$((n-25)(1017n-439)+8672)/(825n(43n-3))>0$.
\end{proof}

\begin{lemma}\label{v56:complement-comparison}
	Let $k\geq8$, $3k+1\leq n\leq4k$, and let $x_1,\ldots,x_n$
	be normalized with $x_1\geq1/3$.
	Put $p=k/n$, $q=1-p$, $p'=k/(n-1)$ and $C=k/(k-1)$.
	Choose $G$ uniformly from $\binom{[n]\setminus\{1\}}k$ and put $Y=x(G)$.
	Take $r=(4+3x_1+2/k)/9$ and $\theta=1/(3+9x_1)$.
	Then $r$ satisfies \eqref{sol:deleted-test}.
	Moreover, $pr(1+\theta(r+Cx_1))<qx_1$ and
	\[
	\frac{5p}{24q}r\bigl(1+\theta(r+Cx_1)\bigr)
	<\left(\frac{11}{24}-p'\right)x_1
	+\theta\E[Y(Y+Cx_1)].
	\]
\end{lemma}
\begin{proof}
	We have $1/4\leq p,p'\leq1/3$ and $1/3\leq x_1\leq1$.
	To verify \eqref{sol:deleted-test}, substitute $1/n=p/k$
	and subtract its right side from its left side to obtain
	$(1-2p/k)r^2-((1-2p)x_1+p^2/(kx_1))r-pq$.
	For fixed $p$ and $k$, this expression is concave in $x_1$,
	since the coefficients of $x_1^2$ and $1/x_1$ are nonpositive.
	Thus it suffices to take $x_1=1/3$ or $x_1=1$.
	At either endpoint, expanding in $1/k$ gives negative coefficients
	for all positive powers of $1/k$. Hence both values increase with $k$.
	At $k=8$, they are $(450p^2-401p+84)/576$ and
	$(4662p^2+2327p-812)/5184$, respectively.
	The first decreases with $p$ and is positive at $p=1/3$,
	while the second increases with $p$ and is positive at $p=1/4$.
	
	For the first comparison, $p/q\leq1/(2+1/k)$ and $C\leq8/7$
	give $pr/q\leq2/9+x_1/6$ and
	$r+Cx_1<(3+9x_1)/6$. Since $x_1\geq1/3$, it follows that
	$(p/q)r(1+\theta(r+Cx_1))<35x_1/36<x_1$.
	
	For the second comparison, Lemma~\ref{lemmafactsY}\,\textup{(i)} gives
	\[
	\E[Y(Y+Cx_1)]
	=p'(1-p')\frac{n-1-nx_1^2}{n-2}-p'(C-p')x_1^2.
	\]
	For fixed $n$, $C$ and $x_1$, the expression
	$(11/24-p')x_1/\theta+\E\bigl(Y(Y+Cx_1)\bigr)$ decreases
	with $p'$, since its derivative is at most
	$12/23-x_1/\theta<0$. Taking $p'=1/3$ and using
	$C\leq8/7$ and $n\geq25$, we obtain
	\[
	\left(\frac{11}{24}-p'\right)\frac{x_1}{\theta}
	+\E\bigl(Y(Y+Cx_1)\bigr)
	\geq\frac{x_1}{8\theta}+\frac29-\frac{19x_1^2}{36}.
	\]
	Using the bounds for $pr/q$ and $r+Cx_1$ above, the right
	side of the second comparison minus its left side, divided
	by $\theta$, is at least
	$(52-201x_1(1-x_1))/864>0$.
\end{proof}

\section{Coupling and exchange for $p$-random sets}\label{gl:sec-auxiliary}

\subsection{From fixed-size to independent sampling}\label{seccouplinglemma}
A key step in our argument is to study subsequences obtained
by deleting several specified elements.
To this end, we pass from a uniformly chosen $k$-subset of $[n]$
to a $p$-random set, where $p=k/n$. We use a standard coupling argument to construct the two random sets jointly, and control the difference
between their subset sums. Our proof adapts an argument of
H\'ajek~\cite{Hajek}.
\begin{lemma}[Coupling lemma]\label{lem:sampling-transfer}
	Let $n\geq k\geq1$, and let $x_1,\ldots,x_n$ be normalized. Put $p=k/n$. Fix $0\leq r\leq n-2$ and $J\subseteq[r]$ with $0\leq k-|J|\leq n-r$. Let $A$ be a uniformly random $(k-|J|)$-subset of
	$[r+1,n]$, and put $W_k^J=x(J)+x(A)$.
	There exists a $p$-random set $B\subseteq[r+1,n]$
	such that, writing $W_B^J=x(J)+x(B)$,
	\begin{equation}\label{v3:conditional-coupling}
		\E(W_k^J-W_B^J)^2
		\leq(r+1)\left(\frac1{2\sqrt{n-r}}+\frac r{n-r}\right).
	\end{equation}
	In particular, let $A$ be a uniformly random $k$-subset of
	$[n]$, and put $W_k=x(A)$. Then there exists a $p$-random set $B\subseteq[n]$
	such that, writing $W_B=x(B)$,
	\[
	\E(W_k-W_B)^2\leq n^{-1/2}.
	\]
	Moreover, for every $\varepsilon>0$,
	\begin{equation}\label{eq:sampling-transfer}
		\prob(W_k>0)>\prob(W_B>\varepsilon)
		-\frac1{\varepsilon^2\sqrt n}.
	\end{equation}
\end{lemma}
\begin{proof}
Put $R=[r+1,n]$, $m=n-r$ and $\ell=k-|J|$. Conditional on $A$, choose independent uniform orderings of
$A$ and $R\setminus A$, and combine them to form a
permutation $\pi$ of $R$. Clearly, $A=\{\pi(1),\ldots,\pi(\ell)\}$.
For any fixed permutation $\sigma$ of $R$, the event
$\pi=\sigma$ requires $A$ to consist of the first $\ell$
elements of $\sigma$, and both orderings to agree with $\sigma$.
Consequently,
\[
\prob(\pi=\sigma)
=\frac1{\binom m\ell}\frac1{\ell!}\frac1{(m-\ell)!}
=\frac1{m!}.
\]
Hence $\pi$ is uniformly distributed over all permutations of $R$.

Independently of $A$ and the orderings, choose a binomial
random variable $M$ with parameters $m$ and $p$, and put
$B=\{\pi(1),\allowbreak\ldots,\pi(M)\}$.
For each fixed $G\subseteq R$ of size $t$, there are
$t!(m-t)!$ permutations whose first $t$ elements form $G$.
It follows that
\[
\prob(B=G)
=\prob(M=t)\frac{t!(m-t)!}{m!}
=p^t(1-p)^{m-t}.
\]
Thus $B$ is a $p$-random set of $R$.

Put $D=A\triangle B$ and $d=|M-\ell|$. Since $A$ and $B$ are initial segments of the same ordering,
one contains the other, and hence $(x(A)-x(B))^2=x(D)^2$. Moreover,
$$D=\{\pi(j):\min\{M,\ell\}<j\leq\max\{M,\ell\}\}.$$
We now condition on $M$, so the $d$ positions defining $D$
are fixed. Since $M$ is independent of $\pi$, all $m!$
orderings of $R$ remain equally likely. Each fixed $d$-subset of $R$ occupies these positions in exactly $d!(m-d)!$ orderings. Hence, conditional on
$M$, the set $D$ is a uniformly random $d$-subset of $R$. It follows that $\prob(i\in D\mid M)=\frac{d}{m}$ for $i\in R$ and $\prob(i,j\in D\mid M)=d(d-1)/(m(m-1))$ for distinct $i,j\in R$. Therefore, 
\begin{align}
	\E\bigl[x(D)^2\mid M\bigr]
	&=\frac d m\sum_{i\in R}x_i^2
	+\frac{d(d-1)}{m(m-1)}
	\sum_{\substack{i,j\in R\\i\ne j}}x_ix_j\nonumber\\
	&=\frac{d(m-d)}{m(m-1)}\sum_{i\in R}x_i^2
	+\frac{d(d-1)}{m(m-1)}x(R)^2\leq\frac{(r+1)d}{m}.\label{equlemmacoupling1}
\end{align}
To see the inequality, note that both coefficients in the second line are at most
$d/m$, while normalization gives $\sum_{i\in R}x_i^2\leq1$
and
$x(R)^2=x([r])^2\leq r\sum_{i=1}^r x_i^2\leq r$.

For the expectation of $d$, we have
\begin{align*}
	\E d
	&\leq \E|M-mp|+|mp-\ell|\leq \sqrt{\operatorname{Var}(M)}+\bigl||J|-rp\bigr|\leq \sqrt{m}/2+r.
\end{align*}
Here we use $\E M=mp$, $\operatorname{Var}(M)=mp(1-p)\leq m/4$
and $mp-\ell=|J|-rp$. Taking expectations with respect to $M$ in \eqref{equlemmacoupling1}, we obtain
\[
\E(x(A)-x(B))^2=\E\bigl[\E[x(D)^2\mid M]\bigr]
\leq\frac{r+1}{m}\E d
\leq(r+1)\left(\frac1{2\sqrt m}+\frac r m\right).
\]
This proves~\eqref{v3:conditional-coupling}. In particular,  for $r=0$, it gives
$\E(W_k-W_B)^2\leq1/(2\sqrt n)<n^{-1/2}$.

Finally, fix $\varepsilon>0$ and let
$E=\{W_B>\varepsilon,\ W_k\leq0\}$.
On $E$, we have $(W_B-W_k)^2>\varepsilon^2$. Then
\[
 \varepsilon^2\prob(E)\leq\E(W_B-W_k)^2<\frac1{\sqrt n}.
\]
Since $\{W_B>\varepsilon\}\subseteq\{W_k>0\}\cup E$, we have
\[
\prob(W_B>\varepsilon)
\leq\prob(W_k>0)+\prob(E)<\prob(W_k>0)+\frac1{\varepsilon^2\sqrt n}.
\]
So \eqref{eq:sampling-transfer} holds.
\end{proof}

\noindent{\bf Proof of Lemma \ref{corocouplinggoal}}.\;Let $A$ be a uniformly random $k$-subset of $[n]$. We need to prove that $\prob(x(A)>0)>\binom{n-1}{k-1}/\binom nk=p$. By 
Lemma~\ref{lem:sampling-transfer}, there exists a $p$-random set
$B'$ for which~\eqref{eq:sampling-transfer} holds.
Since $B$ and $B'$ have the same distribution,
\[
 \prob\bigl(x(A)>0\bigr)
 >\prob\bigl(x(B')>\varepsilon\bigr)
       -\frac1{\varepsilon^2\sqrt n}
 =\prob\bigl(x(B)>\varepsilon\bigr)
       -\frac1{\varepsilon^2\sqrt n}\geq p,
\]
as required. {\hfill $\square$}

\subsection{Moments of weighted Bernoulli sums}

The following lemma collects the moment estimates we need.
\begin{lemma}\label{lemmamomentW}
	Let $x_1,\ldots,x_n$ and $p\in(0,1)$ be real numbers, and let $B_1,\ldots,B_n$ be independent Bernoulli variables with
	parameter $p$. Put $q=1-p$ and $W=\sum_{i=1}^n x_i(B_i-p)$. Then:
	\begin{itemize}
		\item[\rm(i)]
		$\E W=0$,
		$\E W^2=pq\sum_{i=1}^n x_i^2$ and
		$\E W^4=3(\E W^2)^2+pq(1-6pq)\sum_{i=1}^n x_i^4$.
		
		\item[\rm(ii)]
		If $\sum_{i=1}^n x_i^2=1$ and $1/5\leq p\leq1/2$, then $\E W^4/(pq)\leq\frac9{16}+\frac32(p-\frac14)_+$ and
		$\E W_+>\frac{11}{100}$.
	\end{itemize}
\end{lemma}
\begin{proof}
	Write $\beta=\sum_{i=1}^n x_i^4$ and $\kappa=\E W^4/(p^2q^2)$ for short.
	
	(i)\;For each $i$, the variable $B_i-p$ equals $q$ with probability
	$p$ and $-p$ with probability $q$. So it is routine to check that  $\E(B_i-p)=0$, $\E(B_i-p)^2=pq$ and $\E(B_i-p)^4=pq(1-3pq)$. Then clearly $\E W=0$. In the expansion of a moment of $W$, any product in which an
	index occurs exactly once has expectation zero by independence. Thus $\E W^2=pq\sum_{i=1}^n x_i^2$. For the fourth moment, the surviving terms have either four
	equal indices or two equal pairs. Each pair of distinct indices
	occurs in six orders, so
	\begin{align*}
		\E W^4
		&=\sum_{i=1}^n x_i^4\E(B_i-p)^4
		+6\sum_{1\leq i<j\leq n}x_i^2x_j^2
		\E(B_i-p)^2\E(B_j-p)^2\\
		&=pq(1-3pq)\beta
		+3p^2q^2\left(\left(\sum_{i=1}^n x_i^2\right)^2-\beta\right)=3(\E W^2)^2+pq(1-6pq)\beta.
	\end{align*}
	
	(ii)\; Assume $\sum_{i=1}^n x_i^2=1$ and $1/5\leq p\leq1/2$. Since $\sum_i x_i^2=1$, we have $0\leq\beta\leq1$. Also, $pq\geq4/25$. Then by (i), we obtain
	\[
	\kappa=3+\bigl((pq)^{-1}-6\bigr)\beta
	\leq\max\{3,(pq)^{-1}-3\}\leq\frac{13}{4}.
	\]
	To estimate $pq\kappa$, we use
	$1-3pq\leq13/25<9/16$ and
	\[
	3pq=\frac9{16}+\frac32\left(p-\frac14\right)
	-3\left(p-\frac14\right)^2
	\leq\frac9{16}+\frac32\left(p-\frac14\right)_+.
	\]
	It follows that
	\[
	pq\kappa\leq\max\{3pq,1-3pq\}
	\leq\frac9{16}+\frac32\left(p-\frac14\right)_+.
	\]
Finally, we have from Lemma~\ref{lem:general-moments} (i) that $\E W_+\geq0.5\sqrt{\E W^2/\kappa}\geq2/(5\sqrt{13})>11/100$.
\end{proof}

\subsection{The exchange inequality for $p$-random sets}
For later use, let $x_1,\ldots,x_m$ be real numbers and let
$B\subseteq[m]$ be a $p$-random set, where $0<p<1$. Define
\begin{equation}\label{equdefgammab}
	\Gamma_p=\Gamma_p(x_1,\ldots,x_m)=\max\bigl(\{(1-p)x_i:x_i\geq0\}
	\cup\{-px_i:x_i<0\}\bigr).
\end{equation}
The following lemma is the analogue of
Lemma~\ref{lemmaexchangeprob} for a $p$-random set. Let us note that the conclusion of the lemma can equivalently be written as
\[
\E(Z-t)_+^2
\leq (\E Z^2+t\Gamma_p)\prob(Z>t)
+(\Gamma_p-t)\E(Z-t)_+.
\]
For our applications, it is more convenient to state the lemma
as a bound on $\E[Z^2;Z>t]$.
\begin{lemma}[Exchange inequality for $p$-random sets]\label{gl:threshold}
	Let $x_1,\ldots,x_m$ be real numbers, and let $0<p<1$.
	Choose a $p$-random set $B\subseteq[m]$, and put
	$Z=x(B)-p\sum_{i=1}^mx_i$. Let $\Gamma_p$
	be defined by \eqref{equdefgammab}. Then for every real $t$,
	\begin{equation}\label{gl:threshold-goal}
		\E[Z^2;Z>t]
		\leq(\E Z^2)\prob(Z>t)
		+(t+\Gamma_p)\E[Z;Z>t].
	\end{equation}
\end{lemma}
\begin{proof}
	Write $q=1-p$ for short. If all the $x_i$ are zero, the assertion is immediate. So we suppose $I:=\{i\in[m]:x_i\ne0\}\neq\emptyset$. For each $i\in[m]$, put $B_i=\mathbf1_{\{i\in B\}}$. Then clearly $
		Z=\sum_{i\in I}x_i(B_i-p)$, and Lemma~\ref{lemmamomentW}\,\textup{(i)} yields
		$\E Z^2=pq\sum_{i\in I}x_i^2$. It follows that
		\begin{equation}\label{equlemmaexchangeineq20}
		\E[Z^2;Z>t]-(\E Z^2)\prob(Z>t)=\sum_{i\in I}\E[(x_i(B_i-p)Z-pq x_i^2)\mathbf{1}_{\{Z>t\}}].
	\end{equation}
	
	Fix an $i\in I$. We condition on all the variables except $B_i$. Write 
	$\mathcal{F}_i=\sigma(B_j:j\in[m]\setminus\{i\})$. The two choices $i\in B$ and $i\notin B$ give two values of $Z$
	that differ by $|x_i|$. Since $B_i$ is independent of
	$\mathcal F_i$, the larger value occurs with probability $s_i$,
	where $s_i=p$ if $x_i>0$ and $s_i=q$ if $x_i<0$. Write $\ell_i$ for the smaller value. It is routine to check that
	$$\ell_i=Z-(x_i(B_i-p)+s_i|x_i|)=\sum_{j\ne i}x_j(B_j-p)-s_i|x_i|.$$	
Thus $\ell_i$ is $\mathcal F_i$-measurable, and
	\[
	\prob(Z=\ell_i+|x_i|\mid\mathcal F_i)=s_i\;\;\;\;\mbox{and}\;\;\;\;\prob(Z=\ell_i\mid\mathcal F_i)=1-s_i.
	\]
In terms of $\ell_i$, using $(B_i-p)^2=pq+(1-2p)(B_i-p)$ and
$(1-2p)x_i=(1-2s_i)|x_i|$, we get
	\begin{align}
		x_i(B_i-p)Z-pq x_i^2
		&=x_i(B_i-p)
		\left((1-2p)x_i+\sum_{j\ne i}x_j(B_j-p)\right)\nonumber\\
		&=x_i(B_i-p)\bigl(\ell_i+(1-s_i)|x_i|\bigr).\label{equlemmaexchangeineq21}
	\end{align}

	Next, we consider $\E[Z;Z>t]$. Since $x_i(B_i-p)=Z-\ell_i-s_i|x_i|$, the value of $x_i(B_i-p)$ is $(1-s_i)|x_i|$ when $Z=\ell_i+|x_i|$, and $-s_i|x_i|$ when $Z=\ell_i$. Therefore, using $s_i(1-s_i)=pq$, 
	\begin{align}
		\E\bigl[x_i(B_i-p)\mathbf1_{\{Z>t\}}
		\mid\mathcal{F}_i\bigr]&=s_i(1-s_i)|x_i|
		\mathbf1_{\{\ell_i+|x_i|>t\}}+(1-s_i)(-s_i|x_i|)
		\mathbf1_{\{\ell_i>t\}}\nonumber\\
		&=pq|x_i|
		\mathbf1_{\{\ell_i\leq t<\ell_i+|x_i|\}}.\label{equlemmaexchangeineq22}
	\end{align}
	By applying the law of total expectation and summing over $i\in I$, we obtain
	\begin{equation}\label{gl:threshold-first}
		\E[Z;Z>t]
		=pq\sum_{i\in I}|x_i|
		\prob(\ell_i\leq t<\ell_i+|x_i|).
	\end{equation}
	
	Note that $\ell_i+(1-s_i)|x_i|$ is $\mathcal{F}_i$-measurable. So for each $i\in I$, 
	\begin{align*}
		\E\bigl[
		x_i(B_i-p)\bigl(\ell_i+(1-s_i)|x_i|\bigr)
		\mathbf1_{\{Z>t\}}
		\bigr]&=
		\E\Bigl[
		\bigl(\ell_i+(1-s_i)|x_i|\bigr)
		\E\bigl[
		x_i(B_i-p)\mathbf1_{\{Z>t\}}
		\mid\mathcal{F}_i\bigr]
		\Bigr]\\
		&=
		pq|x_i|\,
		\E\bigl[
		\bigl(\ell_i+(1-s_i)|x_i|\bigr)
		\mathbf1_{\{\ell_i\leq t<\ell_i+|x_i|\}}
		\bigr],
	\end{align*}
	where in the second step we used \eqref{equlemmaexchangeineq22}. By combining this with \eqref{equlemmaexchangeineq20} and \eqref{equlemmaexchangeineq21}, we derive
	\begin{align*}
		\E[Z^2;Z>t]-(\E Z^2)\prob(Z>t)&=\sum_{i\in I}\E[x_i(B_i-p)\bigl(\ell_i+(1-s_i)|x_i|\bigr)\mathbf{1}_{\{Z>t\}}]\\
		&=pq\sum_{i\in I}|x_i|\,
		\E\bigl[
		(\ell_i+(1-s_i)|x_i|)
		\mathbf1_{\{\ell_i\leq t<\ell_i+|x_i|\}}
		\bigr]\\
		&\leq(t+\Gamma_p)pq\sum_{i\in I}|x_i|
		\prob(\ell_i\leq t<\ell_i+|x_i|)\\
		&=(t+\Gamma_p)\E[Z;Z>t].
	\end{align*}
	Here the inequality uses
	$\Gamma_p=\max_{i\in I}(1-s_i)|x_i|$ and $\ell_i\leq t$
	on the event $\ell_i\leq t<\ell_i+|x_i|$.
	The last equality follows from~\eqref{gl:threshold-first}.
	This completes the proof.
\end{proof}
\section{The cap-move technique and weighted Bernoulli sums}\label{gl:sec-independent}
\subsection{Tail bounds via coordinate deletion}
We now establish the tail bounds outlined in
Section~\ref{subsec:thm12}.
The following lemma adapts Han's argument~\cite{Han2026}
to weighted Bernoulli sums at every positive threshold,
including thresholds below the mean.

\begin{lemma}\label{gl:deletion}
	Let $N$ be a positive integer, and let $w_1,\ldots,w_N>0$. Let $B_1,\ldots,B_N$ be independent Bernoulli variables with parameters
	in $(0,1)$. Write $X_i=w_iB_i$ for $1\leq i\leq N$, and put $S=\sum_{i=1}^N X_i$. Fix $\lambda>0$, and let  $r_0=\E[\lambda-S\mid S<\lambda]$. Then for every $M$ with $\max_{1\leq i\leq N}\E X_i\leq M<r_0$, we have
	\begin{equation*}
		\prob(S<\lambda)\geq
		\left(1-\frac{M}{r_0}\right)^j
		\frac{\lambda-\E S+jM}{r_0},
	\end{equation*}
	where $j=\lfloor(\E S-\lambda+r_0)/M\rfloor$.
\end{lemma}
\begin{proof}
	Write $A=\{S<\lambda\}$ for short. First, fix an arbitrary ordering $i_1,\ldots,i_N$ of $[N]$.
Put $F_0=\Omega$ and
$F_t=\{X_{i_1}=\cdots=X_{i_t}=0\}$ for $1\leq t\leq N$.
For $0\leq t\leq N$, put $c_t=\prob(A\mid F_t)$. Note that all these conditional probabilities are defined and positive, because $\{S=0\}\subseteq A\cap F_t$ and $\prob(S=0)>0$. By independence, $c_t$ is the probability that the sum
remaining after these $t$ deletions is less than $\lambda$. 
For each $1\leq t\leq N$, independence gives
	\begin{align}
	c_t=\frac{\prob(A\cap F_t)}{\prob(F_t)}=\frac{\prob(\{S-X_{i_t}<\lambda\}\cap F_{t-1}\cap\{X_{i_t}=0\})}{\prob(F_{t-1}\cap\{X_{i_t}=0\})}=\prob(S-X_{i_t}<\lambda\mid F_{t-1}).\label{equct}
	\end{align}
	It follows that
	$$c_t\geq\prob(S<\lambda\mid F_{t-1})=c_{t-1},\;t=1,2,\ldots,N.$$
	Since $\prob(S=0)>0$ and $\lambda>0$, we have
	$0<c_0\leq\cdots\leq c_N=1$. Consequently,
	\[
	\prob(A)=c_0=\prod_{t=1}^N\frac{c_{t-1}}{c_t}.
	\]
	
	Let us bound each of these ratios from below. For $0\leq t\leq N$, put
\[
g_t=\E[S\mid F_t]-\E[S\mid A\cap F_t].
\]
	This is the decrease in the conditional mean when we impose
	$A$ in addition to $F_t$. Define its decrement at step $t$ by $z_t=g_{t-1}-g_t$. By independence, $\E[S\mid F_t]=\sum_{i\in\{i_j:j>t\}}\E X_{i}$. So
	$$\E[S\mid F_{t-1}]-\E[S\mid F_{t}]=\E X_{i_t}.$$
	This yields
	\begin{equation}\label{equdefzt}
	z_t=g_{t-1}-g_t=\E X_{i_t}
	+\E[S\mid A\cap F_t]-\E[S\mid A\cap F_{t-1}].
	\end{equation}
	Also, $S=0$ on $F_N$, so $g_N=0$ and 
	\[
	\sum_{t=1}^N z_t=g_0-g_N=\E S-\E[S\mid A]=\E S-\lambda+r_0.
	\]
In particular, the sum is the same for every ordering of $[N]$.
	
	Next, we choose an ordering so that the means
	$\E[S\mid A\cap F_t]$ are nonincreasing.
	Suppose that the first $t-1$ indices have been chosen. Since the previously chosen variables vanish on $F_{t-1}$,
	\[
	\sum_{i\notin\{i_1,\ldots,i_{t-1}\}}
	\operatorname{Cov}[S,X_i\mid A\cap F_{t-1}]
	=\operatorname{Var}[S\mid A\cap F_{t-1}]\geq0.
	\]
	Then there exists $i_t\in[N]\setminus\{i_1,\ldots,i_{t-1}\}$ such that $\operatorname{Cov}[S,X_{i_t}\mid A\cap F_{t-1}]\geq0$. For simplicity, write $G=A\cap F_{t-1}$ and $C=\{X_{i_t}=0\}$. The covariance can be written as
\begin{align*}
\operatorname{Cov}[S,X_{i_t}\mid G]&=\E[SX_{i_t}\mid G]-\E[S\mid G]\E[X_{i_t}\mid G]\\
&=w_{i_t}\left(\E[S\mid G]-\E[S\mathbf{1}_{C}\mid G]-\E[S\mid G](1-\prob(C\mid G))\right)\\
&=w_{i_t}(\prob(C\mid G)\E[S\mid G]-\E[S\mathbf{1}_{C}\mid G])\\
&=w_{i_t}\prob(C\mid G)\cdot(\E[S\mid G]-\E[S\mid G\cap C]).
\end{align*}
Here $X_{i_t}=w_{i_t}(1-\mathbf{1}_{C})$ and
$F_t=F_{t-1}\cap C$. By assumption, $w_{i_t}>0$. Also,
$\{S=0\}\subseteq G\cap C$ and $\prob(S=0)>0$, so
$\prob(C\mid G)>0$. Hence
$$\E[S\mid A\cap F_{t-1}]-\E[S\mid A\cap F_{t}]=\frac{\operatorname{Cov}[S,X_{i_t}\mid A\cap F_{t-1}]}{w_{i_t}\prob(X_{i_t}=0\mid A\cap F_{t-1})}\geq0,$$
as desired.
	
	We next prove that $z_t\geq0$ and estimate the ratios $c_{t-1}/c_t$. Write
	$$r_t=\lambda-\E[S\mid A\cap F_{t}],\;t=1,\ldots,N.$$
By our choice of the ordering, we have $r_{N}\geq r_{N-1}\geq\cdots\geq r_0>0$. By \eqref{equdefzt},
\begin{align}
	r_t&=\lambda-\E[S\mid A\cap F_t]=r_{t-1}+\E X_{i_t}-z_t,\;t=1,\ldots,N.\label{equlemmadeletion1}
\end{align}

Fix a step $t$. By a routine computation,
\begin{align*}
\E\bigl[(\lambda-S)_+\mid F_{t-1}\bigr]
&=\E[(\lambda-S)\mathbf{1}_{A}\mid F_{t-1}]=\prob(A|F_{t-1})\E[\lambda-S\mid A\cap F_{t-1}]=c_{t-1}r_{t-1}.
\end{align*}
Since $S-X_{i_t}=\sum_{\ell\ne i_t}X_\ell$, both
$(\lambda-S+X_{i_t})_+$ and the event $F_{t-1}$ depend only
on variables other than $X_{i_t}$.
Using $F_t=F_{t-1}\cap\{X_{i_t}=0\}$, we obtain
\begin{align*}
\E\bigl[(\lambda-S+X_{i_t})_+\mid F_{t-1}\bigr]&=\frac{\E\bigl[(\lambda-S+X_{i_t})_+\mathbf1_{F_{t-1}}\bigr]}{\prob(F_{t-1})}=\frac{\E\bigl[(\lambda-S+X_{i_t})_+
	\mathbf1_{F_{t-1}}\mathbf1_{\{X_{i_t}=0\}}\bigr]}
{\prob(F_{t-1}\cap\{X_{i_t}=0\})}\\
&=\E\bigl[(\lambda-S+X_{i_t})_+\mid F_t\bigr]=\E\bigl[(\lambda-S)_+\mid F_t\bigr]=c_tr_t.
\end{align*}
Then by $0\leq(\lambda-S+X_{i_t})_+-(\lambda-S)_+
\leq X_{i_t}\mathbf1_{\{S-X_{i_t}<\lambda\}}$, we derive
	\[
	\begin{aligned}
	c_tr_t-c_{t-1}r_{t-1}
		&=\E\bigl[(\lambda-S+X_{i_t})_+\mid F_{t-1}\bigr]-\E\bigl[(\lambda-S)_+\mid F_{t-1}\bigr]\\
		&\leq
		\E\bigl[X_{i_t}\mathbf1_{\{S-X_{i_t}<\lambda\}}
		\mid F_{t-1}\bigr]=\E X_{i_t}\,
		\prob(S-X_{i_t}<\lambda\mid F_{t-1})=\E X_{i_t}\,c_t,
	\end{aligned}
	\]
where the last step uses \eqref{equct}. This together with \eqref{equlemmadeletion1} yields
\begin{align*}
c_tz_t=c_t(r_{t-1}+\E X_{i_t}-r_t)\geq r_{t-1}(c_t-c_{t-1}).
\end{align*}
Since $c_t\geq c_{t-1}>0$, this implies $z_t\geq0$.
By~\eqref{equlemmadeletion1} and $r_t\geq r_{t-1}$, we also have
$z_t\leq\E X_{i_t}\leq M<r_0$.
It follows that
	\[
	\frac{c_{t-1}}{c_t}
	\geq1-\frac{z_t}{r_{t-1}}
	\geq1-\frac{z_t}{r_0}.
	\]
	Multiplying over all steps gives
	\[
	\prob(A)=c_0\geq
	\prod_{t=1}^N\left(1-\frac{z_t}{r_0}\right).
	\]
	
	It remains to estimate this product. We will use the following inequality: if $0<Q<1$,
$0\leq v_t\leq Q$ for $1\leq t\leq m$, and
$\ell=\lfloor(\sum_{t=1}^m v_t)/Q\rfloor$, then
\begin{equation}\label{gl:capped-product}
	\prod_{t=1}^m(1-v_t)
	\geq
	(1-Q)^\ell
	\left(1-\sum_{t=1}^m v_t+\ell Q\right).
\end{equation}
We prove this by induction on $m$. For $m=1$, equality
holds trivially. Suppose $m\geq2$, and write
$\sum_{t=1}^{m-1}v_t=hQ+a$, where $h$ is a nonnegative
integer and $0\leq a<Q$. By the induction hypothesis,
\[
\prod_{t=1}^m(1-v_t)
\geq (1-Q)^h(1-a)(1-v_m).
\]
If $a+v_m<Q$, then $\ell=h$ and
$(1-a)(1-v_m)\geq1-a-v_m$, which gives
\eqref{gl:capped-product}.
If $a+v_m\geq Q$, then $\ell=h+1$ and
\[
(1-a)(1-v_m)
-(1-Q)(1-a-v_m+Q)
=(Q-a)(Q-v_m)\geq0.
\]
This again gives \eqref{gl:capped-product}, completing
the induction.

Now we apply \eqref{gl:capped-product} with $v_t=z_t/r_0$
and $Q=M/r_0$. Since $0\leq z_t\leq M<r_0$ and
$\sum_tz_t=\E S-\lambda+r_0$, the integer $\ell$
in that inequality equals $j$. Therefore,
\[
\begin{aligned}
	\prob(A)
	&\geq \prod_{t=1}^N\left(1-\frac{z_t}{r_0}\right)\geq
	\left(1-\frac{M}{r_0}\right)^j
	\left(1-\frac{\E S-\lambda+r_0-jM}{r_0}\right)\\
	&=
	\left(1-\frac{M}{r_0}\right)^j
	\frac{\lambda-\E S+jM}{r_0},
\end{aligned}
\]
as required.
\end{proof}
\begin{lemma}\label{v3:deletion-cap}
	Let $x_1,\ldots,x_n$ be real numbers that are not all zero. Fix $p\in(0,1)$,
	and let $B_1,\ldots,B_n$ be independent Bernoulli variables
	with parameter $p$.
	Put $W=\sum_{i=1}^n x_i(B_i-p)$, and let $\Gamma_p$
	be as in~\eqref{equdefgammab}. For every $t\geq0$, the following hold.
	\begin{itemize}
		\item[\rm(i)]
		If $\prob(W>t)>0$, then for every $M$ with $\Gamma_p\leq M<r:=\E[W-t\mid W>t]$, we have
		\[
		\prob(W>t)\geq
		\left(1-\frac{M}{r}\right)^j
		\frac{jM-t}{r}\;\;\;\;\mbox{for}\; j=\left\lfloor\frac{r+t}{M}\right\rfloor.
		\]
		\item[\rm(ii)]We have
		\[
		\prob(W>-t)\geq
		\min\left\{\frac{t}{t+\Gamma_p},e^{-1}\right\}.
		\]
	\end{itemize}
\end{lemma}
\begin{proof}
	Put $I=\{i\in[n]:x_i\ne0\}$. For each $i\in I$, put $X_i=x_i(1-B_i)$ if $x_i>0$,
	and $X_i=(-x_i)B_i$ if $x_i<0$.
	These variables are independent and take zero and a positive
	value with positive probabilities.
	By the definition of $\Gamma_p$, we have
	$\E X_i\leq\Gamma_p$ for every $i\in I$.
	Writing $S=\sum_{i\in I}X_i$, we have $W=\E S-S$.
	
	(i)\;Since $W\leq\E S$ and $\prob(W>t)>0$,
	the threshold $\lambda=\E S-t$ is positive.
	Moreover, $\{S<\lambda\}=\{W>t\}$ and
	$\lambda-S=W-t$, so the parameter $r_0$
	in Lemma~\ref{gl:deletion} equals $r$.
	Applying that lemma with $\E X_i\leq\Gamma_p\leq M$
	and $\E S-\lambda=t$, we obtain (i).
	
	(ii)\; We may certainly assume $t>0$. Put $r'=\E[W+t\mid W>-t]$.
	Since $\E W=0$, we have $\prob(W>-t)>0$ and
	$\prob(W>-t)r'=\E(W+t)_+\geq t$.
	If $r'\leq t+\Gamma_p$, then
	$\prob(W>-t)\geq t/r'\geq t/(t+\Gamma_p)$, as required. Suppose that $r'>t+\Gamma_p$.
	We apply Lemma~\ref{gl:deletion} with
	$\lambda=\E S+t$ and $M=\Gamma_p$.
	Here $\lambda>0$, $M<r'$ and
	$\{S<\lambda\}=\{W>-t\}$. Then for $j=\left\lfloor(r'-t)/\Gamma_p\right\rfloor\geq1$,
	\[
	\prob(W>-t)\geq
	\left(1-\frac{\Gamma_p}{r'}\right)^j
	\frac{t+j\Gamma_p}{r'}.
	\]
	Put $a=(r'-t)/\Gamma_p>1$ and $b=t/\Gamma_p$. We use the inequality that 
	$(1-\theta)+\theta z\geq z^\theta$ for
	$0\leq\theta\leq1$ and $z>0$. Taking $\theta=a-j$ and $z=1-1/(a+b)$, we obtain
	\[
	\prob(W>-t)\geq
	\left(1-\frac1{a+b}\right)^a.
	\]
	
	For $s\in[b-1,b]$, it is easy to check that $\frac1{1+s/a}\leq1-\frac1a+\frac1{a(1+s)}$. Then
	\[
	-a\log\left(1-\frac1{a+b}\right)
	=\int_{b-1}^{b}\frac{ds}{1+s/a}
	\leq1-\frac1a+\frac1a\log\frac{b+1}{b}.
	\]
	Taking exponentials and using the lower bound on
	$\prob(W>-t)$, we obtain
	\[
	\prob(W>-t)
	\geq e^{-1}\left(\frac{eb}{1+b}\right)^{1/a}
	\geq e^{-1}\min\left\{1,\frac{eb}{1+b}\right\}
	=\min\left\{e^{-1},\frac{t}{t+\Gamma_p}\right\}.
	\]
	This proves (ii).
\end{proof}
\subsection{Upper tails and the largest weight}
Using the probability inequalities
obtained by the cap-move technique, we can prove the following tail bound
for weighted Bernoulli sums at a threshold slightly above
the mean. Together with our coupling lemma, this result
will give sufficiently many nonnegative $k$-sets in the
complement of each negative $k$-set containing $1$, just as
Proposition~\ref{sol:far} does in the proof of
Theorem~\ref{thmmain}. As an application, we also deduce
the sharp bound in Theorem~\ref{thm:bernoulli-positive}.
\begin{proposition}\label{gl:pq}\label{gl:shifted-pq}
	Let $N$ be a positive integer and let $0<p<1$. Let
	$x_1,\ldots,x_N$ be real numbers, not all zero.
	Let $B_1,\ldots,B_N$ be independent Bernoulli variables
	with parameter $p$, and put
	$W=\sum_{i=1}^N x_i(B_i-p)$ and
	$\sigma=(\sum_{i=1}^N x_i^2)^{1/2}$.
	For every $0<\varepsilon\leq1/1000$, we have
	\begin{equation}\label{gl:shifted-pq-bound}
		\prob(W>\varepsilon\sigma)
		>p(1-p)-C_p\varepsilon,
	\end{equation}
where we may take $C_p=2/\min\{p,1-p\}$. If $0.2\leq p\leq0.8$, we may take $C_p=6$.
\end{proposition}
\begin{proof}
	Put $q=1-p$.
	Since
	$x_i(B_i-p)=(-x_i)((1-B_i)-q)$
	and the variables $1-B_i$ are independent Bernoulli variables
	with parameter $q$, interchanging $p$ and $q$ preserves both
	the random sum and the proposed bounds.
	Hence, we may assume $p\leq q$. Then certainly $p\leq1/2$. 
	By dividing the coefficients by $\sigma$, we may also assume
	$\sum_i x_i^2=1$.
	Then $\E W=0$ and $\E W^2=pq>0$, which gives 
	$m_0:=\E W_+>0$. Put 
	$$c_\varepsilon=\prob(W>\varepsilon),\;\;m_{+,\varepsilon}=\E(W-\varepsilon)_+\;\;\mbox{and}\;\;m_{-,\varepsilon}=\E(W-\varepsilon)_-.$$
Let us estimate $c_\varepsilon$ for
	$0<\varepsilon<pm_0$. Note that $m_{+,\varepsilon}\geq m_0-\varepsilon>0$, which gives $c_\varepsilon>0$. Note also that $\E W=0$ yields $c_\varepsilon<1$ and
	$m_{-,\varepsilon}=m_{+,\varepsilon}+\varepsilon$.
	
	Suppose first that
	$|x_i|\leq m_{-,\varepsilon}/c_\varepsilon$ for every $i$.
	We will apply Lemma~\ref{v3:deletion-cap} (i).
	Put
	$r_\varepsilon=\E[W-\varepsilon\mid W>\varepsilon]
	=m_{+,\varepsilon}/c_\varepsilon$,
	and take $M=qm_{-,\varepsilon}/c_\varepsilon$.
	By the definition of $\Gamma_p$ and $p\leq q$, we have
	$\Gamma_p\leq q\max_i|x_i|\leq M$.
	Moreover,
	\[
	\frac{M}{r_\varepsilon}
	=q\left(1+\frac{\varepsilon}{m_{+,\varepsilon}}\right)
	\leq q\left(1+\frac{\varepsilon}{m_0-\varepsilon}\right)
	<1,
	\]
	where the last inequality follows from $\varepsilon<pm_0$.
	Thus the lemma applies with the integer $j=\lfloor(r_\varepsilon+\varepsilon)/M\rfloor=1$, since 
	\[
	1<\frac{r_\varepsilon+\varepsilon}{M}
	=
	\frac{m_{+,\varepsilon}+c_\varepsilon\varepsilon}
	{q(m_{+,\varepsilon}+\varepsilon)}
	<
	\frac1q\leq2.
	\]
	Consequently,
	\[
	\begin{aligned}
		c_\varepsilon
		&\geq
		\left(1-\frac{M}{r_\varepsilon}\right)
		\frac{M-\varepsilon}{r_\varepsilon}=
		\left(p-q\frac{\varepsilon}{m_{+,\varepsilon}}\right)
		\left(q+(q-c_\varepsilon)
		\frac{\varepsilon}{m_{+,\varepsilon}}\right).
	\end{aligned}
	\]
	We multiply both sides by $m_{+,\varepsilon}^2$ and collect
	the terms containing $c_\varepsilon$:
	\[
	c_\varepsilon
	(m_{+,\varepsilon}+\varepsilon)
	(m_{+,\varepsilon}-q\varepsilon)
	\geq
	q(pm_{+,\varepsilon}-q\varepsilon)
	(m_{+,\varepsilon}+\varepsilon).
	\]
	Since $M<r_\varepsilon$ implies
	$q\varepsilon<pm_{+,\varepsilon}$, all factors on the left-hand side are positive, and hence
	\begin{equation}\label{gl:pq-shift-intermediate}
		\begin{aligned}
			c_\varepsilon
			&\geq
			\frac{q(pm_{+,\varepsilon}-q\varepsilon)}
			{m_{+,\varepsilon}-q\varepsilon}=
			pq-\frac{q^3\varepsilon}
			{m_{+,\varepsilon}-q\varepsilon}.
		\end{aligned}
	\end{equation}
	
	Next, suppose
	$|x_i|>m_{-,\varepsilon}/c_\varepsilon$
	for some $i\in[N]$.
	Without loss of generality, suppose
	$|x_1|>m_{-,\varepsilon}/c_\varepsilon$.
	Put $Z=\sum_{i=2}^N x_i(B_i-p)$.
	If $x_1>0$, put $C=B_1$ and $s=p$;
	if $x_1<0$, put $C=1-B_1$ and $s=q$.
	Then $C$ is a Bernoulli variable with parameter $s$,
	independent of $Z$, and $W=Z+|x_1|(C-s)$.
	By independence,
	\[
	\begin{aligned}
		c_\varepsilon
		&\geq
		\prob(C=1,\ Z>\varepsilon-(1-s)|x_1|)=s\prob(Z>\varepsilon-(1-s)|x_1|).
	\end{aligned}
	\]
	Thus
	$\prob(Z\leq\varepsilon-(1-s)|x_1|)
	\geq1-c_\varepsilon/s$.
	On $\{C=0,\ Z\leq\varepsilon-(1-s)|x_1|\}$,
	we have $W-\varepsilon\leq-|x_1|$. It follows that
	\[
	\begin{aligned}
		m_{-,\varepsilon}
		&\geq |x_1|
		\prob(C=0,\ Z\leq\varepsilon-(1-s)|x_1|)\\
		&=(1-s)|x_1|
		\prob(Z\leq\varepsilon-(1-s)|x_1|)\geq(1-s)|x_1|(1-c_\varepsilon/s).
	\end{aligned}
	\]
	Since $s(1-s)=pq$ and
	$m_{-,\varepsilon}<c_\varepsilon|x_1|$, we obtain $
	pq|x_1|
	\leq s m_{-,\varepsilon}
	+(1-s)c_\varepsilon|x_1|
	<c_\varepsilon|x_1|$. 
	Hence $c_\varepsilon>pq$.
	In particular, \eqref{gl:pq-shift-intermediate} holds
	in both cases.
	
	We now deduce the bounds. By Lemma \ref{lemmamomentW} (i), we have 
	\[
	\kappa:=\frac{\E W^4}{p^2q^2}
	=3+\left(\frac1{pq}-6\right)\sum_i x_i^4
	\leq\max\left\{3,\frac1{pq}-3\right\}
	<\frac1{pq},
	\]
	where in the second step we used $\sum_i x_i^4\leq(\sum_i x_i^2)^2=1$. From Lemma \ref{lem:general-moments} (i), $m_0\geq\frac{\sqrt{pq}}{2\sqrt{\kappa}}>\frac{pq}{2}$. For $0<\varepsilon<pm_0$, we also have $
	m_{+,\varepsilon}-q\varepsilon
	\geq m_0-(1+q)\varepsilon
	>q^2m_0$. These together with \eqref{gl:pq-shift-intermediate} yield $
	c_\varepsilon
	>pq-q\varepsilon/m_0
	>pq-2\varepsilon/p$. 
	If $\varepsilon\geq pm_0$, then
	$pq-2\varepsilon/p\leq pq-2m_0<0$, so the same bound
	holds trivially.
	This proves \eqref{gl:shifted-pq-bound} with
	$C_p=2/\min\{p,q\}$.
	
	For the improved constant, our symmetry reduction allows us
	to assume $0.2\leq p\leq0.5$. By Lemma~\ref{lemmamomentW} (ii), we have $m_0>11/100$. 
	For $0<\varepsilon\leq0.001$, it follows that
	$\varepsilon<pm_0$ and $m_{+,\varepsilon}>0.1$.
	Since $q\leq0.8$, we have $q^3/(m_{+,\varepsilon}-q\varepsilon)<0.8^3/(0.1-0.8\cdot0.001)<6$, and so \eqref{gl:pq-shift-intermediate} proves
	\eqref{gl:shifted-pq-bound} with $C_p=6$.
\end{proof}
\noindent{\bf Proof of Theorem~\ref{thm:bernoulli-positive}}.\;
	Put $W=X-\E X=\sum_{i=1}^{n}x_i(B_i-p)$ and
	$\sigma=(\sum_{i=1}^{n}x_i^2)^{1/2}>0$.
	By Proposition~\ref{gl:pq}, for every
	$0<\varepsilon\leq1/1000$, we have
	\[
	\prob(X>\E X+\varepsilon\sigma)
	>p(1-p)-C_p\varepsilon.
	\]
	Letting $\varepsilon\downarrow0$ and using continuity
	of probability, we derive $\prob(X>\E X)\geq p(1-p)$.
	{\hfill$\square$}\vspace{1em}
	
In our application of the coupling criterion (Lemma~\ref{corocouplinggoal}),
we need to understand how the weights behave when the upper-tail
probability there is below the required bound. The following lemma bounds
$-x_n$ in terms of $x_1$ and shows that $x_1$ itself cannot be much
smaller than $1/3$.
\begin{lemma}\label{np:cap-consequences}
There is an absolute constant $C>0$ such that the following holds. Let $x_1\geq\cdots\geq x_n$ be real numbers with $x_1>0$
and $\sum_{i=1}^n x_i^2=1$. Let $\eta,\varepsilon\geq0$
with $\eta+\varepsilon\leq1/1000$, and suppose
$1/5\leq p\leq1/4+\eta$. Let
$B_1,\ldots,B_n$ be independent Bernoulli variables of parameter
$p$, and put $W=\sum_{i=1}^n x_i(B_i-p)$. Let $\Gamma_p=\max\{(1-p)x_1,p(-x_n)\}$ be defined in \eqref{equdefgammab}. If $\prob(W>\varepsilon)\leq p+\varepsilon$, then $\Gamma_p=(1-p)x_1$, $-x_n\leq\frac{1-p}{1-2p}x_1+C\varepsilon$ and $x_1\geq\frac13-C(\eta+\varepsilon)$.
\end{lemma}
\begin{proof}
Put $q=1-p$ and $c=\prob(W>\varepsilon)$. By Lemma~\ref{lemmamomentW}~\textup{(ii)}, we have 
$\E W_+>11/100$. Since $\varepsilon\leq1/1000$ and $c\leq0.251$,
we have $\E(W-\varepsilon)_+\geq\E W_+-\varepsilon>2c/5$.
In particular, $c>0$. Put $r=\E[W-\varepsilon\mid W>\varepsilon]$. Note that $r>2/5$. Let us verify that
\begin{equation}\label{eq:cap-gamma-ratio}
	\Gamma_p>\frac4{25}\;\;\;\;\text{and}\;\;\;\;\frac{\Gamma_p}{r}\geq\frac12-O(\eta+\varepsilon).
\end{equation}
It suffices to consider the case that $\Gamma_p<r/2$. Put
$Q=\max\{\Gamma_p/r,2/5\}$ and take $M=Qr$ in
Lemma~\ref{v3:deletion-cap}~\textup{(i)}. Here $j=\lfloor(r+\varepsilon)/(Qr)\rfloor=2$, so
$c\geq(1-Q)^2(2Q-\varepsilon/r)
\geq2Q(1-Q)^2-\varepsilon$,
where the last inequality uses $(1-Q)^2\leq(3/5)^2<r$. Since $2/5\leq Q<1/2$, we have
$3Q-2Q^2-1/2\geq1/5$.
Together with $c\geq2Q(1-Q)^2-\varepsilon$ and
$c\leq p+\varepsilon\leq1/4+\eta+\varepsilon$, this gives
\[
\frac15\left(\frac12-Q\right)
\leq\left(\frac12-Q\right)\left(3Q-2Q^2-\frac12\right)
=2Q(1-Q)^2-\frac14
\leq\eta+2\varepsilon.
\]
Thus $1/2-Q\leq5(\eta+2\varepsilon)<1/10$.
It follows that $Q>2/5$, and so the definition of $Q$ gives
$Q=\Gamma_p/r$. Hence $\Gamma_p>2r/5>4/25$ and
$\Gamma_p/r=Q\geq1/2-5(\eta+2\varepsilon)$, proving
\eqref{eq:cap-gamma-ratio}.

Since $\E W=0$, we have $
cr=\E(W-\varepsilon)_+\leq\E W_+
=\tfrac12\E|W|\leq\tfrac12\sqrt{pq}$. 
Multiplying the second bound in~\eqref{eq:cap-gamma-ratio} by $2cr$
and using $c\leq p+\varepsilon$ and $\Gamma_p\leq1$, we obtain $\E W_+\leq cr+\varepsilon\leq2p\Gamma_p+O(\eta+\varepsilon)$. On the other hand, Lemmas~\ref{lem:general-moments}~\textup{(i)}
and~\ref{lemmamomentW}~\textup{(ii)} give
\[
\E W_+\geq\frac{pq}{2\sqrt{9/16+3\eta/2}}
\geq\left(\frac23-O(\eta)\right)pq.
\]
By comparing these bounds and using $pq\geq4/25$, we conclude that
\begin{equation}\label{eq:cap-gamma-lower}
	\frac{\Gamma_p}{q}\geq\frac13-O(\eta+\varepsilon).
\end{equation}

By~\eqref{eq:cap-gamma-lower}, the desired lower bound on $x_1$
follows once we show that $\Gamma_p=qx_1$. To prove this equality
and obtain the upper bound on $-x_n$, we show that
\begin{equation}\label{eq:cap-smallest-term}
	p(-x_n)\leq\varepsilon+
	\frac{p+\varepsilon}{1-2p-\varepsilon}\Gamma_p.
\end{equation}
The bound holds trivially if $p(-x_n)\leq\varepsilon$, and so we assume that
$p(-x_n)>\varepsilon$. Put $t=p(-x_n)-\varepsilon$ and
$Z=\sum_{i=1}^{n-1}x_i(B_i-p)$. On $\{B_n=0\}$, we have
$W=Z+p(-x_n)$, so $W>\varepsilon$ precisely when $Z>-t$. Since $Z$ is independent of $B_n$, we have $
q\prob(Z>-t)=\prob(W>\varepsilon,\,B_n=0)\leq c$. 
To bound $\prob(Z>-t)$ from below, we apply
Lemma~\ref{v3:deletion-cap}~\textup{(ii)} to $Z$.
The maximum in~\eqref{equdefgammab} over $x_1,\ldots,x_{n-1}$
is at most $\Gamma_p$, so the lemma gives
\[
\min\left\{\frac{t}{t+\Gamma_p},e^{-1}\right\}
\leq\prob(Z>-t)
\leq\frac{c}{q}
\leq\frac{p+\varepsilon}{q}.
\]
Note that 
$(p+\varepsilon)/q\leq0.251/0.749<e^{-1}$. Then the inequalities above yield $t/(t+\Gamma_p)\leq(p+\varepsilon)/q$, and hence $(1-2p-\varepsilon)t\leq(p+\varepsilon)\Gamma_p$. Substituting $t=p(-x_n)-\varepsilon$ proves~\eqref{eq:cap-smallest-term}.

By $(p+\varepsilon)/(1-2p-\varepsilon)\leq0.251/0.498<2/3$
and $\varepsilon<\Gamma_p/3$, we get from \eqref{eq:cap-smallest-term} that 
$p(-x_n)<\Gamma_p$. Thus $\Gamma_p=qx_1$, and so 
\eqref{eq:cap-gamma-lower} gives $x_1\geq1/3-O(\eta+\varepsilon)$. Finally, by  substituting $\Gamma_p=qx_1$ into~\eqref{eq:cap-smallest-term}, we obtain
\[
-x_n\leq\frac{\varepsilon}{p}
+\frac{q x_1}{1-2p-\varepsilon}
\left(1+\frac{\varepsilon}{p}\right)
=\frac{q}{1-2p}x_1+O(\varepsilon),
\]
as desired.
\end{proof}

\section{Proof of Theorem~\ref{gl:main}}\label{np:sec-structure}\label{gl:sec-completion}

We will prove that there are absolute constants $\delta\in(0,1)$
and $N$ such that for $n\geq N$ and $(4-\delta)k\leq n\leq5k$,
every normalized sequence $x_1,\ldots,x_n$ has at least $\binom{n-1}{k-1}$
nonnegative $k$-subsets, with equality precisely when $x_2+\cdots+x_{k+1}<0$,
in which case the nonnegative $k$-subsets are exactly those
containing $1$.

To deduce the theorem, take $k_0=\lceil N/(4-\delta)\rceil$.
For $k\geq k_0$ and $n\geq(4-\delta)k$, write $n=m+tk$, where
$t$ is a nonnegative integer and $(4-\delta)k\leq m<(5-\delta)k$.
Then $m\geq N$. Let $x_1\geq\cdots\geq x_m$ be a sequence with nonnegative sum. If $x_1=x_m$, every $k$-sum is nonnegative and
the lower bound is strict. Suppose $x_1\neq x_m$, and form its normalization
$y_1,\ldots,y_m$ as in the proof of Theorem~\ref{thmmain}.
Every nonnegative $k$-set for the normalized sequence is also
nonnegative for the original sequence, so the lower bound carries
over, and the two families coincide if the original sequence
attains it. Hence the conclusion holds for $(m,k)$. We then apply Lemma~\ref{v3:propagation} successively $t$ times
to obtain the conclusion at length $n$. 

Let $c$ be the constant in Theorem \ref{thm:two-positive-bernoulli}, and choose $\eta\in(0,c/2)$ sufficiently small. We then choose a sufficiently large integer $N$ such that
\begin{equation}\label{np:parameter-choice}
	\eta+N^{-1/6}\leq1/1000
\end{equation}
and
\begin{equation}\label{np:case2-parameter-choice}
N^{-1/6}\leq\eta/5.
\end{equation}

Let $\delta$ satisfy $(4-\delta)^{-1}=1/4+\eta$. Let $x_1,\ldots,x_n$ be normalized,
where $n\geq N$ and $(4-\delta)k\leq n\leq5k$. Put $p=k/n$
and $q=1-p$. By the bounds on $n$ and \eqref{np:parameter-choice},
\begin{equation}\label{equthm2case13}
1/5\leq p\leq\frac1{4-\delta}
=\frac14+\eta<\frac7{27}.
\end{equation}

If $\mathcal A=\varnothing$, every
$k$-set containing $1$ is nonnegative, and equality holds precisely
when $\mathcal B=\varnothing$, that is, when $x_2+\cdots+x_{k+1}<0$.
It remains to prove that the lower bound is strict whenever
$\mathcal A\ne\varnothing$. The proof divides into two cases according to the relative sizes of $x_1$
and $x_2$.

\subsection{Case 1: \texorpdfstring{$x_2\leq x_1/2$}{x2 <= x1/2}}\label{np:sec-case1}
Assume to the contrary that at most $\binom{n-1}{k-1}$ of
the $k$-subsets have nonnegative sum. 
Put $\varepsilon=n^{-1/6}$. By \eqref{np:parameter-choice} and \eqref{equthm2case13}, we have $p\leq7/27$ and
$\eta+\varepsilon\leq1/1000$. Let $B$ be a $p$-random subset of $[n]$, and write $B_i=\mathbf{1}_{i\in B}$ for $i\in[n]$. Then clearly $B_1,\ldots,B_n$ are independent Bernoulli variables of
parameter $p$. Write
\[
W=\sum_{i=1}^n x_i(B_i-p)\;\;\;\;\mbox{and}\;\;\;\;W_2=\sum_{i=2}^n x_i(B_i-p).
\]
Note that $\sum_ix_i=0$ implies $W=x(B)$. Our assumption on the number of nonnegative $k$-subsets
rules out the tail condition in Lemma~\ref{corocouplinggoal}, so
\begin{equation}\label{np:counterexample-probability}
	\prob(W>\varepsilon)
	<p+\frac1{\varepsilon^2\sqrt n}=p+\varepsilon.
\end{equation}

Consider the events
\begin{equation}\label{np:events}
	L=\{W_2+qx_1\leq\varepsilon\}\;\;\;\;\mbox{and}\;\;\;\;H=\{W_2-px_1>\varepsilon\}.
\end{equation}
The events $L$ and $H$ play the roles of $\mathcal A$
and $\mathcal B$, respectively, in the independent model.
Indeed, on $L$, the sum does not exceed $\varepsilon$
even after including $1$, whereas on $H$, it exceeds
$\varepsilon$ without $1$. We have $W=W_2+qx_1$ on $\{B_1=1\}$ and $W=W_2-px_1$ on $\{B_1=0\}$. It follows that
\[
\begin{aligned}
	\prob(W>\varepsilon)
	&=p\prob(W>\varepsilon\mid B_1=1)
	+q\prob(W>\varepsilon\mid B_1=0)\\
	&=p\prob(L^c)+q\prob(H)
	=p-p\prob(L)+q\prob(H).
\end{aligned}
\]
This together with~\eqref{np:counterexample-probability} yields
\begin{equation}\label{np:count-identity}
	q\prob(H)<p\prob(L)+\varepsilon.
\end{equation}

We first establish a lower bound on $\prob(L)$. Let $\rho_a=|\mathcal A|/\binom{n-1}{k-1}$ be the density of the
negative link defined in \eqref{equdeffamilyab}. Put $B'=B\setminus\{1\}$. Then $B'$ is a $p$-random subset of
$[n]\setminus\{1\}$ and is independent of $B_1$. 
We apply Lemma~\ref{lem:sampling-transfer} with
$r=1$ and $J=\{1\}$ to couple $B'$ with $K\setminus\{1\}$,
where $K$ is a uniformly random $k$-subset of $[n]$ containing $1$,
so that
\begin{equation}\label{np:link-coupling}
	\begin{aligned}
		\E[(x(K)-x_1-x(B'))^2]
		&=\E[(x(K\setminus\{1\})-x(B'))^2]\leq\frac1{\sqrt{n-1}}+\frac2{n-1}
		\leq3n^{-1/2}.
	\end{aligned}
\end{equation}
Since $x(K)<0$ precisely when $K\setminus\{1\}\in\mathcal A$,
we have $\prob(x(K)<0)=\rho_a$. Note that the identity $W_2=x(B')+px_1$ gives
$L=\{x_1+x(B')\leq\varepsilon\}$ and
$H=\{x(B')>\varepsilon\}$. Observe that $|x(K)-x_1-x(B')|>\varepsilon$ when $x(K)<0$ but $x_1+x(B')>\varepsilon$. Then we derive from \eqref{np:link-coupling} that
\begin{align}
	\prob(L)
	&\geq\prob(x(K)<0)
	-\prob(x(K)<0,\ x_1+x(B')>\varepsilon)\nonumber\\
	&\geq\rho_a-
	\prob\bigl(|x(K)-x_1-x(B')|>\varepsilon\bigr)\nonumber\\
	&\geq\rho_a-
	\frac{\E[(x(K)-x_1-x(B'))^2]}{\varepsilon^2}\nonumber\\
	&\geq\rho_a-3\varepsilon.\label{np:link-to-L}
\end{align}

\begin{claim}\label{gl:spectral}
	We have $\rho_a\geq\frac13-O(\eta+\varepsilon)$.
\end{claim}
\begin{proof}
	Put $v=k/(n-k)$ and $\varepsilon'=(n-k)^{-1/6}$.
	Then $1/4\leq v\leq7/20$ by~\eqref{equthm2case13}.
	Also, $\varepsilon'\leq2\varepsilon\leq2\eta/5\leq1/1000$
	by~\eqref{np:parameter-choice} and~\eqref{np:case2-parameter-choice}. Fix $A\in\mathcal A$, and put
	$U=[n]\setminus(A\cup\{1\})$.
	Since $x_1+x(A)<0$ and $\sum_ix_i=0$,
	we have $x(U)>0$.
	Let $K_U$ be a uniformly chosen $k$-subset of $U$.
	We first estimate the probability that $x(K_U)>0$. If the elements indexed by $U$ are all equal, then each
	is positive, so $\prob(x(K_U)>0)=1$.
	Otherwise, put $\mu=x(U)/(n-k)>0$ and
	$\sigma^2=\sum_{i\in U}(x_i-\mu)^2>0$, and write
	$y_i=(x_i-\mu)/\sigma$ for $i\in U$.
	Then the coefficients $y_i$ form a normalized sequence
	after reordering.
	We apply Lemma~\ref{lem:sampling-transfer} to couple
	$K_U$ with a $v$-random set $B_U\subseteq U$.
	Put $Y=\sum_{i\in K_U}y_i$ and
	$Z=\sum_{i\in U}y_i(\mathbf1_{\{i\in B_U\}}-v)$.
	Since $x(K_U)=k\mu+\sigma Y$, every choice with $Y>0$
	also has $x(K_U)>0$.
	Moreover, $1/5\leq v\leq2/5$ and $\sum_{i\in U}y_i^2=1$,
	so Proposition~\ref{gl:pq} applies to $Z$ with constant $6$.
	This together with Lemma~\ref{lem:sampling-transfer} yields
	\begin{equation}\label{gl:complement-positive-probability}
		\begin{aligned}
			\prob(x(K_U)>0)
			&\geq\prob(Y>0)
			>\prob(Z>\varepsilon')-\frac1{(\varepsilon')^2\sqrt{n-k}}
			>v(1-v)-7\varepsilon'.
		\end{aligned}
	\end{equation}
	
	Thus $U$ contains more than
	$(v(1-v)-7\varepsilon')\binom{n-k}{k}$ nonnegative $k$-subsets.
	Since $A\in\mathcal A$ was arbitrary, we apply
	Lemma~\ref{lem:negative-link-density} to obtain
	\begin{equation}\label{gl:scalar-spectral}
		1-v-\frac{7\varepsilon'}{v}
		<\left(1+\frac{v(1-v)}2\right)\rho_a
		+\frac{1+v}{2}\sqrt{v(1-\rho_a)(1-v\rho_a)}.
	\end{equation}
	By the AM--GM inequality,
	$\sqrt{v(1-\rho_a)(1-v\rho_a)}
	\leq v(1-\rho_a)+(1-v\rho_a)/4$.
	Substituting this into~\eqref{gl:scalar-spectral} and collecting
	terms, we obtain
	\[
	\left(1-\frac{v(1+9v)}8\right)\left(\rho_a-\frac13\right)
	>-\frac{7\varepsilon'}{v}-\frac{(3v-1)(v+13)}{24}.
	\]
	Since $1/4\leq v\leq7/20$, the coefficient of $\rho_a-1/3$
	is bounded below by a positive absolute constant.
	Also, $\varepsilon'=O(\varepsilon)$ and
	$v-1/3=4(p-1/4)/(3(1-p))\leq4\eta/(3q)$.
	It follows that $\rho_a\geq1/3-O(\eta+\varepsilon)$,
	as desired.
\end{proof}

From the claim above, \eqref{np:link-to-L}, and $p\leq1/4+\eta$, we obtain the first estimate of $\prob(L)$:
\begin{equation}\label{np:sample-density-gaps}
	\prob(L)\geq\rho_a-3\varepsilon\geq\frac13-O(\eta+\varepsilon).
\end{equation}
Applying Lemma~\ref{np:cap-consequences}
to~\eqref{np:counterexample-probability}, we obtain
\begin{equation}\label{np:cap-inputs}
	-x_n\leq\frac{q}{1-2p}x_1+O(\varepsilon)
	\;\;\;\;\mbox{and}\;\;\;\;
	x_1\geq\frac13-O(\eta+\varepsilon).
\end{equation}
Since $\varepsilon\leq\eta/5$ by
\eqref{np:case2-parameter-choice}, our choice of $\eta$
and~\eqref{np:sample-density-gaps}--\eqref{np:cap-inputs}
give $x_1\geq1/4$ and $\prob(L)\geq1/4$.

For a contradiction, we bound $\prob(H)$ from below by applying Lemma \ref{v3:deletion-cap}~\textup{(i)} twice to $W_2$ at the threshold $t:=px_1+\varepsilon$. In terms of $t$,
\begin{equation*}
\prob(H)=\prob(W_2-px_1>\varepsilon)=\prob(W_2>t).
\end{equation*}
Let $\Gamma_2$ be the quantity in~\eqref{equdefgammab} for the
coefficients $x_2,\ldots,x_n$ of $W_2$. By $x_2\leq x_1/2$
and $x_1\geq1/4$, we have from \eqref{np:cap-inputs} that
\begin{equation}\label{np:case1-cap-cap-bound}
	\frac{\Gamma_2}{x_1}
	=\max\left\{\frac{q(x_2)_+}{x_1},\frac{p(-x_n)}{x_1}\right\}
	\leq\max\left\{\frac q2,\frac{pq}{1-2p}+O(\varepsilon)\right\}
	\leq\frac q2+O(\eta+\varepsilon).
\end{equation}
For the last inequality, we used $p/(1-2p)-0.5=(2p-0.5)/(1-2p)\leq O(\eta).$

On $L$, we have $W_2\leq-qx_1+\varepsilon$, whereas
$W_2\leq px_1+\varepsilon$ on $(L\cup H)^c$. Therefore,
\[
\begin{aligned}
	0
	&=\E[W_2;L]+\E[W_2;(L\cup H)^c]+\E[W_2;H]\\
	&\leq(-qx_1+\varepsilon)\prob(L)
	+(px_1+\varepsilon)(1-\prob(L)-\prob(H))
	+\E[W_2;H].
\end{aligned}
\]
Hence
\begin{equation*}
\E[W_2-t;W_2>t]=\E[W_2-px_1-\varepsilon;H]
	\geq(\prob(L)-p)x_1-\varepsilon>0.
\end{equation*}
In particular, $\prob(H)>0$. Put $r:=\E[W_2-t\mid W_2>t]$. We divide the inequality above by $\prob(H)x_1$
and then use~\eqref{np:count-identity} to bound $\prob(H)$ from above:
\begin{equation}\label{np:case1-cap-conditional-mean}
	\frac{r}{x_1}
	\geq \frac{q\bigl(\prob(L)-p-\varepsilon/x_1\bigr)}
	{p\prob(L)+\varepsilon}
	=q\left(\frac1p-\frac1{\prob(L)}\right)+O(\varepsilon),
\end{equation}
where in the second step we used \eqref{np:sample-density-gaps}, $p\leq1/4+\eta$ and $x_1\geq1/4$.

For the first application, we
start with the bound from
\eqref{np:sample-density-gaps}. Substituting this bound into
\eqref{np:case1-cap-conditional-mean}, we obtain
	\begin{equation}\label{np:case1-cap-first-mean}
		\frac{r}{x_1}
		\geq q\left(\frac1p-3\right)-O(\eta+\varepsilon)
		\geq q-O(\eta+\varepsilon),
	\end{equation}
	where the last inequality follows from $p\leq1/4+\eta$. This together with  \eqref{np:case1-cap-cap-bound} gives 
	$\Gamma_2\leq r/2+O((\eta+\varepsilon)x_1)$.
	We therefore take $M=\max\{\Gamma_2,r/2\}$ in
	Lemma~\ref{v3:deletion-cap}~\textup{(i)}. Let us determine the parameter $j=\left\lfloor(r+t)/M\right\rfloor$. Since $t\geq x_1/5$, we have
	$2M-r=O((\eta+\varepsilon)x_1)<t$. On the other hand, from  $t/x_1=p+O(\varepsilon)$ and $p/q\leq1/3+O(\eta)$,
	it follows that $t/r\leq1/3+O(\eta+\varepsilon)$, and hence $t<r/2\leq M$.
	Hence $2M<r+t<3M$, and so the lemma applies with $j=2$. Therefore,
	\[
	\prob(H)
	\geq\left(1-\frac Mr\right)^2\frac{2M-t}{r}
	\geq\left(\frac12\right)^2\left(1-\frac13\right)
	-O(\eta+\varepsilon)
	=\frac16-O(\eta+\varepsilon).
	\]
	It follows from \eqref{np:count-identity} and $q/p\geq3-O(\eta)$ that
	\[
	\prob(L)>\frac qp\prob(H)-\frac{\varepsilon}{p}
	\geq\frac12-O(\eta+\varepsilon).
	\]

For the second application, we substitute the improved bound on $\prob(L)$ into \eqref{np:case1-cap-conditional-mean}:
\begin{equation}\label{np:case1-cap-second-mean}
	\frac{r}{x_1}
	\geq q\left(\frac1p-2\right)-O(\eta+\varepsilon)
	\geq 2q-O(\eta+\varepsilon).
\end{equation}
It follows that $t/r\leq1/6+O(\eta+\varepsilon)$.
Moreover, this stronger lower bound on $r$, together with
\eqref{np:case1-cap-cap-bound}, yields 
$\Gamma_2\leq r/4+O((\eta+\varepsilon)x_1)$.
This time we take $M=\max\{\Gamma_2,r/4\}$, so that
$M/r=1/4+O(\eta+\varepsilon)<1$.
As before, $4M-r=O((\eta+\varepsilon)x_1)<t$, and now
$t<r/4\leq M$. Thus $4M<r+t<5M$, and
Lemma~\ref{v3:deletion-cap}~\textup{(i)} with $j=4$ gives
\[
\prob(H)
\geq\left(1-\frac Mr\right)^4\frac{4M-t}{r}
\geq\left(\frac34\right)^4\left(1-\frac16\right)
-O(\eta+\varepsilon)
=\frac{135}{512}-O(\eta+\varepsilon).
\]

To conclude the proof of Case 1, note that $W\geq W_2-px_1>\varepsilon$ on $H$. Hence
\eqref{np:counterexample-probability} gives
\[
\prob(H)\leq\prob(W>\varepsilon)<p+\varepsilon
\leq\frac14+\eta+\varepsilon.
\]
Since $\varepsilon\leq\eta/5$ by
\eqref{np:case2-parameter-choice} and
$135/512-1/4=7/512>0$, these bounds contradict
our choice of $\eta$.


\subsection{Case 2: \texorpdfstring{$x_2>x_1/2$}{x2 > x1/2}}\label{np:sec-case2}
To treat this case, we note that it suffices to prove the following tail bound.

\begin{theorem}\label{thm:two-positive-bernoulli}
	There is an absolute constant $c>0$ such that the following holds
	for $1/3<\theta\leq1$, $0<\eta\leq c(3\theta-1)$ and
	$0<p\leq1/4+\eta$.
	Let $n\geq2$ and let $x_1\geq\cdots\geq x_n$ be real numbers
	with $x_2\geq\theta x_1>0$.
	Let $B_1,\ldots,B_n$ be independent Bernoulli variables with
	parameter $p$. Put $X=\sum_{i=1}^n x_iB_i$ and
	$\sigma^2=\sum_{i=1}^n x_i^2$. Then
	\[
	\prob(X>\E X+\eta p\sigma)>(1+\eta)p.
	\]
\end{theorem}

Indeed, assume that  Theorem~\ref{thm:two-positive-bernoulli} holds, and let $B$ be a $p$-random subset of $[n]$. Since the sequence is
normalized and $x_2>x_1/2$, Theorem~\ref{thm:two-positive-bernoulli}
with $\theta=1/2$ gives $\prob(x(B)>\eta p)>p+\eta p$.
By~\eqref{np:case2-parameter-choice} and $p\geq1/5$, we have
$n^{-1/6}\leq N^{-1/6}\leq\eta/5\leq\eta p$, so
$1/((\eta p)^2\sqrt n)\leq\eta p$.
Applying Lemma~\ref{corocouplinggoal} with $\varepsilon=\eta p$,
we obtain more than $\binom{n-1}{k-1}$ positive $k$-subsets. 
This settles Case~2 and completes the deduction of
Theorem~\ref{gl:main} from
Theorem~\ref{thm:two-positive-bernoulli}.

Let us note that our proof of Case 2 uses Theorem~\ref{thm:two-positive-bernoulli} only for $p\geq1/5$. We now prove
Theorem~\ref{thm:two-positive-bernoulli} in its full range. Recall that in Case~1 we first sampled all the terms except $x_1$. Here we set aside both $x_1$ and $x_2$ and consider the four
possible choices of these two terms.

\begin{proof}
	Let $c>0$ be a sufficiently small absolute constant.
	Dividing the coefficients by $\sigma$, we may assume that
	$\sum_i x_i^2=1$. Put $q=1-p$, $\varepsilon=\eta p$ and
	$W=X-\E X=\sum_{i=1}^n x_i(B_i-p)$. Suppose to the contrary that
	\begin{equation}\label{np:bernoulli-counterexample}
		\prob(W>\varepsilon)\leq p+\varepsilon.
	\end{equation}
	Since $x_2\geq\theta x_1$, a lower bound on $x_1$ will show
	that both $x_1$ and $x_2$ are bounded away from zero.
	Recall the definition of $\Gamma_p$ in~\eqref{equdefgammab}.
	\begin{claim}\label{cl:two-weights-cap}
		We have $\Gamma_p=qx_1$ and $x_1\geq1/3-O(\eta)$.
	\end{claim}
	\begin{proof}[Proof of Claim~\ref{cl:two-weights-cap}]
		For $p\geq1/5$, the claim follows from
		Lemma~\ref{np:cap-consequences} and~\eqref{np:bernoulli-counterexample}.
		Suppose that $p<1/5$. Since $pq\leq4/25<1/6$ and $\sum_i x_i^4\leq1$,
		Lemma~\ref{lemmamomentW}\,\textup{(i)} gives $\E W^2=pq$ and
		$\E W^4\leq3p^2q^2+pq(1-6pq)=pq(1-3pq)$. Hence
		Lemma~\ref{lem:general-moments}\,\textup{(i)} gives $\E W_+\geq0.5(\E W^2)^{3/2}/\sqrt{\E W^4}\geq0.5pq/\sqrt{1-3pq}\geq0.5p$, where the last inequality uses $q^2-(1-3pq)=p(1-2p)>0$.
		In particular, $\E(W-\varepsilon)_+\geq p/2-\varepsilon>0$.
		By~\eqref{np:bernoulli-counterexample},
		\[
		r:=\E[W-\varepsilon\mid W>\varepsilon]
		=\frac{\E(W-\varepsilon)_+}{\prob(W>\varepsilon)}
		\geq\frac{1/2-\eta}{1+\eta}.
		\]
		If $\Gamma_p\leq2r/3$, we apply Lemma~\ref{v3:deletion-cap}\,\textup{(i)}
		with $M=2r/3$. Since $\varepsilon/r=O(\eta p)$, we have
		$1\leq(r+\varepsilon)/M<2$. Thus $
		\prob(W>\varepsilon)\geq
		\frac13\left(\frac23-\frac{\varepsilon}{r}\right)
		=\frac29-O(\eta p)>p+\varepsilon$, 
		contrary to~\eqref{np:bernoulli-counterexample}.
		Consequently $\Gamma_p>2r/3\geq1/3-O(\eta)$.
		For each negative coefficient we have $p|x_i|\leq p<1/5$.
		It follows that $\Gamma_p=qx_1$, as desired.
	\end{proof}
	
	By Claim~\ref{cl:two-weights-cap} and $\eta\leq2c$, we have $x_1>3/10>p$ for small $c$, and so
	$\varepsilon\leq\eta x_1$. We now set aside $x_1$ and $x_2$
	and consider the remaining sum
	\[
	W_3=\sum_{i=3}^n x_i(B_i-p).
	\]
	We will show that $\E[(W_3^2-x_1^2/4)^2]$ is small,
	contradicting the formula for $\E W_3^4$ in Lemma~\ref{lemmamomentW}\,\textup{(i)}.

	To this end, we estimate $\prob(W>\varepsilon)$ via the following step function. Put $t=p(x_1+x_2)+\varepsilon$. For $w\in\mathbb R$, put
	\[
	F(w)=\prob(w+x_1B_1+x_2B_2>t)-p
	=\begin{cases}
		-p  & \text{if } w\leq t-x_1-x_2,\\
		-pq & \text{if } t-x_1-x_2<w\leq t-x_1,\\
		0   & \text{if } t-x_1<w\leq t-x_2,\\
		pq  & \text{if } t-x_2<w\leq t,\\
		q   & \text{if } w>t.
	\end{cases}
	\]
	Since $W_3$ is independent of $(B_1,B_2)$ and $\E W_3=0$, we have
	\begin{equation}\label{equcase25}
	\prob(W>\varepsilon)-p=\E F(W_3)
	=\E[F(W_3)-\lambda W_3]\;\;\;\;\mbox{for}\;\lambda>0.
	\end{equation}
	
	To bound this expectation from below, consider the two intervals
	$$I=(t-x_1-x_2,t-x_1]\;\;\;\;\mbox{and}\;\;\;\;J=(t-x_2,t]$$ 
	on which the choice of
	$B_2$ can affect whether $W>\varepsilon$. Put $\lambda=2pq/x_1$ and $\ell(w)=\lambda w$ (see Figure~\ref{fig:two-weights}).
	\begin{figure}[htbp]
		\centering
		\begin{tikzpicture}[x=1.5cm,y=.76cm,>=stealth,font=\small,
			stepcurve/.style={draw=mmsstep,line width=1.18pt,line cap=round},
			compare/.style={draw=mmsline,line width=1pt,line cap=round},
			guide/.style={draw=mmsaxis!50,line width=.4pt,dash pattern=on 2pt off 2pt},
			axis/.style={draw=mmsaxis,line width=.52pt,->}]
			\definecolor{mmsstep}{HTML}{115A73}
			\definecolor{mmsline}{HTML}{C44C23}
			\definecolor{mmsaxis}{HTML}{283746}
			\fill[mmsstep!5] (-2.4,-3.06) rectangle (-1.2,2.08);
			\fill[mmsline!5] (-.4,-3.06) rectangle (.8,2.08);
			\foreach \u in {-2.4,-1.2,-.4,.8}
			\draw[guide] (\u,-3.06) -- (\u,2.08);
			\draw[guide] (.8,2.18) -- (.8,4);
			\draw[axis] (-3.62,0) -- (4.83,0) node[right,text=mmsaxis] {$w$};
			\draw[axis] (0,-3.08) -- (0,4.91);
			\node[text=mmsaxis,below right,inner sep=2pt] at (0,0) {$0$};
			\draw[compare] (-3.02,-3.02) -- (4.64,4.64);
			\draw[stepcurve] (-3.52,{-4/3}) -- (-2.4,{-4/3});
			\draw[stepcurve] (-2.4,-1) -- (-1.2,-1);
			\draw[stepcurve] (-1.2,0) -- (-.4,0);
			\draw[stepcurve] (-.4,1) -- (.8,1);
			\draw[stepcurve] (.8,4) -- (4.72,4);
			\foreach \u/\v in {-2.4/-1,-1.2/0,-.4/1,.8/4}
			\draw[fill=white,draw=mmsstep,line width=.95pt] (\u,\v) circle (2pt);
			\foreach \u/\v in {-2.4/{-4/3},-1.2/-1,-.4/0,.8/1}
			\fill[mmsstep] (\u,\v) circle (2.25pt);
			\node[text=mmsstep,below] at (-3,{-4/3}) {$-p$};
			\node[text=mmsstep,above] at (-1.8,-1) {$-pq$};
			\node[text=mmsstep,above] at (.4,1) {$pq$};
			\node[text=mmsstep,above] at (2.37,4) {$q$};
			\foreach \u/\v/\name in {-2.4/-1.2/I,-.4/.8/J}{
				\draw[draw=mmsaxis!75,line width=.5pt] (\u,2.08) -- (\v,2.08);
				\node[fill=white,text=mmsaxis,inner sep=2pt] at ({(\u+\v)/2},2.08) {$\name$};
			}
			\foreach \u/\txt in {-2.4/{t-x_1-x_2},-1.2/{t-x_1},-.4/{t-x_2},.8/t}{
				\draw[mmsaxis!75,line width=.5pt] (\u,1.98) -- (\u,2.18);
				\node[below,text=mmsaxis] at (\u,-3.12) {$\txt$};
			}
			\draw[stepcurve] (-3.42,4.36) -- (-2.88,4.36);
			\node[right,text=mmsstep] at (-2.79,4.36) {$F(w)$};
			\draw[compare] (-3.42,3.28) -- (-2.88,3.28);
			\node[right,text=mmsline] at (-2.79,3.28) {$\ell(w)=\dfrac{2pq}{x_1}w$};
		\end{tikzpicture}
		\caption{The graphs of $F$ and $\ell$ when $x_2<x_1$ and $t<x_1/2$.}
		\label{fig:two-weights}
	\end{figure}
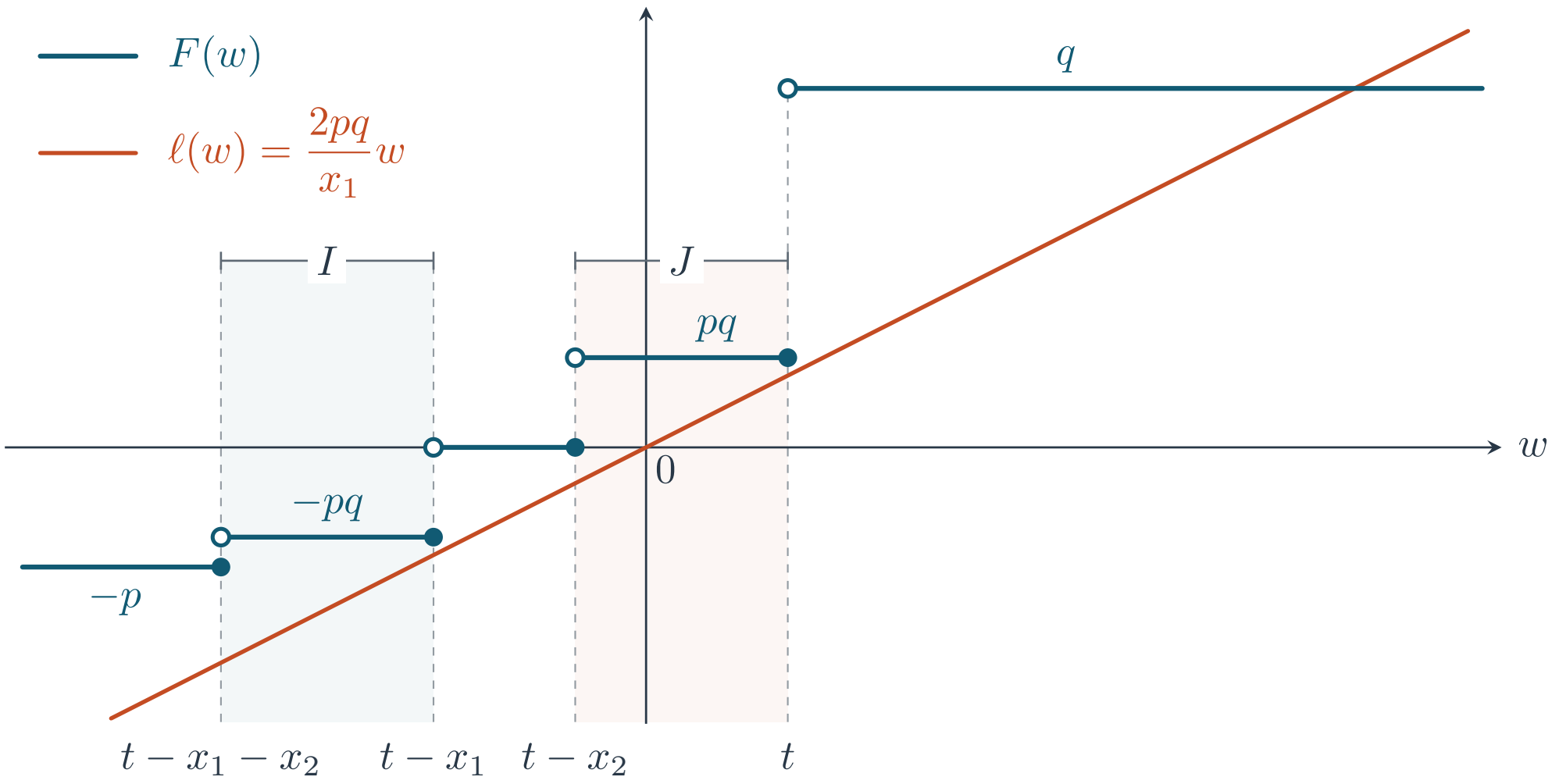
For convenience, put $D(w)=(F(w)-\ell(w))/\lambda$. It follows from \eqref{equcase25} and \eqref{np:bernoulli-counterexample} that
	\begin{equation}\label{eq:two-weights-expected-difference}
		\E D(W_3)=\E F(W_3)/\lambda-\E W_3=\frac{x_1}{2pq}\bigl(\prob(W>\varepsilon)-p\bigr)
		\leq\frac{\eta x_1}{2q}\leq\eta x_1.
	\end{equation}
On $I$ and $J$ we have $D(w)=-x_1/2-w$ and $D(w)=x_1/2-w$,
	respectively. In particular,
	\begin{equation}\label{equcase26}
	D(w)\geq x_1/2-t\geq-3\eta x_1\;\;\;\;\mbox{on}\;I\cup J.
	\end{equation}
	
	Put $T=\{W_3\notin I\cup J\}$. We estimate the contributions to $\E[(W_3^2-x_1^2/4)^2]$
	from $T$ and $T^c$ separately. First, to estimate $\E[(W_3^2-x_1^2/4)^2;T]$, let us prove
	\begin{equation}\label{eq:two-weights-two-intervals}
		\prob(T)\leq384c.
	\end{equation}
If $w\leq t-x_1-x_2$, then
	\[
	D(w)=-\frac{x_1}{2q}-w
	\geq q(x_1+x_2)-\frac{x_1}{2q}-\varepsilon
	\geq\frac{x_1}{4},
	\]
	where the last inequality follows from $x_2\geq x_1/3$ and
	$q\geq3/4-\eta$. If $t-x_1<w\leq t-x_2$, then by our assumption that $\eta\leq c(3\theta-1)$, 
	\[
	D(w)=-w\geq x_2-t=qx_2-px_1-\varepsilon
	\geq\left(\frac{3\theta-1}{4}-3\eta\right)x_1
	\geq\frac{3\theta-1}{8}x_1.
	\]
	
    It remains to bound $\E[W_3; U]$ for $U=\{W_3>t\}$. Assume without loss of generality that $\prob(U)>0$. Put $m=\E[W_3\mid U]$. By Claim~\ref{cl:two-weights-cap},
    the maximum in~\eqref{equdefgammab} over $x_3,\ldots,x_n$
    is at most $qx_1$. Applying Lemma~\ref{gl:threshold} to $W_3$ at $t$ and dividing by
    $\prob(U)$, we obtain
    \begin{equation}\label{eq:two-weights-conditional-second-moment}
    	m^2\leq\E[W_3^2\mid U]\leq
    	pq(1-x_1^2-x_2^2)+(x_1+px_2+\varepsilon)m.
    \end{equation}
    To cancel the term $-pqx_2^2$, we use
    $px_2m\leq pqx_2^2+pm^2/(4q)$.
    Together with $(x_1+\varepsilon)m\leq(x_1+\varepsilon)^2+m^2/4$,
    this gives $
    \left(1-1/(4q)\right)m^2
    \leq pq(1-x_1^2)+(x_1+\varepsilon)^2$. 
    By Claim~\ref{cl:two-weights-cap}, $x_1^{-2}\leq9+O(\eta)$.
    Since $q\geq3/4-\eta$, $pq\leq3/16+O(\eta)$ and
    $\varepsilon\leq\eta x_1$, we have
    \[
    \left(\frac23-O(\eta)\right)\frac{m^2}{x_1^2}
    \leq\frac3{16}\cdot8+1+O(\eta)=\frac52+O(\eta).
    \]
   Thus $\E[W_3\mid U]=m\leq(\sqrt{15}/2+O(\eta))x_1$. On $U$, we have $F(W_3)=q$ and
   $D(W_3)=x_1/(2p)-W_3$. Using $p\leq1/4+\eta$, we obtain
   \begin{align*}
   	\E[D(W_3);U]
   	&=\left(\frac{x_1}{2p}-\E[W_3\mid U]\right)\prob(U)\geq\left(2-\frac{\sqrt{15}}2-O(\eta)\right)x_1\prob(U)
   	\geq\frac{x_1}{48}\prob(U)
   \end{align*}
   for sufficiently small $\eta$. 

   Adding the contributions from the three disjoint events that
	make up $T$, we obtain
		\begin{align}
			\E[D(W_3);T]&\geq\frac{x_1}{4}\prob(W_3\leq t-x_1-x_2)
			+\frac{3\theta-1}{8}x_1\prob(t-x_1<W_3\leq t-x_2)
			+\frac{x_1}{48}\prob(U)\nonumber\\
			&\geq\frac{3\theta-1}{96}x_1\prob(T).\label{eq:two-weights-exceptional}
		\end{align}
	Recall that $D(W_3)\geq-3\eta x_1$ on
	$T^c=\{W_3\in I\cup J\}$. Hence, by~\eqref{eq:two-weights-expected-difference},
	\[
	\begin{aligned}
		\E[D(W_3);T]
		&=\E D(W_3)-\E[D(W_3);T^c]\leq\eta x_1+3\eta x_1\prob(T^c)
		\leq4\eta x_1.
	\end{aligned}
	\]
	It follows from \eqref{eq:two-weights-exceptional} and $\eta\leq c(3\theta-1)$ that $\prob(T)\leq384\eta/(3\theta-1)\leq384c$, proving \eqref{eq:two-weights-two-intervals}.
	
	Now we use the eighth moment of $W_3$. Since $|x_i(B_i-p)|\leq1$ and
	$e^u\leq1+u+u^2$ for $|u|\leq1$, independence gives
	\[
	\E e^{\pm W_3}
	=\prod_{i=3}^n\E e^{\pm x_i(B_i-p)}
	\leq\prod_{i=3}^n(1+pqx_i^2)
	\leq\exp\left(pq\sum_{i=3}^n x_i^2\right)\leq e^{1/4}.
	\]
	Using $u^8\leq8!e^u$ for $u\geq0$ and
	$e^{|w|}\leq e^w+e^{-w}$, we obtain
	\[
	\E[(|W_3|+x_1/2)^8]
	\leq8!\,e^{x_1/2}\bigl(\E e^{W_3}+\E e^{-W_3}\bigr)
	\leq2\cdot8!\,e^{3/4}.
	\]
	Therefore, by Cauchy--Schwarz and~\eqref{eq:two-weights-two-intervals},
	\begin{align}
	\E[(W_3^2-x_1^2/4)^2;T]&\leq\bigl(\E[(W_3^2-x_1^2/4)^4]\prob(T)\bigr)^{1/2}\nonumber\\
	&\leq\bigl(\E[(|W_3|+x_1/2)^8]\cdot384c\bigr)^{1/2}
	=O(\sqrt c).\label{equcase210}
	\end{align}

Next, we estimate $\E[(W_3^2-x_1^2/4)^2;T^c]$. By~\eqref{equcase26}, we have
	$|D(w)|=D(w)+2D(w)_-\leq D(w)+6\eta x_1$
	for $w\in I\cup J$. It follows that
	\begin{align}
	\E[|D(W_3)|;T^c]&\leq\E[D(W_3);T^c]+6\eta x_1=\E D(W_3)-\E[D(W_3);T]+6\eta x_1\leq7\eta x_1.\label{equcase28}
	\end{align}
	where in the last step we used \eqref{eq:two-weights-expected-difference} and \eqref{eq:two-weights-exceptional}. On $I$, we have $|D(w)|=|w+x_1/2|$, while on $J$ we have
	$|D(w)|=|w-x_1/2|$.
	Since $|w|\leq2x_1$ on $I\cup J$, both $|w+x_1/2|$ and
	$|w-x_1/2|$ are at most $5x_1/2$. Thus
	\[
	(w^2-x_1^2/4)^2
	=|w+x_1/2|^2|w-x_1/2|^2
	\leq(5x_1/2)^3|D(w)|
	\qquad\text{for }w\in I\cup J.
	\]
	Taking expectations and use \eqref{equcase28}, we derive
	\begin{equation*}
		\E[(W_3^2-x_1^2/4)^2;T^c]
		\leq16x_1^3\E[|D(W_3)|;T^c]
		\leq112\eta x_1^4.
	\end{equation*}
	 By combining this with \eqref{equcase210} , we conclude 
	 \begin{equation}\label{equcase29}
	\E[(W_3^2-x_1^2/4)^2]=O(\sqrt c).
	 \end{equation}
	
	On the other hand, by Lemma~\ref{lemmamomentW}\,\textup{(i)},
	\begin{equation*}
	\E W_3^4=3(\E W_3^2)^2+pq(1-6pq)\sum_{i=3}^n x_i^4.
	\end{equation*}
	If $1-6pq\geq0$, then $\E W_3^4\geq3(\E W_3^2)^2$.
	If $1-6pq<0$, we use
	$\sum_{i=3}^n x_i^4\leq(\sum_{i=3}^n x_i^2)^2
	=(\E W_3^2/(pq))^2$ to obtain
	\[
	\E W_3^4\geq\left(3+\frac{1-6pq}{pq}\right)(\E W_3^2)^2
	=\bigl((pq)^{-1}-3\bigr)(\E W_3^2)^2.
	\]
	As $pq\leq1/5$, both cases give $\E W_3^4\geq2(\E W_3^2)^2$.
	Therefore
	\[
	\begin{aligned}
		\E[(W_3^2-x_1^2/4)^2]
		&=\E W_3^4-\frac{x_1^2}{2}\E W_3^2+\frac{x_1^4}{16}\geq2\left(\E W_3^2-\frac{x_1^2}{8}\right)^2+\frac{x_1^4}{32}.
	\end{aligned}
	\]
	This contradicts \eqref{equcase29}, because Claim \ref{cl:two-weights-cap} and $\eta\leq2c$ give $x_1>3/10$ for sufficiently small $c$.
	\end{proof}

Let us note that the condition $\theta>1/3$ in Theorem~\ref{thm:two-positive-bernoulli}
is necessary, and the dependence of $\eta$ on $\theta$ is best possible
up to an absolute constant factor.
Indeed, for $0<\theta\leq1$, take $p=\theta/(1+\theta)$, $n=2$,
$x_1=1-p$ and $x_2=p$. Then $x_2=\theta x_1$ and $\E X=p$.
Since $X>\E X$ implies $B_1=1$, we have $\prob(X>\E X)\leq p$. Therefore, the asserted bound does not hold whenever $0<p\leq1/4+\eta$. Moreover,  any admissible $\eta$ must satisfy
\[
0<\eta<\frac{\theta}{1+\theta}-\frac14
=\frac{3\theta-1}{4(1+\theta)}.
\]
For $\theta>1/3$, this gives an
upper bound of the same order as the choice $\eta=c(3\theta-1)$
in the theorem.

\section{The Hilton--Milner type result}\label{sec:hm100}

In this section, we prove Theorem \ref{thm:hm100}, our Hilton--Milner type result. Several steps in the proof below are similar to those in
Section~\ref{v3:sec-sixk} and will be presented briefly. To prove the theorem, we use the fundamental Hilton--Milner theorem. 

\begin{theorem}[\cite{HM}]
	\label{thm:hm-intersecting}
	Let $n$ and $k$ be integers with $k\geq4$ and $n>2k$.
	If $\mathcal F\subseteq\binom{[n]}k$ is intersecting and
	$\bigcap_{F\in\mathcal F}F=\varnothing$, then
	\[
	|\mathcal F|
	\leq\binom{n-1}{k-1}-\binom{n-k-1}{k-1}+1.
	\]
	Equality holds if and only if there are $i\in[n]$
	and a $k$-set $K\subseteq[n]\setminus\{i\}$ such that
	\[
	\mathcal F=
	\left\{F\in\binom{[n]}k:i\in F,\ F\cap K\ne\varnothing\right\}
	\cup\{K\}.
	\]
\end{theorem}

Recall from~\eqref{equdeffamilyab} that $\mathcal A$ is the negative
link and $\mathcal B$ consists of the nonnegative $k$-sets
in $[2,n]$. We first establish two lemmas 
using the tools from Sections~\ref{v3:sec-tools}
and~\ref{v3:sec-sixk}.

\begin{lemma}\label{lem:hm-large-range}
	Let $n>k\geq4$, and let
	$x_1\geq\cdots\geq x_n$ have nonnegative sum.
	Put $p=k/n$, and let $c$ be the proportion of nonnegative
	$k$-sets. Then the following hold.
	\begin{itemize}
		\item[\textup{(i)}] If $n\geq98k$ and $c\leq2p$, then
		$|\mathcal A|\leq10p\binom{n-1}{k-1}$.
		\item[\textup{(ii)}] If $n\geq99k$, then
		$|\{B\in\mathcal B:B\cap A=\varnothing\}|
		\geq\binom{n-k-1}{k-1}$ for every $A\in\mathcal A$.
	\end{itemize}
\end{lemma}
\begin{proof}
	We may assume that the sequence is normalized.
	Put $q=1-p$, $v=p/q$, $\rho_a=|\mathcal A|/\binom{n-1}{k-1}$
	and $\rho_b=|\mathcal B|/\binom{n-1}{k}$.
	Choose $T$ uniformly from $\binom{[n]}k$ and put $W=x(T)$.
	Write $z=\E W_+^2/\E W^2$ and
	$\kappa=\E W^4/(\E W^2)^2$.
	For $n\geq97k$, from Lemma~\ref{lemmafourth}\,\textup{(ii)} and
	$\sum_i x_i^4\leq(n-1)/n$, we obtain
	\[
	p\kappa\leq\frac{n-1}{n-3}
	\left(\frac{n-1}{nq}-3p\right)
	<\frac{n-1}{n-3}(1-p)<1.
	\]
	
	For \textup{(i)}, suppose that $n\geq98k$ and $c\leq2p$,
	and assume to the contrary that $\rho_a>10p$. 
	Choose $G$ uniformly from $\binom{[2,n]}k$, and put
	$Y=x(G)$ and $p'=k/(n-1)$.
	By Lemma~\ref{lemmafactsY}\,\textup{(i)},
	$\E Y^2\leq p'<2p$. Also, $q\rho_b\leq c\leq2p$.
	It follows from Lemma~\ref{sol:depth-deletion}
	and Cauchy--Schwarz that
	\[
	8px_1<(\rho_a-p')x_1
	\leq\E Y_+
	\leq\sqrt{\rho_b\E Y^2}
	<2p/\sqrt q.
	\]
	Thus $x_1^2<1/(16q)<1/11$.
	Then we get $z^{-1}-3+3z\leq c\kappa<2$ from
	Lemma~\ref{lem:general-moments}\,\textup{(ii)},
	which implies $z>9/40$.
	On the other hand, $x_1^2<1/11$, $x_n^2\leq1$ and $v\leq1/97$
	give $\max\{x_1^2/v,vx_n^2\}\leq q/(11p)$.
	Applying Corollary~\ref{v4:zero-exchange} with $b=q/(11p)$,
	we obtain
	\[
	z\leq2p+(nq+11p)\sqrt{\frac{2z}{11n(n-1)q}}
	\leq2p+\sqrt{\frac{2z}{11q}}.
	\]
	By AM--GM, $\sqrt{2z/(11q)}\leq z/2+1/(11q)$.
	Using $p\leq1/98$, we obtain
	$z\leq4p+2/(11q)<9/40$, contrary to $z>9/40$.
	Hence $\rho_a\leq10p$.
	
	For \textup{(ii)}, it suffices to prove that $A(n,k)\geq\binom{n-1}{k-1}$ for $n\geq98k$. Indeed, fix $A\in\mathcal A$.
	The $n-k\geq98k$ terms outside $\{1\}\cup A$ have positive sum. The claimed bound would give at least
	$\binom{n-k-1}{k-1}$ nonnegative $k$-sets among these terms,
	all of which belong to $\mathcal B$ and are disjoint from $A$. Therefore, we use the notation in (i) and prove that the normalized sequence $x_1,\ldots,x_n$ has at least $\binom{n-1}{k-1}$ nonnegative $k$-subsets. The conclusion is immediate if
	$\mathcal A=\varnothing$. So we assume that $\mathcal A\ne\varnothing$, and suppose to the contrary that $c\leq p$. From \textup{(i)}, we have $\rho_a\leq10p$.
	Fix $A\in\mathcal A$.
	The $n-k$ terms outside $\{1\}\cup A$ have positive sum.
	If these terms are equal, all their $k$-sets are positive. 
	Otherwise, normalize these terms and let $V$ be a uniformly
	random $k$-sum of the resulting sequence.
	Since $n-k\geq97k$, the fourth moment estimate above gives
	$v\E V^4<(\E V^2)^2$.
	By Cauchy--Schwarz and
	Lemma~\ref{lem:general-moments}\,\textup{(i)},
	\[
	\prob(V>0)
	\geq\frac{(\E V_+)^2}{\E V^2}
	\geq\frac{(\E V^2)^2}{4\E V^4}
	>\frac v4.
	\]
	Thus there are more than
	$\frac v4\binom{n-k}k$ sets in $\mathcal B$ disjoint from $A$.
	Applying Lemma~\ref{lem:negative-link-density} with $L=v/4$,
	we obtain
	\[
	\frac14
	<\left(1+\frac{v(1-v)}2\right)\rho_a
	+\frac{(1+v)\sqrt v}{2}
	\sqrt{(1-\rho_a)(1-v\rho_a)}
	\leq\frac{\rho_a+\sqrt v/2}{q}
	<\frac3{14},
	\]
	where we used $\rho_a\leq10p<1/8$,
	$\sqrt v<1/8$ and $q>7/8$.
	This contradiction proves \textup{(ii)}.
\end{proof}
\begin{lemma}\label{lem:hm-preliminary}
	Let $k\geq4$ and $n\geq99k$, and put $p=k/n$.
	Suppose that $x_1\geq\cdots\geq x_n$ have nonnegative sum
	and that $\mathcal A\ne\varnothing$.
	Let $c$ be the proportion of nonnegative $k$-sets. Then:
	\begin{itemize}
		\item[\textup{(i)}] If $c\leq2p$, then
		$|\mathcal A|<12p|\mathcal B|$.
		\item[\textup{(ii)}] The sequence has at least
		$\binom{n-1}{k-1}+(1-12p)\binom{n-k-1}{k-1}$
		nonnegative $k$-sets.
	\end{itemize}
\end{lemma}
\begin{proof}
	We first deduce \textup{(ii)} from \textup{(i)}.
	We may assume that $c\leq2p$, since otherwise the bound
	is immediate. By Lemma~\ref{lem:hm-large-range}\,\textup{(ii)},
	$|\mathcal B|\geq\binom{n-k-1}{k-1}$.
	Then \textup{(i)} yields
	$(|\mathcal B|-|\mathcal A|)>(1-12p)|\mathcal B|
	\geq(1-12p)\binom{n-k-1}{k-1}$.
	Hence \textup{(ii)} follows from the fact that the number of
	nonnegative $k$-sets is
	$\binom{n-1}{k-1}+(|\mathcal B|-|\mathcal A|)$.
	It remains to prove \textup{(i)}.
	Put $q=1-p$, $v=p/q$ and
	$\rho_a=|\mathcal A|/\binom{n-1}{k-1}$.
	By Lemma~\ref{lem:hm-large-range}\,\textup{(i)} and \textup{(ii)},
	we have $\rho_a\leq10p$ and
	$D(\mathcal A,\mathcal B)\geq
	|\mathcal A|\binom{n-k-1}{k-1}$.
	By the inequality~\eqref{eq:negative-link-disjoint-upper}
	in the proof of Lemma~\ref{lem:negative-link-density},
	with $r=|\mathcal B|/|\mathcal A|$,
	\[
	1\leq\frac{D(\mathcal A,\mathcal B)}
	{|\mathcal A|\binom{n-k-1}{k-1}}
	\leq\left(1+\frac{v-v^2}{2}\right)\rho_a r
	+\frac{1+v}{2}\sqrt{vr}
	\leq\frac{r(\rho_a+p)}q+\frac1{16q^2}
	\leq\frac{11pr}q+\frac1{16q^2}.
	\]
	Here we used $1+(v-v^2)/2\leq q^{-1}$,
	the AM--GM inequality $\sqrt{vr}/2\leq pr+1/(16q)$,
	and $\rho_a\leq10p$.
	It follows that $r\geq(q-1/(16q))/(11p)>1/(12p)$,
	since $q\geq98/99$.
\end{proof}

\noindent{\bf Proof of Theorem~\ref{thm:hm100}.}\;
There are $\binom{n-1}{k-1}-|\mathcal A|+|\mathcal B|$
nonnegative $k$-sets. We may therefore assume that
\begin{equation}\label{hm:assume}
	|\mathcal B|-|\mathcal A|\leq\binom{n-k-1}{k-1}-1.
\end{equation}
It remains to prove that \eqref{hm:assume} must be an equality and determine the nonnegative
$k$-sets in this case. Since $1$ belongs to a negative
$k$-set, $\mathcal A\ne\varnothing$.
The proportion of nonnegative $k$-sets is less than $2p$,
where $p=k/n$. By Lemma~\ref{lem:hm-preliminary}\,\textup{(i)},
we have $|\mathcal A|<12p|\mathcal B|$, and hence
\begin{equation}\label{hm:upper-b}
	|\mathcal B|
	<\frac{1}{1-12p}\binom{n-k-1}{k-1}
	<\frac87\binom{n-k-1}{k-1}.
\end{equation}

For $i=1,2$, put
\[
\mathcal A_i=\left\{S\in\binom{[3,n]}{k-1}:
x_i+x(S)<0\right\}.
\]
Thus $\mathcal A_1=\{A\in\mathcal A:2\notin A\}$ and
$\mathcal A_1\subseteq\mathcal A_2$, since $x_1\geq x_2$.
Put $L=[n-k+2,n]$. As $L$ has minimum sum among the
$(k-1)$-sets in $[2,n]$ and $\mathcal A\ne\varnothing$, it lies in both $\mathcal{A}_1$ and $\mathcal{A}_2$.
We distinguish two cases according to whether there are disjoint members between 
$\mathcal A_1$ and $\mathcal A_2$.

\medskip
\noindent{\bf Case 1.}\;
$\mathcal A_1$ and $\mathcal A_2$ are cross-intersecting.

We consider the family
\[
\mathcal K=\{\{1\}\cup S:S\in\mathcal A_1\}
\cup\{\{2\}\cup S:S\in\mathcal A_2\}
\cup\left\{K\in\binom{[n]}k:\{1,2\}\subseteq K\right\}.
\]
Clearly $\mathcal K$ is intersecting. It has no common point,
since it contains all $k$-sets containing both $1$ and $2$,
as well as $\{1\}\cup L$ and $\{2\}\cup L$.
By Theorem~\ref{thm:hm-intersecting},
\begin{equation}\label{hm:intersecting-count}
	|\mathcal K|=|\mathcal A_1|+|\mathcal A_2|
	+\binom{n-2}{k-2}
	\leq\binom{n-1}{k-1}-\binom{n-k-1}{k-1}+1.
\end{equation}

Put $\mathcal B_0=\{B\in\mathcal B:2\notin B\}$. We observe that $|\mathcal B_0|\geq|\mathcal A\setminus\mathcal A_1|$. To see this, assume  $\mathcal A\setminus\mathcal A_1\ne\varnothing$, and choose $A\in\mathcal A\setminus\mathcal A_1$.
Since $2\in A$, every $B\in\mathcal{B}$ that is disjoint from $A$ belongs to $\mathcal{B}_0$, and hence $|\mathcal B_0|\geq\binom{n-k-1}{k-1}>|\mathcal A|$ by Lemma~\ref{lem:hm-large-range}\,\textup{(ii)}
and~\eqref{hm:upper-b}. Thus $|\mathcal B_0|\geq|\mathcal A\setminus\mathcal A_1|$. 
Consequently, by~\eqref{hm:intersecting-count},
\begin{align*}
	|\mathcal B|-|\mathcal A|&=\left(\binom{n-2}{k-1}-|\mathcal A_2|+|\mathcal B_0|\right)-\left(|\mathcal A_1|+|\mathcal A\setminus\mathcal{A}_1|\right)\\
	&=\left(\binom{n-1}{k-1}-|\mathcal K|\right)
	+(|\mathcal B_0|-|\mathcal A\setminus\mathcal A_1|)\geq\binom{n-k-1}{k-1}-1.
\end{align*}
In view of~\eqref{hm:assume}, equality holds throughout. In particular, $\mathcal A=\mathcal A_1$,
$\mathcal B_0=\varnothing$, and equality holds
in~\eqref{hm:intersecting-count}. By the equality statement in Theorem~\ref{thm:hm-intersecting},
some point belongs to all but one member of $\mathcal K$.
For each $i\geq3$, there are $\binom{n-3}{k-2}>1$ sets in
$\mathcal K$ that contain both $1$ and $2$ but do not contain
$i$. Hence the point is $1$ or $2$.
Since $\mathcal A_1\subseteq\mathcal A_2$, the point $2$
belongs to at least as many members of $\mathcal K$ as $1$.
Thus $2$ belongs to all but one member of $\mathcal K$.
Since $L\in\mathcal A_1$, the unique member not containing
$2$ is $\{1\}\cup L$. Therefore, $\mathcal A=\mathcal A_1=\{L\}$ and
\[
\mathcal A_2=
\left\{S\in\binom{[3,n]}{k-1}:S\cap L\ne\varnothing\right\}.
\]
Further, we get from $\mathcal B_0=\varnothing$ and the definition of
$\mathcal A_2$ that
\[
\mathcal B=
\left\{\{2\}\cup S:S\in\binom{[3,n-k+1]}{k-1}\right\}.
\]
This gives the stated family.

\medskip
\noindent{\bf Case 2.}\;
There are disjoint sets $F_1\in\mathcal A_1$ and
$F_2\in\mathcal A_2$.

We consider the sequence indexed by
$R=[n]\setminus(\{1\}\cup F_1)$.
These $n-k$ terms have positive sum, and their largest term is
$x_2$. Denote by 
$$\mathcal{A}'=\left\{A\in\binom{R\setminus\{2\}}{k-1}:x_2+x(A)<0\right\}$$
the negative link of this sequence. Note that $\mathcal{A}'\neq\emptyset$ as $\{2\}\cup F_2\subseteq R$ is negative. Then by  Lemma~\ref{lem:hm-preliminary}\,\textup{(ii)}, with $v=k/(n-k)$, at least 
$\binom{n-k-1}{k-1}+(1-12v)\binom{n-2k-1}{k-1}$ of the $k$-subsets of $R$ are nonnegative. 
All these sets belong to $\mathcal B$, so
\eqref{hm:assume} gives
\begin{equation}
|\mathcal A|
	\geq|\mathcal B|-\binom{n-k-1}{k-1}+1\geq(1-12v)\binom{n-2k-1}{k-1}+1
	>\frac78\binom{n-2k-1}{k-1}.\label{hm:boundA1}
\end{equation}
By~\eqref{hm:upper-b},
$|\mathcal B|<\frac87v\binom{n-k}k$.
Thus the proportion of nonnegative $k$-sets in $R$ is less
than $2v$. Applying
Lemma~\ref{lem:hm-large-range}\,\textup{(i)} to the same
sequence, we obtain
\begin{equation}\label{hm:boundA'}
|\mathcal A'|\leq10v\binom{n-k-1}{k-1}
<\frac18\binom{n-k-1}{k-1}. 
\end{equation}

We now show that
\begin{equation}\label{equclaimhm}
	|A\cap F_1|\geq(k-1)/2
	\;\;\;\;\mbox{for all}\;A\in\mathcal A.
\end{equation}
Suppose that~\eqref{equclaimhm} fails for some
$A\in\mathcal A$. Then $|A\setminus F_1|\geq k/2$. By Lemma~\ref{lem:hm-large-range}\,\textup{(ii)}, at least
$\binom{n-k-1}{k-1}$ members of $\mathcal B$ are disjoint from $A$. We shall count members of $\mathcal{B}$ that intersect $A$. If $2\in A$, every $k$-set in $R$ containing $2$
intersects $A$. Otherwise, we choose
$D\subseteq R\setminus(A\cup\{2\})$ with
$|D|=|A\setminus F_1|$.
Since $|(A\cup D)\cap R|=2|A\setminus F_1|\geq k$,
at most $\binom{n-2k-1}{k-1}$ members of
$\binom{R\setminus\{2\}}{k-1}$ are disjoint from $A\cup D$.
By symmetry, at least half of the remaining sets intersect $A$.
Thus, in either case, at least
$\frac12\left(\binom{n-k-1}{k-1}
-\binom{n-2k-1}{k-1}\right)$
$k$-sets in $R$ contain $2$ and intersect $A$. At most $|\mathcal A'|$ of these sets are negative, so the remaining sets belong to $\mathcal{B}$. 
Adding these sets to the members of $\mathcal B$ disjoint from $A$
and using \eqref{hm:boundA1}, \eqref{hm:boundA'} and \eqref{hm:upper-b},
we obtain
\begin{align*}
	|\mathcal B|
	&\geq\binom{n-k-1}{k-1}
	+\frac12\left(\binom{n-k-1}{k-1}
	-\binom{n-2k-1}{k-1}\right)-|\mathcal A'|\\
	&>\left(\frac32-\frac18\right)
	\binom{n-k-1}{k-1}-\frac{4}{7}|\mathcal A|>\left(\frac{11}{8}\cdot\frac78-\frac{4}{7}\cdot\frac18\right)
	|\mathcal B|>|\mathcal B|,
\end{align*}
a contradiction. Thus \eqref{equclaimhm} is true.

Put $t=\lceil(k-1)/2\rceil$.
Every member of $\mathcal A$ contains some $t$-subset of $F_1$, so
\begin{align*}
	|\mathcal A|
	&\leq\binom{k-1}t\binom{n-1-t}{k-1-t}\leq2^{k-1}\left(\frac{k-1}{n-1}\right)^t
	\binom{n-1}{k-1}
	\leq5^{1-k}\binom{n-1}{k-1}.
\end{align*}
However, \eqref{hm:boundA1} gives $|\mathcal A|>\frac78\binom{n-2k-1}{k-1}
>\frac78\cdot2^{1-k}\binom{n-1}{k-1}$, a contradiction.\qed\vspace{1em}

To realize the optimal family in Theorem~\ref{thm:hm100}, we take
the zero-sum sequence
\[
\bigl((k-1)n-1,\ n-k,\ \underbrace{-1,\ldots,-1}_{n-k-1},
\ \underbrace{-n,\ldots,-n}_{k-1}\bigr).
\]

\section{Nonnegative $k$-sums, fractional matchings, and cone independence}
\label{sec:applications}

Recall that for a sequence $x_1,\ldots,x_n$ and a set $E\subseteq[n]$,
we write $x(E)=\sum_{i\in E}x_i$.
For $\mathcal F\subseteq2^{[n]}\setminus\{\emptyset\}$, a
\emph{fractional vertex cover} of $\mathcal F$ is a sequence
$x_1,\ldots,x_n$ of nonnegative numbers such that $x(E)\geq1$
for every $E\in\mathcal F$. By linear programming duality,
\[
\nu^*(\mathcal F)=\tau^*(\mathcal F)
:=\min\left\{\sum_{i=1}^n x_i:
x_i\geq0\ \text{for all }i\in[n],\
x(E)\geq1\ \text{for all }E\in\mathcal F\right\}.
\]

For $n>k\geq1$, let $f_0(k,n)$ denote the edge threshold for
a perfect fractional matching, as defined in~\cite{AFHRRS}.
By double counting, every fractional matching in a $k$-uniform
hypergraph on $n$ vertices has size at most $n/k$, with equality
precisely when it is perfect. Hence
\[
f_0(k,n)-1
=\max\left\{|\mathcal F|:\mathcal F\subseteq\binom{[n]}k,\
\nu^*(\mathcal F)<n/k\right\}.
\]
Ruci\'nski (see~\cite{AHS}) observed that
\begin{equation}\label{eq:applications-mms-matching}
	f_0(k,n)-1=\binom nk-A(n,k).
\end{equation}

Let us recall the correspondence behind this identity.
If $\mathcal F\subseteq\binom{[n]}k$ has no perfect fractional
matching, then $\tau^*(\mathcal F)=\nu^*(\mathcal F)<n/k$,
and hence $\mathcal F$ has a fractional vertex cover
$x_1,\ldots,x_n$ of total weight $T<n/k$.
Put $y_i=T/n-x_i$ for each $i\in[n]$.
Then $\sum_{i=1}^n y_i=0$, and for every $F\in\mathcal F$,
\begin{equation}\label{eq:applications-negative-weights}
	\sum_{i\in F}y_i
	=kT/n-\sum_{i\in F}x_i
	\leq kT/n-1<0.
\end{equation}
Thus every nonnegative $k$-set of this sequence lies outside
$\mathcal F$, so $|\mathcal F|\leq\binom nk-A(n,k)$.
Conversely, choose a sequence $x_1,\ldots,x_n$ with nonnegative
sum and exactly $A(n,k)$ nonnegative $k$-sums, and let
$\mathcal N$ be its family of negative $k$-sets.
If $w$ were a perfect fractional matching in $\mathcal N$, then
\[
0\leq\sum_{i=1}^n x_i
=\sum_{i=1}^n x_i
\left(\sum_{i\in F\in\mathcal N}w(F)\right)
=\sum_{F\in\mathcal N}w(F)\sum_{i\in F}x_i<0.
\]
The last inequality holds because $\sum_{i\in F}x_i<0$ for
every $F\in\mathcal N$ and
$\sum_{F\in\mathcal N}w(F)=n/k>0$.
This contradiction shows that $\mathcal N$ has no perfect
fractional matching. Since
$|\mathcal N|=\binom nk-A(n,k)$, this proves
\eqref{eq:applications-mms-matching}.
For $k\geq2$, we also have
$c_n(k,n)=f_0(k,n)-1=\binom nk-A(n,k)$.\vspace{1em}

\noindent{\bf Proof of Theorem~\ref{thmfractional}.}\;
Using the construction in~\eqref{eq:applications-negative-weights},
choose a sequence $y_1,\ldots,y_n$ with zero sum such that
$\sum_{i\in F}y_i<0$ for every $F\in\mathcal F$.

\textup{(i)} By Theorem \ref{thmmain}, we have 
$A(n,k)=\binom{n-1}{k-1}$, and hence
\[
|\mathcal F|\leq\binom nk-A(n,k)=\binom{n-1}k.
\]
If equality holds, then
\[
\binom{[n]}k\setminus\mathcal F
=\left\{F\in\binom{[n]}k:
\sum_{i\in F}y_i\geq0\right\}.
\]
Relabel the vertices so that $y_1\geq\cdots\geq y_n$.
The equality case of the theorem gives
$y_2+\cdots+y_{k+1}<0$, so every nonnegative $k$-set
contains $1$. Since there are exactly $\binom{n-1}{k-1}$
nonnegative $k$-sets, they are precisely all the $k$-sets
containing $1$. Thus $\mathcal F=\binom{[2,n]}k$.

\textup{(ii)} Let $\mathcal G=\{[n]\setminus F:F\in\mathcal F\}$.
Since $\sum_{i=1}^n y_i=0$, for every $F\in\mathcal F$ we have $
\sum_{i\in[n]\setminus F}(-y_i)
=\sum_{i\in F}y_i<0$. 
Thus every member of $\mathcal G$ is a negative $(n-k)$-set
of the sequence $-y_1,\ldots,-y_n$. By the correspondence behind  \eqref{eq:applications-mms-matching}, we know that $\mathcal G$ has no perfect
fractional matching.
Since $n$ and $n-k$ satisfy the hypotheses of \textup{(i)},
we obtain
\[
|\mathcal F|=|\mathcal G|
\leq\binom{n-1}{n-k}=\binom{n-1}{k-1}.
\]
If equality holds, then
$\mathcal G=\binom{[n]\setminus\{v\}}{n-k}$ for some $v\in[n]$,
and hence $\mathcal F=\{F\in\binom{[n]}k:v\in F\}$.

\textup{(iii)} Since $\mathcal F$ has no isolated vertices,
every element of $[n]$ belongs to some negative $k$-set of the
sequence $y_1,\ldots,y_n$. After relabelling so that
$y_1\geq\cdots\geq y_n$, we may apply Theorem~\ref{thm:hm100}.
Every nonnegative $k$-set lies outside $\mathcal F$, and hence
\[
\begin{aligned}
	|\mathcal F|
	&\leq\binom nk-
	\left(\binom{n-1}{k-1}+\binom{n-k-1}{k-1}-1\right)=\binom{n-1}k-\binom{n-k-1}{k-1}+1.
\end{aligned}
\]
If equality holds, then $\mathcal F$ consists of all the
negative $k$-sets of this sequence, and equality holds in
Theorem~\ref{thm:hm100}. Its description of the nonnegative
$k$-sets gives the stated family, with $i=1$, $j=2$ and
$C=[n-k+2,n]$ in this labelling.
\hfill $\square$\vspace{1em}

\noindent{\bf Proof of Theorem~\ref{cor:applications-storage}.}\;
Choose an allocation $x_1,\ldots,x_n$ for which
$|\mathcal R_x|=F^T(k,n)$. Since $x(S)\geq1$ for every
$S\in\mathcal R_x$, the weights $x_1,\ldots,x_n$ form a fractional
vertex cover of $\mathcal R_x$. Hence
$\nu^*(\mathcal R_x)=\tau^*(\mathcal R_x)\leq T<n/k$, so
$\mathcal R_x$ has no perfect fractional matching.

\textup{(i)} Suppose that $n\geq4k$.
By Theorem~\ref{thmfractional} \textup{(i)},
$F^T(k,n)=|\mathcal R_x|\leq\binom{n-1}k$,
and equality holds if and only if
$\mathcal R_x=\binom{[n]\setminus\{v\}}k$ for some $v\in[n]$.
In this case, each node other than $v$ belongs to
$\binom{n-2}{k-1}$ members of $\mathcal R_x$, and hence
\[
\binom{n-2}{k-1}(T-x_v)
=\sum_{S\in\mathcal R_x}x(S)
\geq\binom{n-1}k.
\]
Thus $T\geq T-x_v\geq(n-1)/k$, so the upper bound is strict
when $T<(n-1)/k$. If $T\geq(n-1)/k$, the allocation
$x_1=0$ and $x_2=\cdots=x_n=T/(n-1)$ attains the upper bound.
Therefore $F^T(k,n)=\binom{n-1}k$ in this range, and the
equality case of Theorem~\ref{thmfractional} \textup{(i)} gives
the stated recovery families.

\textup{(ii)} Suppose that $n\geq4(n-k)$. By 
Theorem~\ref{thmfractional} \textup{(ii)}, we get 
$F^T(k,n)=|\mathcal R_x|\leq\binom{n-1}{k-1}$.
Since $T\geq1$, we can store one unit at a node $v$ and distribute
the remaining $T-1$ units among the other nodes. The file can then
be recovered from every $k$-set containing $v$, so
$F^T(k,n)=\binom{n-1}{k-1}$.
The equality case of Theorem~\ref{thmfractional} \textup{(ii)}
shows that every optimal allocation $x$ satisfies
$\mathcal R_x=\{S\in\binom{[n]}k:v\in S\}$ for some $v\in[n]$.
\hfill $\square$

\vspace{1em}
\noindent{\bf Proof of Theorem~\ref{cor:applications-cone}.}\;
Let $n>k\geq2$ be integers, and suppose that $n\geq4k$ or
$n\geq4(n-k)$. Recall that, for $1\leq j\leq k$, $
n_j=\lceil nj/k\rceil-1$ and $\mathcal H_j=
\left\{E\in\binom{[n]}k:|E\cap[n_j]|\geq j\right\}$. 
Assigning weight $1/j$ to each vertex of $[n_j]$ and weight
$0$ to every other vertex gives a fractional vertex cover
of $\mathcal H_j$. Hence $
\nu^*(\mathcal H_j)\leq n_j/j<n/k$, 
so $\mathcal H_j$ has no perfect fractional matching.
Since $c_n(k,n)=f_0(k,n)-1$, it follows that
\[
\max_{1\leq j\leq k}|\mathcal H_j|\leq c_n(k,n).
\]

If $n\geq4k$, then $\mathcal H_k=\binom{[n-1]}k$.
By Theorem~\ref{thmfractional} \textup{(i)},
\[
c_n(k,n)\leq\binom{n-1}k
=|\mathcal H_k|
\leq\max_{1\leq j\leq k}|\mathcal H_j|
\leq c_n(k,n).
\]
If $n\geq4(n-k)$, then $1<n/k\leq4/3<2$, so $n_1=1$
and $\mathcal H_1=\{F\in\binom{[n]}k:1\in F\}$.
By Theorem~\ref{thmfractional} \textup{(ii)},
\[
c_n(k,n)\leq\binom{n-1}{k-1}
=|\mathcal H_1|
\leq\max_{1\leq j\leq k}|\mathcal H_j|
\leq c_n(k,n).
\]
This completes the proof.
\hfill $\square$

\section{Concluding remarks}

As we have seen, our proofs of Theorems \ref{thmmain} and \ref{gl:main} rely crucially on the lower bound on the density $\rho_a$ of the negative link given by the algebraic method (Proposition~\ref{lemmakey}). The algebraic method seems indispensable for obtaining a sufficiently strong upper bound on the number of disjoint pairs. It is also essential that the proposition allows us to take
$\lambda>0$. Let us illustrate this using the proof of
Theorem~\ref{gl:main}. If we use the disjointness matrix alone, namely pick $\lambda=0$ in that proposition, the same argument as in the proof of Lemma \ref{lem:negative-link-density} gives
only $\rho_a\geq(1-1/\sqrt2)/2-o(1)$ as $k\to\infty$ and $p=k/n\to1/4$. However, to start the cap-move argument in Section \ref{np:sec-case1}, we need $\prob(L)>p+\varepsilon/x_1$
so that the lower bound in~\eqref{np:case1-cap-conditional-mean} is positive.
Since $(1-1/\sqrt2)/2=0.1464\ldots<1/4$, the bound is too weak to guarantee even $\prob(L)>p$.

We have not attempted to determine the best possible value of
$\delta$ in Theorem~\ref{gl:main}. By keeping track of the average
depth $\frac{1}{|\mathcal A|}\sum_{A\in\mathcal A}(-x_1-x(A))$
and carrying out a more involved case analysis, we can prove
Theorem~\ref{gl:main} with $\delta=0.1$. These refinements
considerably lengthen the proof, so we have chosen to present
the simpler argument establishing the existence of a positive
$\delta$. The constant $100$ in Theorem~\ref{thm:hm100} has likewise not
been optimized. Finer estimates and a more detailed case analysis could 
give the same conclusion for, say, $n\geq36k$. We present the argument
for $n\geq100k$, as it is considerably simpler and already
contains the main ideas. 

Let us note that the current arguments do not appear to come
close to the asymptotic bound $f(k)/k\to3.147899\ldots$
conjectured by Hartke and Stolee~\cite{Hartke-Stolee}. Indeed, because of our use of Theorem~\ref{thm:two-positive-bernoulli} in Section  \ref{np:sec-case2}, the argument does not work for $n<3.5k$. More precisely, let $B_1,\ldots,B_4$ be independent Bernoulli variables with parameter $p=2/7$, and put $X=B_1+B_2-B_3-B_4$. Then $\prob(X>\E X)=p(1-p)\bigl(2-3p(1-p)\bigr)<p$, so even the weaker bound $\prob(X>\E X)\geq p$ fails. Substantial further improvements will probably require new ideas.

During the final preparation of this manuscript, we became aware that
Fan and Chen~\cite{Fan-Chen} had also obtained a proof of
Theorem~\ref{thmmain}. The two works were developed independently.
\section*{Acknowledgments}
B. Lv is supported by the National Natural Science Foundation of China (12571347 \& 12131011), and the Beijing Natural Science Foundation (1252010). 
\bigskip

\noindent{\bf Declaration on the use of AI.}\; The authors used ChatGPT  (GPT-5.6, GPT-6 Pro, and GPT-6 Astra) to assist with testing their ideas, performing technical calculations, and exploring simplifications of involved arguments. In particular, in an early version of the proof of Theorem~\ref{gl:main}, the authors considered several cases according to the sizes of $x_1$, $x_2$ and $-x_n$. Some of these required lengthy calculations using the Berry--Esseen approximation \cite{Petrov-BE,Shevtsova-BE}. Through subsequent discussions with GPT-6 Astra, the authors developed a more unified argument that eliminated the need for this approximation. In addition, in their early proofs the authors relied heavily on the projection of the indicator vector of the negative link
onto $V_1^{(k-1)}$, whose squared norm captures information about the sum of squared degrees. The authors worked with GPT-6 Pro to reduce their reliance on
the projection by making further use of the idea of local exchanges. This led to a unified treatment based on Lemma~\ref{sol:mixed-deletion}, eliminating the need for that parameter altogether. All AI-assisted content was independently checked and reviewed by the authors before being incorporated into the manuscript. The authors take full responsibility for the accuracy, integrity, and originality of the manuscript.

\addcontentsline{toc}{section}{Bibliography}

{
	}
\end{document}